\IfFileExists{pdftex.map}{}{\pdfmapfile{+lm.map}\pdfmapfile{+cm.map}\pdfmapfile{+cmextra.map}\pdfmapfile{+symbols.map}\pdfmapfile{=ps2pk35.map}\pdfmapfile{+rsfs.map}}
\documentclass[11pt]{article}
\usepackage[T1]{fontenc}
\renewcommand{\ttdefault}{lmtt}\renewcommand{\sfdefault}{lmss}\usepackage{mathptmx,amsmath,amssymb,amsthm,booktabs,array,graphicx,xcolor}
\usepackage[papersize={5.5in,8.5in},top=0.35in,bottom=0.5in,left=0.35in,right=0.35in]{geometry}
\usepackage{microtype,caption,float,pdflscape,longtable,hyperref,listings,adjustbox,placeins,tikz}
\hypersetup{colorlinks=true,linkcolor=blue!45!black,citecolor=blue!45!black,urlcolor=blue!45!black,pdftitle={Small Four-Chromatic Unit Distance Graphs of Girth Five and Six}}
\definecolor{core}{HTML}{526074}\definecolor{aset}{HTML}{1D5FA7}\definecolor{bset}{HTML}{D97722}\definecolor{extension}{HTML}{BA3656}
\newtheorem{theorem}{Theorem}[section]\newtheorem{lemma}[theorem]{Lemma}\newtheorem{proposition}[theorem]{Proposition}\theoremstyle{definition}\newtheorem{definition}[theorem]{Definition}\theoremstyle{plain}
\newcommand{\G}[1]{G_{#1}}\newcommand{\R}{\mathbb R}\newcommand{\Q}{\mathbb Q}\newcommand{\sep}{\operatorname{sep}}\newcommand{\gap}{\operatorname{gap}}
\newcommand{\dist}{\operatorname{dist}}
\newcommand{\GP}{\operatorname{GP}}
\newcommand{\cS}{\mathcal S}
\title{\Large\bfseries Small Four-Chromatic Unit Distance Graphs\\of Girth Five and Six}
\author{Jay Yoonjae Cho\\{\small Loomis Chaffee School}\\{\small\href{mailto:yjay.cho11@gmail.com}{\nolinkurl{yjay.cho11@gmail.com}}}\\[0.4em]
Dan Ismailescu\\{\small Mathematics Department, Hofstra University}\\{\small\href{mailto:dan.p.ismailescu@hofstra.edu}{\nolinkurl{dan.p.ismailescu@hofstra.edu}}}\\[0.4em]
Amelia Yeonwoo Tae\\{\small Northfield Mount Hermon School}\\{\small\href{mailto:yeonwoo9420@gmail.com}{\nolinkurl{yeonwoo9420@gmail.com}}}}
\date{}

\makeatletter
\renewcommand{\@maketitle}{\begin{center}{\@title\par}\vskip.6em{\normalsize\@author\par}\end{center}\vskip.2em}
\renewcommand{\part}[1]{\par\addvspace{1.2ex}\refstepcounter{part}{\large\bfseries Part \thepart\quad #1\par}\nobreak\addvspace{.5ex}}
\renewcommand{\section}{\@startsection{section}{1}{\z@}{-1.8ex plus -.4ex minus -.2ex}{.7ex plus .2ex}{\normalfont\large\bfseries}}
\renewcommand{\subsection}{\@startsection{subsection}{2}{\z@}{-1.4ex plus -.3ex minus -.2ex}{.5ex plus .1ex}{\normalfont\normalsize\bfseries}}
\makeatother
\renewcommand{\topfraction}{.95}\renewcommand{\bottomfraction}{.9}
\renewcommand{\textfraction}{.05}\renewcommand{\floatpagefraction}{.8}

\hypersetup{pdfauthor={Jay Yoonjae Cho, Dan Ismailescu, Amelia Yeonwoo Tae}}
\begin{document}
\maketitle\thispagestyle{empty}\pagestyle{empty}
\begin{abstract}
We construct faithful unit distance graphs in the Euclidean plane with chromatic number four and girth five or six. For girth five, a two-covered 16-vertex base yields a 30-vertex graph by attaching two seven-cycles. Four one-covered bases on 21 vertices yield four graphs on 28 vertices, and a search within a specified common-core class gives eight examples on 27 vertices. For girth six, a generalized Petersen base with 77 nine-cycle attachments gives 715 vertices, while the McGee graph with 72 attachments gives 672 vertices. We treat the two girths separately, tracing both methods to the construction of Blanche Descartes. A detailed application of Banach's contraction theorem proves an exact faithful embedding of the 30-vertex graph. The other realizations are specified by algebraic root boxes and coordinate data in the appendices, with executable certificates in the supplement.
\end{abstract}

\section{Introduction}
A unit distance realization assigns distinct points of $\mathbb R^2$ to the vertices of a finite simple graph so that every edge has length one. It is \emph{faithful} when the converse also holds: two represented vertices are at distance one exactly when they are adjacent. Crossings of edge segments do not create vertices. The \emph{girth} $g(G)$ is the length of a shortest cycle, and $\chi(G)$ is the minimum number of colors in a proper vertex coloring.

We seek small explicit faithful unit distance graphs with $\chi=4$ and prescribed girth. The common combinatorial idea is to choose a three-colorable base in which every three-coloring makes one of a selected family of independent sets monochromatic. An odd cycle attached to that set is then forced to use only two colors, a contradiction. Finding an appropriate cover and realizing the resulting graph geometrically are separate tasks.

\begin{theorem}\label{thm:main}
There are faithful unit distance graphs in $\mathbb R^2$ with the following parameters. Every graph in the table has chromatic number four.
\begin{center}
\begin{adjustbox}{max width=\linewidth}\begin{tabular}{lrrr}\toprule
Graphs&Vertices&Edges&Girth\\\midrule
$G_{30}$&30&56&5\\
$G_{28a},\ldots,G_{28d}$&28&53&5\\
$G_{27a},\ldots,G_{27h}$&27&51&5\\
$G_{715}$&715&1419&6\\
$G_{672}$&672&1332&6\\\bottomrule
\end{tabular}\end{adjustbox}
\end{center}
\end{theorem}

Part~I treats girth five, including the Petersen-based historical construction, the 16-vertex base, and the smaller extensions. Part~II treats girth six using independent five-sets and nine-cycles. Only $G_{30}$ receives a detailed geometric existence proof in the main text. The appendices specify the coordinates and certificate bounds for the remaining examples.

\par
\part{Girth five}

\section{The Blanche Descartes construction and the girth five problem}
The starting point is the attachment construction of Blanche Descartes~\cite{Descartes48,Descartes54}. Its girth-five specialization takes 13 independent foundation vertices and, for every five-element subset, introduces a fresh five-cycle joined bijectively to those five vertices by a matching. This gives
\[
13+5\binom{13}{5}=6448
\]
vertices. In any three-coloring of the foundation, one color occurs at least five times. The cycle attached to a monochromatic five-set would have only two colors available, which is impossible. Four colors suffice by coloring all foundation vertices alike and each attached cycle with the remaining three.

Every new vertex has only one foundation neighbor. A cycle meeting the foundation has to visit at least two attachments, each contributing at least three edges. Hence no such cycle has length less than six. The attached five-cycles show that the girth is exactly five. This proves the combinatorial assertions, without asserting any geometric realization.

Wormald~\cite{Wormald} supplied the essential geometric step in 1979: this 6448-vertex graph admits a faithful unit distance realization in the plane. Thus the abstract attachment method and its planar metric realization have distinct historical roles. The original Descartes construction, and its relation to these examples, are discussed in~\cite{Soifer}.

Hochberg and O'Donnell~\cite{HO} reduced the order to 45 using the Petersen graph, five independent four-sets, and seven-cycle attachments. We recall the Petersen-based construction and display a fivefold-symmetric faithful unit distance realization below. The Petersen graph itself has a classical unit distance realization~\cite{EHT}. More recently, Shukla~\cite{Shukla} reported a certified 43-vertex example of girth five. Our examples have 30, 28 and 27 vertices.

Royle~\cite{Royle} showed by exhaustive computation that the minimum order of an abstract 4-chromatic graph of girth five is 21. The catalogues of Garnick and Nieuwejaar~\cite{GN} give context for graphs without triangles or quadrilaterals. We list the base edges. Our censuses fix order, size and minimum degree.
\section{Monochromatic Covers and 7-Cycle Attachments}\label{sec:attachment}
\begin{definition}
Let $G$ be three-colorable. A family $\mathcal S=\{S_1,\ldots,S_t\}$ of independent four-sets is a \emph{monochromatic four-set cover} if every proper three-coloring of $G$ makes at least one $S_i$ monochromatic. We say that $G$ is \emph{$t$-covered} when such a cover of size $t$ is specified. Its four-set covering number is the least such $t$. In particular, a one-cover is an independent four-set monochromatic in every proper three-coloring.
\end{definition}
Requiring three-colorability prevents a four-chromatic graph from satisfying the definition vacuously. All coloring counts below identify colorings that differ only by a permutation of the color names.

For an ordered independent set $S=(a,b,c,d)$, introduce seven fresh vertices $z_0,\ldots,z_6$, join them in cyclic order, and give them one neighbor each in $G$, in the order
\begin{equation}\label{eq:pattern}
a,b,c,a,b,c,d.
\end{equation}
There are seven cycle edges and seven attachment edges. The order of the roles is part of the graph definition; an unordered four-set by itself does not determine a labeled extension.

\begin{lemma}\label{lem:cycle}
If $G$ has girth at least five and $S$ is independent, the attachment~\eqref{eq:pattern} creates no triangle or quadrilateral. If $S$ is monochromatic in a proper three-coloring of $G$, that coloring cannot extend to the attached seven-cycle. If $G$ is three-colorable, any finite collection of such attachments yields a graph that is four-colorable.
\end{lemma}
\begin{proof}
A new vertex has only one core neighbor. A triangle using two new vertices would require equal anchors at consecutive cycle positions. A quadrilateral using three new vertices would require equal anchors at positions two apart. Neither occurs in~\eqref{eq:pattern}. A quadrilateral using two adjacent new vertices and two core vertices would require an edge between their anchors, contrary to independence. No cycle of length at most four can meet two different attached cycles, since passing from one attached cycle to the core and back requires at least three edges within each gadget excursion. The remaining possible short cycles lie wholly in the core or a seven-cycle, where none exist.

If the anchors all have one color, every new vertex must use one of the remaining two colors. An odd cycle cannot be colored with two colors. For the upper bound, fix a three-coloring of the core and allow a fourth color. Color $z_0,\ldots,z_5$ successively, avoiding the anchor color and the preceding cycle color. At $z_6$ there are at most three forbidden colors: those of its anchor, $z_5$, and $z_0$. Thus a fourth color remains available. Each gadget can be treated independently.
\end{proof}

\begin{theorem}\label{thm:coverconstruction}
Let $G$ have $n$ vertices, $m$ edges, girth five and a monochromatic four-set cover of size $t$. Attaching a seven-cycle to every member gives a graph with $n+7t$ vertices, $m+14t$ edges, girth five and chromatic number four.
\end{theorem}
\begin{proof}
The counts are immediate. Lemma~\ref{lem:cycle} preserves the absence of shorter cycles, and a five-cycle of the core remains. The cover excludes a three-coloring, while the lemma supplies a four-coloring.
\end{proof}
The theorem is combinatorial. It does \emph{not} assert that arbitrary positions of the core can be extended by unit-distance seven-cycles. Every geometric existence claim in this paper is verified separately.

\begingroup
\linespread{1.04}\selectfont
\setlength{\abovedisplayskip}{4pt}\setlength{\belowdisplayskip}{4pt}
\section{The Hochberg--O'Donnell construction}\label{sec:petersen}
Write the Petersen graph as $P$ with vertices $u_i,v_i$ for $i\in\mathbb Z/5\mathbb Z$ and edges $u_iu_{i+1}$, $u_iv_i$ and $v_iv_{i+2}$. The integer labels are $u_i=i+1$ and $v_i=i+6$.

\begin{proposition}\label{prop:petersen}
The Petersen graph has exactly five independent sets of size four:
\[
\{1,3,9,10\},\quad\{2,4,6,10\},\quad\{3,5,6,7\},\quad\{1,4,7,8\},\quad\{2,5,8,9\}.
\]
These five sets form a monochromatic four-set cover, and no smaller family of independent four-sets is a cover.
\end{proposition}

For $k=0,\ldots,4$, introduce a cycle with consecutive labels $11+7k,\ldots,17+7k$ and give its vertices, in this order, the core neighbors
\begin{equation}\label{eq:g45anchors}
v_{k+3},\ v_{k+4},\ u_k,\ u_{k+2},\ v_{k+3},\ v_{k+4},\ u_k.
\end{equation}
The resulting graph $\G{45}$ has 45 vertices and 85 edges. Proposition~\ref{prop:petersen} excludes a three-coloring. Independence and the spacing of repeated anchors exclude triangles and quadrilaterals. Thus $g(\G{45})=5$ and $\chi(\G{45})=4$.

Put $\theta_i=\pi/2+2\pi i/5$. The Petersen base has the unit-distance realization
\[
p(u_i)=\frac{(\cos\theta_i,\sin\theta_i)}{2\sin(\pi/5)},\qquad
p(v_i)=\frac{(-\sin\theta_i,\cos\theta_i)}{2\sin(2\pi/5)}.
\]

Figure~\ref{fig:45unit} uses one seven-cycle attached to $\{1,3,9,10\}$ and its four rotations through multiples of $72^\circ$. All vertices remain distinct, and the drawing is faithful. The minimum vertex separation exceeds $0.14025402$ and every nonedge has length differing from one by more than $0.02276480$. Appendix~\ref{app:g45sym} gives exact radical formulas in one isolated algebraic parameter; the supplement verifies the parameter interval and all pair-distance inequalities.

\begin{figure}[H]
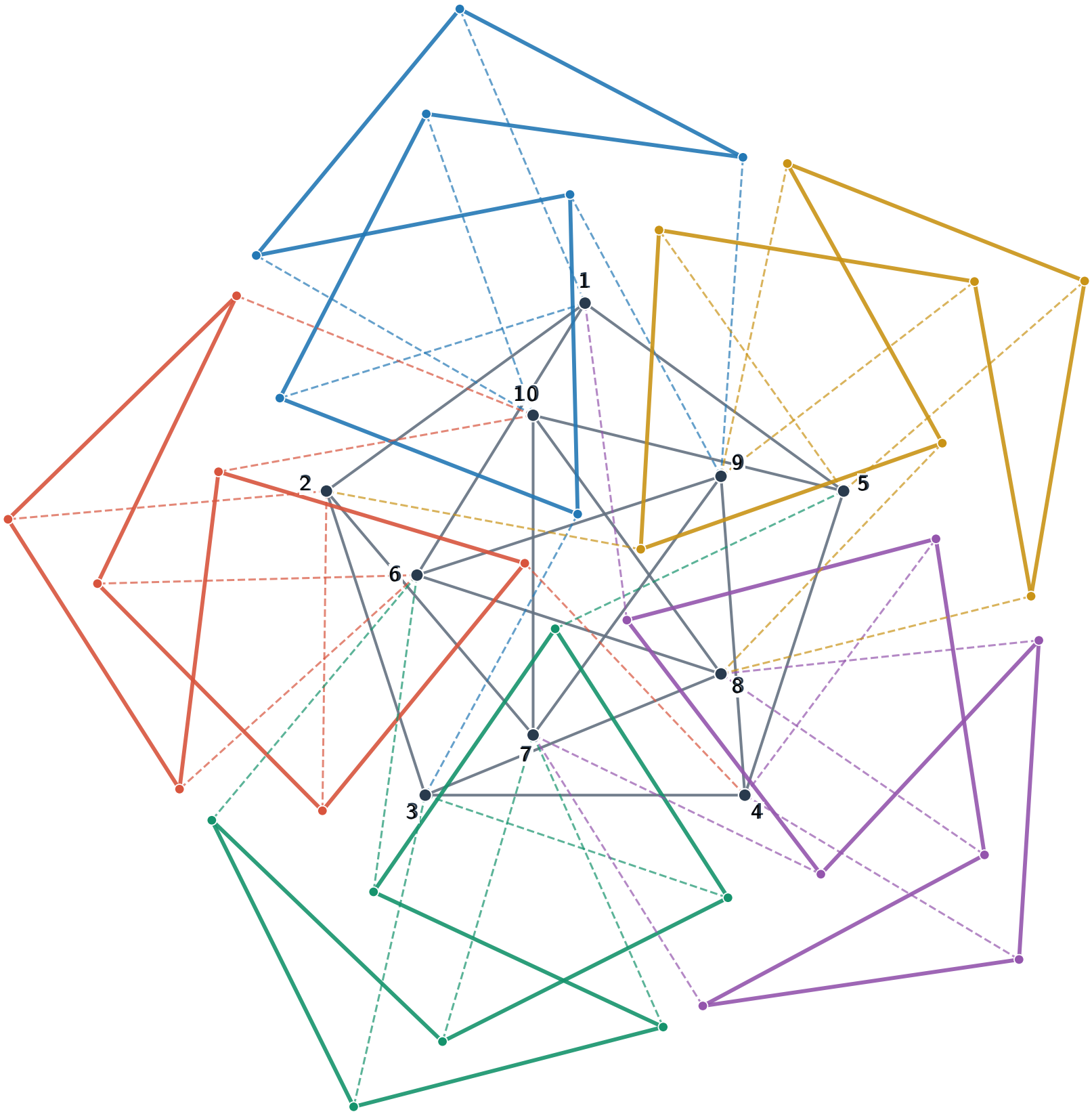
\centering
\adjustbox{width=.96\textwidth,height=.64\textheight,keepaspectratio}{%
}
\caption{A five-fold symmetric faithful unit-distance realization of $\G{45}$. The slate Petersen base and five colored seven-cycles have unit edges. Dashed edges join the cycles to their anchors.}\label{fig:45unit}
\end{figure}
\par

\clearpage
\endgroup
\section{A two-covered graph on 16 vertices}\label{sec:g16}
We take $\G{16}$ from Garnick and Nieuwejaar~\cite{GN} and label its vertices $1,\ldots,16$ as follows. Vertices $1,\ldots,8$ are independent and have the neighborhoods in Table~\ref{tab:core}; the only edges within $\{9,\ldots,16\}$ are
\begin{equation}\label{eq:corematching}
\{9,10\},\quad\{11,12\},\quad\{13,14\},\quad\{15,16\}.
\end{equation}
There are 24 incidence edges and four matching edges, so the order is 16 and the size is 28. The degree sequence is $3^8 4^8$.
\begin{table}[H]\centering
\begin{adjustbox}{max width=\linewidth}\begin{tabular}{cccc}\toprule
Vertex&Neighbors&Vertex&Neighbors\\\midrule
1&11,14,16&5&10,12,14\\
2&9,14,15&6&9,11,13\\
3&12,13,15&7&10,11,15\\
4&10,13,16&8&9,12,16\\\bottomrule
\end{tabular}\end{adjustbox}
\caption{The 24 incidence edges defining $\G{16}$. Add the four edges in~\eqref{eq:corematching}.}\label{tab:core}
\end{table}
\begin{figure}[H]\centering
\adjustbox{width=.60\textwidth}{%
\begin{tikzpicture}[x=1bp,y=1bp]
\path[use as bounding box] (0,0) rectangle (468,468);
\begin{scope}[overlay]
\clip (0,0) rectangle (468,468);
\path[draw={rgb,1:red,0.3216;green,0.3765;blue,0.4549},line width=0.9bp,line cap=rect,line join=round,draw opacity=0.9] (424.5133,145.7268) -- (288.0046,278.6447);
\path[draw={rgb,1:red,0.3216;green,0.3765;blue,0.4549},line width=0.9bp,line cap=rect,line join=round,draw opacity=0.9] (424.5133,145.7268) -- (288.0046,170.6353);
\path[draw={rgb,1:red,0.3216;green,0.3765;blue,0.4549},line width=0.9bp,line cap=rect,line join=round,draw opacity=0.9] (424.5133,145.7268) -- (234,148.2659);
\path[draw={rgb,1:red,0.3216;green,0.3765;blue,0.4549},line width=0.9bp,line cap=rect,line join=round,draw opacity=0.9] (424.5133,303.5532) -- (310.3741,224.64);
\path[draw={rgb,1:red,0.3216;green,0.3765;blue,0.4549},line width=0.9bp,line cap=rect,line join=round,draw opacity=0.9] (424.5133,303.5532) -- (234,301.0141);
\path[draw={rgb,1:red,0.3216;green,0.3765;blue,0.4549},line width=0.9bp,line cap=rect,line join=round,draw opacity=0.9] (424.5133,303.5532) -- (288.0046,170.6353);
\path[draw={rgb,1:red,0.3216;green,0.3765;blue,0.4549},line width=0.9bp,line cap=rect,line join=round,draw opacity=0.9] (43.4867,303.5532) -- (179.9953,278.6447);
\path[draw={rgb,1:red,0.3216;green,0.3765;blue,0.4549},line width=0.9bp,line cap=rect,line join=round,draw opacity=0.9] (43.4867,303.5532) -- (234,301.0141);
\path[draw={rgb,1:red,0.3216;green,0.3765;blue,0.4549},line width=0.9bp,line cap=rect,line join=round,draw opacity=0.9] (43.4867,303.5532) -- (179.9953,170.6353);
\path[draw={rgb,1:red,0.3216;green,0.3765;blue,0.4549},line width=0.9bp,line cap=rect,line join=round,draw opacity=0.9] (43.4867,145.7268) -- (179.9953,278.6447);
\path[draw={rgb,1:red,0.3216;green,0.3765;blue,0.4549},line width=0.9bp,line cap=rect,line join=round,draw opacity=0.9] (43.4867,145.7268) -- (157.6259,224.64);
\path[draw={rgb,1:red,0.3216;green,0.3765;blue,0.4549},line width=0.9bp,line cap=rect,line join=round,draw opacity=0.9] (43.4867,145.7268) -- (234,148.2659);
\path[draw={rgb,1:red,0.3216;green,0.3765;blue,0.4549},line width=0.9bp,line cap=rect,line join=round,draw opacity=0.9] (155.0868,34.1267) -- (157.6259,224.64);
\path[draw={rgb,1:red,0.3216;green,0.3765;blue,0.4549},line width=0.9bp,line cap=rect,line join=round,draw opacity=0.9] (155.0868,34.1267) -- (179.9953,170.6353);
\path[draw={rgb,1:red,0.3216;green,0.3765;blue,0.4549},line width=0.9bp,line cap=rect,line join=round,draw opacity=0.9] (155.0868,34.1267) -- (288.0046,170.6353);
\path[draw={rgb,1:red,0.3216;green,0.3765;blue,0.4549},line width=0.9bp,line cap=rect,line join=round,draw opacity=0.9] (312.9132,415.1533) -- (310.3741,224.64);
\path[draw={rgb,1:red,0.3216;green,0.3765;blue,0.4549},line width=0.9bp,line cap=rect,line join=round,draw opacity=0.9] (312.9132,415.1533) -- (288.0046,278.6447);
\path[draw={rgb,1:red,0.3216;green,0.3765;blue,0.4549},line width=0.9bp,line cap=rect,line join=round,draw opacity=0.9] (312.9132,415.1533) -- (179.9953,278.6447);
\path[draw={rgb,1:red,0.3216;green,0.3765;blue,0.4549},line width=0.9bp,line cap=rect,line join=round,draw opacity=0.9] (155.0868,415.1533) -- (288.0046,278.6447);
\path[draw={rgb,1:red,0.3216;green,0.3765;blue,0.4549},line width=0.9bp,line cap=rect,line join=round,draw opacity=0.9] (155.0868,415.1533) -- (234,301.0141);
\path[draw={rgb,1:red,0.3216;green,0.3765;blue,0.4549},line width=0.9bp,line cap=rect,line join=round,draw opacity=0.9] (155.0868,415.1533) -- (157.6259,224.64);
\path[draw={rgb,1:red,0.3216;green,0.3765;blue,0.4549},line width=0.9bp,line cap=rect,line join=round,draw opacity=0.9] (312.9132,34.1267) -- (310.3741,224.64);
\path[draw={rgb,1:red,0.3216;green,0.3765;blue,0.4549},line width=0.9bp,line cap=rect,line join=round,draw opacity=0.9] (312.9132,34.1267) -- (179.9953,170.6353);
\path[draw={rgb,1:red,0.3216;green,0.3765;blue,0.4549},line width=0.9bp,line cap=rect,line join=round,draw opacity=0.9] (312.9132,34.1267) -- (234,148.2659);
\path[draw={rgb,1:red,0.3216;green,0.3765;blue,0.4549},line width=0.9bp,line cap=rect,line join=round,draw opacity=0.9] (310.3741,224.64) -- (157.6259,224.64);
\path[draw={rgb,1:red,0.3216;green,0.3765;blue,0.4549},line width=0.9bp,line cap=rect,line join=round,draw opacity=0.9] (288.0046,278.6447) -- (179.9953,170.6353);
\path[draw={rgb,1:red,0.3216;green,0.3765;blue,0.4549},line width=0.9bp,line cap=rect,line join=round,draw opacity=0.9] (179.9953,278.6447) -- (288.0046,170.6353);
\path[draw={rgb,1:red,0.3216;green,0.3765;blue,0.4549},line width=0.9bp,line cap=rect,line join=round,draw opacity=0.9] (234,301.0141) -- (234,148.2659);
\path[fill={rgb,1:red,0.1137;green,0.3725;blue,0.6549},draw={rgb,1:red,1;green,1;blue,1},line width=0.45bp,line cap=butt,line join=round] (424.5133,141.3967) .. controls (425.6617,141.3967) and (426.7631,141.8529) .. (427.5751,142.6649) .. controls (428.3871,143.477) and (428.8434,144.5784) .. (428.8434,145.7268) .. controls (428.8434,146.8752) and (428.3871,147.9767) .. (427.5751,148.7887) .. controls (426.7631,149.6007) and (425.6617,150.0569) .. (424.5133,150.0569) .. controls (423.3649,150.0569) and (422.2634,149.6007) .. (421.4514,148.7887) .. controls (420.6394,147.9767) and (420.1831,146.8752) .. (420.1831,145.7268) .. controls (420.1831,144.5784) and (420.6394,143.477) .. (421.4514,142.6649) .. controls (422.2634,141.8529) and (423.3649,141.3967) .. (424.5133,141.3967);
\path[fill={rgb,1:red,0.1137;green,0.3725;blue,0.6549},draw={rgb,1:red,1;green,1;blue,1},line width=0.45bp,line cap=butt,line join=round] (424.5133,299.2231) .. controls (425.6617,299.2231) and (426.7631,299.6793) .. (427.5751,300.4913) .. controls (428.3871,301.3033) and (428.8434,302.4048) .. (428.8434,303.5532) .. controls (428.8434,304.7015) and (428.3871,305.803) .. (427.5751,306.615) .. controls (426.7631,307.427) and (425.6617,307.8833) .. (424.5133,307.8833) .. controls (423.3649,307.8833) and (422.2634,307.427) .. (421.4514,306.615) .. controls (420.6394,305.803) and (420.1831,304.7015) .. (420.1831,303.5532) .. controls (420.1831,302.4048) and (420.6394,301.3033) .. (421.4514,300.4913) .. controls (422.2634,299.6793) and (423.3649,299.2231) .. (424.5133,299.2231);
\path[fill={rgb,1:red,0.1137;green,0.3725;blue,0.6549},draw={rgb,1:red,1;green,1;blue,1},line width=0.45bp,line cap=butt,line join=round] (43.4867,299.2231) .. controls (44.6351,299.2231) and (45.7366,299.6793) .. (46.5486,300.4913) .. controls (47.3606,301.3033) and (47.8169,302.4048) .. (47.8169,303.5532) .. controls (47.8169,304.7015) and (47.3606,305.803) .. (46.5486,306.615) .. controls (45.7366,307.427) and (44.6351,307.8833) .. (43.4867,307.8833) .. controls (42.3384,307.8833) and (41.2369,307.427) .. (40.4249,306.615) .. controls (39.6128,305.803) and (39.1566,304.7015) .. (39.1566,303.5532) .. controls (39.1566,302.4048) and (39.6128,301.3033) .. (40.4249,300.4913) .. controls (41.2369,299.6793) and (42.3384,299.2231) .. (43.4867,299.2231);
\path[fill={rgb,1:red,0.1137;green,0.3725;blue,0.6549},draw={rgb,1:red,1;green,1;blue,1},line width=0.45bp,line cap=butt,line join=round] (43.4867,141.3967) .. controls (44.6351,141.3967) and (45.7366,141.8529) .. (46.5486,142.6649) .. controls (47.3606,143.477) and (47.8169,144.5784) .. (47.8169,145.7268) .. controls (47.8169,146.8752) and (47.3606,147.9767) .. (46.5486,148.7887) .. controls (45.7366,149.6007) and (44.6351,150.0569) .. (43.4867,150.0569) .. controls (42.3384,150.0569) and (41.2369,149.6007) .. (40.4249,148.7887) .. controls (39.6128,147.9767) and (39.1566,146.8752) .. (39.1566,145.7268) .. controls (39.1566,144.5784) and (39.6128,143.477) .. (40.4249,142.6649) .. controls (41.2369,141.8529) and (42.3384,141.3967) .. (43.4867,141.3967);
\path[fill={rgb,1:red,0.851;green,0.4667;blue,0.1333},draw={rgb,1:red,1;green,1;blue,1},line width=0.45bp,line cap=butt,line join=round] (155.0868,29.7966) .. controls (156.2352,29.7966) and (157.3367,30.2528) .. (158.1487,31.0648) .. controls (158.9607,31.8769) and (159.4169,32.9783) .. (159.4169,34.1267) .. controls (159.4169,35.2751) and (158.9607,36.3766) .. (158.1487,37.1886) .. controls (157.3367,38.0006) and (156.2352,38.4568) .. (155.0868,38.4568) .. controls (153.9385,38.4568) and (152.837,38.0006) .. (152.025,37.1886) .. controls (151.213,36.3766) and (150.7567,35.2751) .. (150.7567,34.1267) .. controls (150.7567,32.9783) and (151.213,31.8769) .. (152.025,31.0648) .. controls (152.837,30.2528) and (153.9385,29.7966) .. (155.0868,29.7966);
\path[fill={rgb,1:red,0.851;green,0.4667;blue,0.1333},draw={rgb,1:red,1;green,1;blue,1},line width=0.45bp,line cap=butt,line join=round] (312.9132,410.8231) .. controls (314.0616,410.8231) and (315.1631,411.2794) .. (315.9751,412.0914) .. controls (316.7871,412.9034) and (317.2433,414.0049) .. (317.2433,415.1533) .. controls (317.2433,416.3016) and (316.7871,417.4031) .. (315.9751,418.2151) .. controls (315.1631,419.0271) and (314.0616,419.4834) .. (312.9132,419.4834) .. controls (311.7648,419.4834) and (310.6634,419.0271) .. (309.8513,418.2151) .. controls (309.0393,417.4031) and (308.5831,416.3016) .. (308.5831,415.1533) .. controls (308.5831,414.0049) and (309.0393,412.9034) .. (309.8513,412.0914) .. controls (310.6634,411.2794) and (311.7648,410.8231) .. (312.9132,410.8231);
\path[fill={rgb,1:red,0.851;green,0.4667;blue,0.1333},draw={rgb,1:red,1;green,1;blue,1},line width=0.45bp,line cap=butt,line join=round] (155.0868,410.8231) .. controls (156.2352,410.8231) and (157.3367,411.2794) .. (158.1487,412.0914) .. controls (158.9607,412.9034) and (159.417,414.0049) .. (159.417,415.1533) .. controls (159.417,416.3016) and (158.9607,417.4031) .. (158.1487,418.2151) .. controls (157.3367,419.0271) and (156.2352,419.4834) .. (155.0868,419.4834) .. controls (153.9385,419.4834) and (152.837,419.0271) .. (152.025,418.2151) .. controls (151.213,417.4031) and (150.7567,416.3016) .. (150.7567,415.1533) .. controls (150.7567,414.0049) and (151.213,412.9034) .. (152.025,412.0914) .. controls (152.837,411.2794) and (153.9385,410.8231) .. (155.0868,410.8231);
\path[fill={rgb,1:red,0.851;green,0.4667;blue,0.1333},draw={rgb,1:red,1;green,1;blue,1},line width=0.45bp,line cap=butt,line join=round] (312.9132,29.7966) .. controls (314.0616,29.7966) and (315.1631,30.2528) .. (315.9751,31.0648) .. controls (316.7871,31.8769) and (317.2433,32.9783) .. (317.2433,34.1267) .. controls (317.2433,35.2751) and (316.7871,36.3766) .. (315.9751,37.1886) .. controls (315.1631,38.0006) and (314.0616,38.4568) .. (312.9132,38.4568) .. controls (311.7648,38.4568) and (310.6634,38.0006) .. (309.8513,37.1886) .. controls (309.0393,36.3766) and (308.5831,35.2751) .. (308.5831,34.1267) .. controls (308.5831,32.9783) and (309.0393,31.8769) .. (309.8513,31.0648) .. controls (310.6634,30.2528) and (311.7648,29.7966) .. (312.9132,29.7966);
\path[fill={rgb,1:red,0.2078;green,0.251;blue,0.3216},draw={rgb,1:red,1;green,1;blue,1},line width=0.45bp,line cap=butt,line join=round] (310.3741,220.3099) .. controls (311.5225,220.3099) and (312.624,220.7661) .. (313.436,221.5781) .. controls (314.248,222.3901) and (314.7043,223.4916) .. (314.7043,224.64) .. controls (314.7043,225.7883) and (314.248,226.8898) .. (313.436,227.7018) .. controls (312.624,228.5139) and (311.5225,228.9701) .. (310.3741,228.9701) .. controls (309.2258,228.9701) and (308.1243,228.5139) .. (307.3123,227.7018) .. controls (306.5003,226.8898) and (306.044,225.7883) .. (306.044,224.64) .. controls (306.044,223.4916) and (306.5003,222.3901) .. (307.3123,221.5781) .. controls (308.1243,220.7661) and (309.2258,220.3099) .. (310.3741,220.3099);
\path[fill={rgb,1:red,0.2078;green,0.251;blue,0.3216},draw={rgb,1:red,1;green,1;blue,1},line width=0.45bp,line cap=butt,line join=round] (288.0047,274.3145) .. controls (289.1531,274.3145) and (290.2545,274.7708) .. (291.0666,275.5828) .. controls (291.8786,276.3948) and (292.3348,277.4963) .. (292.3348,278.6446) .. controls (292.3348,279.793) and (291.8786,280.8945) .. (291.0666,281.7065) .. controls (290.2545,282.5185) and (289.1531,282.9747) .. (288.0047,282.9747) .. controls (286.8563,282.9747) and (285.7549,282.5185) .. (284.9428,281.7065) .. controls (284.1308,280.8945) and (283.6746,279.793) .. (283.6746,278.6446) .. controls (283.6746,277.4963) and (284.1308,276.3948) .. (284.9428,275.5828) .. controls (285.7549,274.7708) and (286.8563,274.3145) .. (288.0047,274.3145);
\path[fill={rgb,1:red,0.2078;green,0.251;blue,0.3216},draw={rgb,1:red,1;green,1;blue,1},line width=0.45bp,line cap=butt,line join=round] (179.9954,274.3145) .. controls (181.1438,274.3145) and (182.2453,274.7708) .. (183.0573,275.5828) .. controls (183.8693,276.3948) and (184.3255,277.4963) .. (184.3255,278.6446) .. controls (184.3255,279.793) and (183.8693,280.8945) .. (183.0573,281.7065) .. controls (182.2453,282.5185) and (181.1438,282.9747) .. (179.9954,282.9747) .. controls (178.847,282.9747) and (177.7456,282.5185) .. (176.9335,281.7065) .. controls (176.1215,280.8945) and (175.6653,279.793) .. (175.6653,278.6446) .. controls (175.6653,277.4963) and (176.1215,276.3948) .. (176.9335,275.5828) .. controls (177.7456,274.7708) and (178.847,274.3145) .. (179.9954,274.3145);
\path[fill={rgb,1:red,0.2078;green,0.251;blue,0.3216},draw={rgb,1:red,1;green,1;blue,1},line width=0.45bp,line cap=butt,line join=round] (234.0001,296.684) .. controls (235.1484,296.684) and (236.2499,297.1402) .. (237.0619,297.9522) .. controls (237.8739,298.7642) and (238.3302,299.8657) .. (238.3302,301.0141) .. controls (238.3302,302.1624) and (237.8739,303.2639) .. (237.0619,304.0759) .. controls (236.2499,304.888) and (235.1484,305.3442) .. (234.0001,305.3442) .. controls (232.8517,305.3442) and (231.7502,304.888) .. (230.9382,304.0759) .. controls (230.1262,303.2639) and (229.6699,302.1624) .. (229.6699,301.0141) .. controls (229.6699,299.8657) and (230.1262,298.7642) .. (230.9382,297.9522) .. controls (231.7502,297.1402) and (232.8517,296.684) .. (234.0001,296.684);
\path[fill={rgb,1:red,0.2078;green,0.251;blue,0.3216},draw={rgb,1:red,1;green,1;blue,1},line width=0.45bp,line cap=butt,line join=round] (157.6259,220.3099) .. controls (158.7743,220.3099) and (159.8758,220.7661) .. (160.6878,221.5781) .. controls (161.4998,222.3901) and (161.9561,223.4916) .. (161.9561,224.64) .. controls (161.9561,225.7883) and (161.4998,226.8898) .. (160.6878,227.7018) .. controls (159.8758,228.5139) and (158.7743,228.9701) .. (157.6259,228.9701) .. controls (156.4776,228.9701) and (155.3761,228.5139) .. (154.5641,227.7018) .. controls (153.7521,226.8898) and (153.2958,225.7883) .. (153.2958,224.64) .. controls (153.2958,223.4916) and (153.7521,222.3901) .. (154.5641,221.5781) .. controls (155.3761,220.7661) and (156.4776,220.3099) .. (157.6259,220.3099);
\path[fill={rgb,1:red,0.2078;green,0.251;blue,0.3216},draw={rgb,1:red,1;green,1;blue,1},line width=0.45bp,line cap=butt,line join=round] (179.9954,166.3052) .. controls (181.1438,166.3052) and (182.2453,166.7615) .. (183.0573,167.5735) .. controls (183.8693,168.3855) and (184.3255,169.487) .. (184.3255,170.6353) .. controls (184.3255,171.7837) and (183.8693,172.8852) .. (183.0573,173.6972) .. controls (182.2453,174.5092) and (181.1438,174.9655) .. (179.9954,174.9655) .. controls (178.847,174.9655) and (177.7456,174.5092) .. (176.9335,173.6972) .. controls (176.1215,172.8852) and (175.6653,171.7837) .. (175.6653,170.6353) .. controls (175.6653,169.487) and (176.1215,168.3855) .. (176.9335,167.5735) .. controls (177.7456,166.7615) and (178.847,166.3052) .. (179.9954,166.3052);
\path[fill={rgb,1:red,0.2078;green,0.251;blue,0.3216},draw={rgb,1:red,1;green,1;blue,1},line width=0.45bp,line cap=butt,line join=round] (288.0047,166.3052) .. controls (289.1531,166.3052) and (290.2545,166.7615) .. (291.0666,167.5735) .. controls (291.8786,168.3855) and (292.3348,169.487) .. (292.3348,170.6353) .. controls (292.3348,171.7837) and (291.8786,172.8852) .. (291.0666,173.6972) .. controls (290.2545,174.5092) and (289.1531,174.9655) .. (288.0047,174.9655) .. controls (286.8563,174.9655) and (285.7549,174.5092) .. (284.9428,173.6972) .. controls (284.1308,172.8852) and (283.6746,171.7837) .. (283.6746,170.6353) .. controls (283.6746,169.487) and (284.1308,168.3855) .. (284.9428,167.5735) .. controls (285.7549,166.7615) and (286.8563,166.3052) .. (288.0047,166.3052);
\path[fill={rgb,1:red,0.2078;green,0.251;blue,0.3216},draw={rgb,1:red,1;green,1;blue,1},line width=0.45bp,line cap=butt,line join=round] (234.0001,143.9358) .. controls (235.1484,143.9358) and (236.2499,144.392) .. (237.0619,145.204) .. controls (237.8739,146.0161) and (238.3302,147.1175) .. (238.3302,148.2659) .. controls (238.3302,149.4143) and (237.8739,150.5157) .. (237.0619,151.3278) .. controls (236.2499,152.1398) and (235.1484,152.596) .. (234.0001,152.596) .. controls (232.8517,152.596) and (231.7502,152.1398) .. (230.9382,151.3278) .. controls (230.1262,150.5157) and (229.6699,149.4143) .. (229.6699,148.2659) .. controls (229.6699,147.1175) and (230.1262,146.0161) .. (230.9382,145.204) .. controls (231.7502,144.392) and (232.8517,143.9358) .. (234.0001,143.9358);
\node[anchor=base west,inner sep=0pt,outer sep=0pt,text={rgb,1:red,1;green,1;blue,1}] at (421.9898,143.7971) {\sffamily\bfseries \fontsize{7.3bp}{7.3bp}\selectfont 1};
\node[anchor=base west,inner sep=0pt,outer sep=0pt,text={rgb,1:red,1;green,1;blue,1}] at (421.9898,301.6235) {\sffamily\bfseries \fontsize{7.3bp}{7.3bp}\selectfont 2};
\node[anchor=base west,inner sep=0pt,outer sep=0pt,text={rgb,1:red,1;green,1;blue,1}] at (40.9633,301.6235) {\sffamily\bfseries \fontsize{7.3bp}{7.3bp}\selectfont 3};
\node[anchor=base west,inner sep=0pt,outer sep=0pt,text={rgb,1:red,1;green,1;blue,1}] at (40.9633,143.7971) {\sffamily\bfseries \fontsize{7.3bp}{7.3bp}\selectfont 4};
\node[anchor=base west,inner sep=0pt,outer sep=0pt,text={rgb,1:red,1;green,1;blue,1}] at (152.5634,32.197) {\sffamily\bfseries \fontsize{7.3bp}{7.3bp}\selectfont 5};
\node[anchor=base west,inner sep=0pt,outer sep=0pt,text={rgb,1:red,1;green,1;blue,1}] at (310.3897,413.2236) {\sffamily\bfseries \fontsize{7.3bp}{7.3bp}\selectfont 6};
\node[anchor=base west,inner sep=0pt,outer sep=0pt,text={rgb,1:red,1;green,1;blue,1}] at (152.5634,413.2236) {\sffamily\bfseries \fontsize{7.3bp}{7.3bp}\selectfont 7};
\node[anchor=base west,inner sep=0pt,outer sep=0pt,text={rgb,1:red,1;green,1;blue,1}] at (310.3897,32.197) {\sffamily\bfseries \fontsize{7.3bp}{7.3bp}\selectfont 8};
\node[anchor=base west,inner sep=0pt,outer sep=0pt,text={rgb,1:red,1;green,1;blue,1}] at (307.8507,222.7103) {\sffamily\bfseries \fontsize{7.3bp}{7.3bp}\selectfont 9};
\node[anchor=base west,inner sep=0pt,outer sep=0pt,text={rgb,1:red,1;green,1;blue,1}] at (228.9531,146.3362) {\sffamily\bfseries \fontsize{7.3bp}{7.3bp}\selectfont 16};
\node[anchor=base west,inner sep=0pt,outer sep=0pt,text={rgb,1:red,1;green,1;blue,1}] at (282.9592,276.715) {\sffamily\bfseries \fontsize{7.3bp}{7.3bp}\selectfont 11};
\node[anchor=base west,inner sep=0pt,outer sep=0pt,text={rgb,1:red,1;green,1;blue,1}] at (174.9499,276.715) {\sffamily\bfseries \fontsize{7.3bp}{7.3bp}\selectfont 13};
\node[anchor=base west,inner sep=0pt,outer sep=0pt,text={rgb,1:red,1;green,1;blue,1}] at (228.9546,299.0844) {\sffamily\bfseries \fontsize{7.3bp}{7.3bp}\selectfont 15};
\node[anchor=base west,inner sep=0pt,outer sep=0pt,text={rgb,1:red,1;green,1;blue,1}] at (152.5805,222.7103) {\sffamily\bfseries \fontsize{7.3bp}{7.3bp}\selectfont 10};
\node[anchor=base west,inner sep=0pt,outer sep=0pt,text={rgb,1:red,1;green,1;blue,1}] at (174.9499,168.7057) {\sffamily\bfseries \fontsize{7.3bp}{7.3bp}\selectfont 12};
\node[anchor=base west,inner sep=0pt,outer sep=0pt,text={rgb,1:red,1;green,1;blue,1}] at (282.9592,168.7057) {\sffamily\bfseries \fontsize{7.3bp}{7.3bp}\selectfont 14};
\end{scope}
\end{tikzpicture}}
\caption{A symmetric schematic of $\G{16}$. Its vertices lie on two concentric regular octagons. The underlying drawing, disregarding labels and the special-set colors, is preserved by rotation through $45^\circ$. Blue is $A$; orange is $B$.}\label{fig:16}
\end{figure}
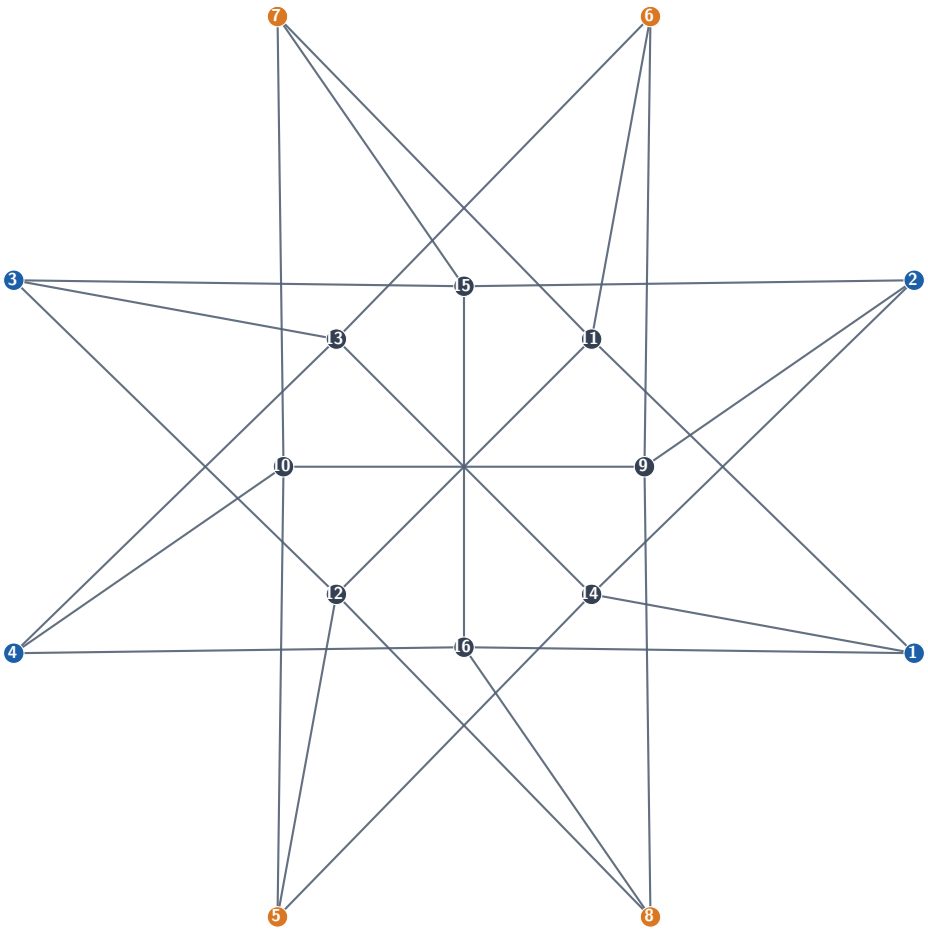
Set
\[
A=\{1,2,3,4\},\qquad B=\{5,6,7,8\}.
\]
Both are independent. They are colored blue and orange in every figure containing this core. In the following drawings, edges connecting added vertices to the base are dashed; edges within the base and within the added paths or cycles are solid. To check girth directly, the bipartite incidence graph has no four-cycle because no two rows of Table~\ref{tab:core} share two neighbors. Adding a matching cannot create a triangle: no row contains both endpoints of a matching edge. A four-cycle using matching edges would require either an incidence edge within a bipartition class or a vertex incident to two matching edges, both impossible. Finally, $1,11,6,13,14,1$ is a five-cycle. Thus $g(\G{16})=5$.

\begin{theorem}\label{thm:twocover}
The graph $\G{16}$ has 32 proper three-colorings up to color permutation. The set $A$ is monochromatic in 20 of these colorings, as is $B$; both are monochromatic simultaneously in eight of the 32 colorings. Thus $A,B$ form a monochromatic four-set cover. No independent four-set is monochromatic in every three-coloring, so the four-set covering number of $\G{16}$ is two.
\end{theorem}

\section{The graph on 30 vertices}\label{sec:g30}
To $A$ and $B$ append two seven-cycles. Their consecutive vertex labels are $17,\ldots,23$ and $24,\ldots,30$. Their anchors, in those orders, are
\begin{equation}\label{eq:g30anchors}
(1,2,3,1,2,3,4),\qquad (5,6,7,5,6,7,8).
\end{equation}
Together with the 28 core edges these formulas specify all 56 edges of $\G{30}$.

For any realization $p$, set
\begin{equation}\label{eq:sepgap}
\sep(p)=\min_{u<v}\|p_u-p_v\|,\qquad
\gap(p)=\min_{\{u,v\}\notin E,\ u<v}\bigl|\|p_u-p_v\|-1\bigr|.
\end{equation}
The nonedge gap measures distance from unit length. Positive separation proves distinctness, and a positive gap excludes unintended unit pairs.
\begin{theorem}\label{thm:g30}
The graph $\G{30}$ has girth five and chromatic number four and admits a faithful unit-distance realization in $\R^2$ with
\[
\sep(p)>0.241027,\qquad \gap(p)>0.0052869.
\]
Here $\sep$ is the minimum distance between distinct vertices, and $\gap$ is the minimum of $\bigl|\|p(u)-p(v)\|-1\bigr|$ over nonedges.
\end{theorem}
\begin{proof}
By Theorem~\ref{thm:twocover}, a three-coloring would make $A$ or $B$ monochromatic, forcing its attached odd cycle to use only two colors. The independent anchors and their spacing in~\eqref{eq:g30anchors} exclude triangles and quadrilaterals; a five-cycle of the core remains. A four-coloring follows by greedy extension over each cycle. The geometric assertions follow from the Banach proof in Section~\ref{sec:certification}, using the center coordinates in Table~\ref{tab:g30centers}.
\end{proof}

\par
\begin{figure}[!htbp]
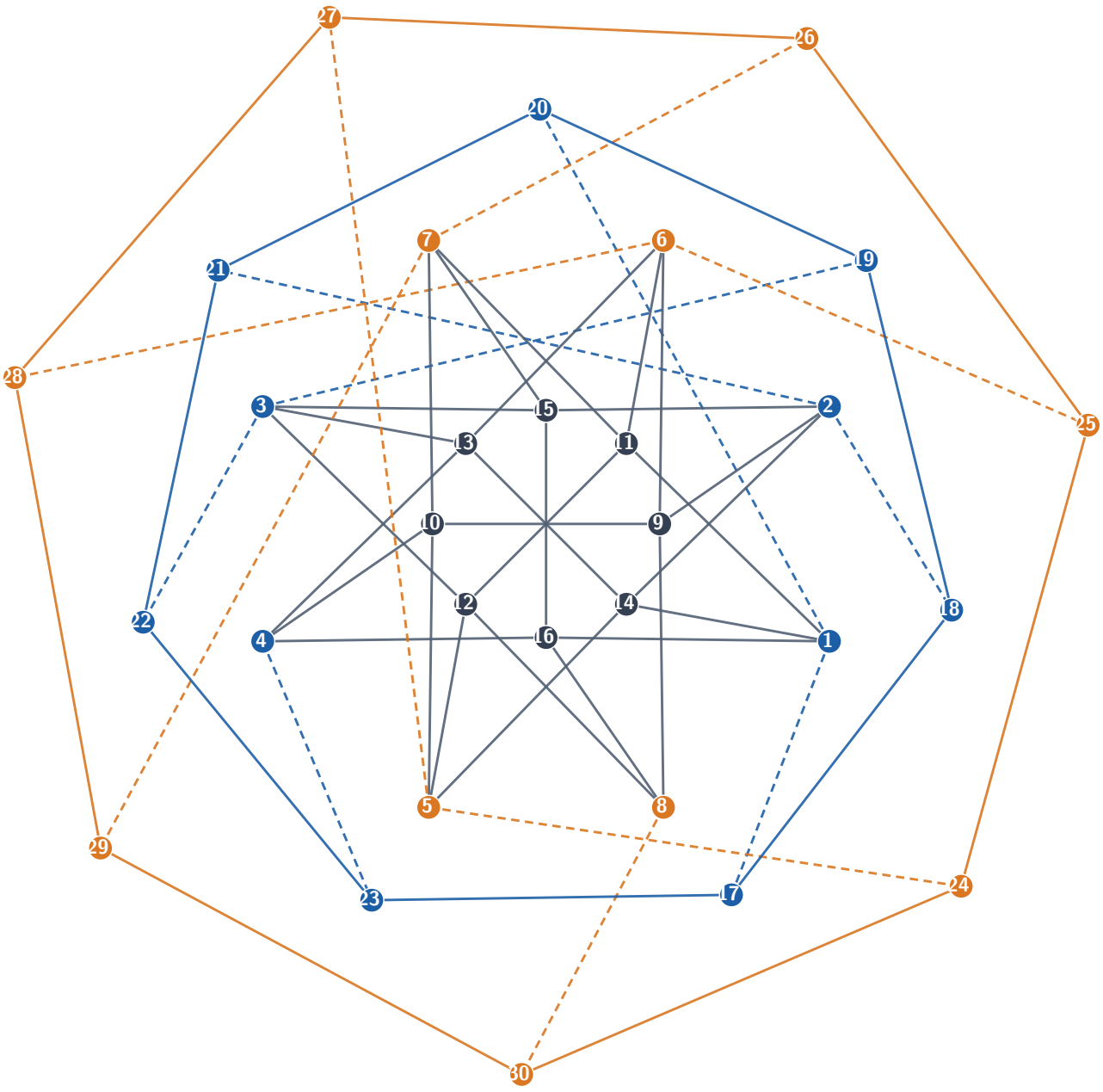
\centering
\adjustbox{width=.82\textwidth}{%
}
\caption{A schematic of $\G{30}$ with the octagonal $\G{16}$ fixed. The cycle $17,\ldots,23$ and its dashed attachment edges are blue; $24,\ldots,30$ and its dashed attachments are orange. The two seven-cycles are regular heptagons in this schematic; the edges are not required to have unit length.}\label{fig:30nice}
\end{figure}
\par
\begin{figure}[!htbp]
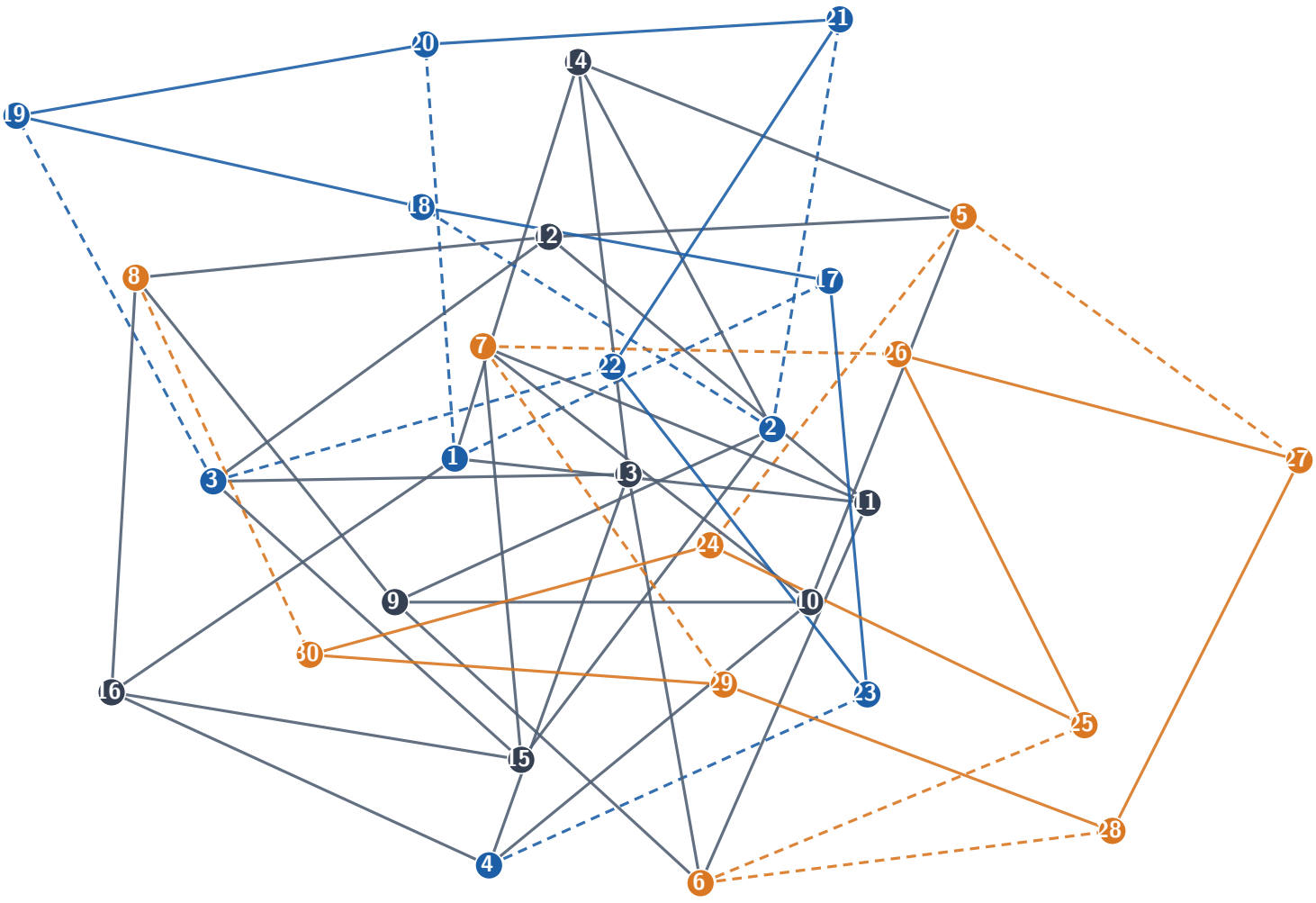
\centering
\captionsetup{skip=1pt}
\adjustbox{width=.82\textwidth}{%
%
}
\caption{The certified faithful unit-distance realization of $\G{30}$ with minimum separation greater than $0.241027$. Labels and colors agree with Figure~\ref{fig:30nice}; connecting edges are dashed, and every displayed edge has length exactly one.}\label{fig:30unit}
\end{figure}
\par

\section{An exact embedding of the thirty vertex graph}\label{sec:certification}
We prove the geometric assertion for $G_{30}$ in detail. All decimal numbers used as box centers or fixed coordinates in this section denote exact rational numbers. The exact realization will be a root of polynomial equations, rather than the rounded coordinate list itself.

\subsection{Banach's contraction theorem}
\begin{samepage}
\begin{theorem}[Banach's contraction theorem]\label{thm:banach}
Let $(X,d)$ be a nonempty complete metric space. Suppose $T:X\to X$ satisfies
\[
d(Tx,Ty)\le q\,d(x,y)\qquad(x,y\in X)
\]
for a constant $0\le q<1$. Then $T$ has a unique fixed point $x^*\in X$.
\end{theorem}
\end{samepage}
We use the maximum norm $\|z\|_\infty=\max_i|z_i|$ and the induced matrix norm $\|A\|_\infty=\max_i\sum_j|A_{ij}|$.

\subsection{The fifty five equations and their Jacobian}
Fix
\[
p_9=(0,0),\qquad p_{10}=(1,0),\qquad x_{11}=1.13841313.
\]
There are 60 scalar coordinates. These five fixed scalars leave 55 variables. List the free coordinates in vertex order, with $x_i$ before $y_i$ whenever both are free, and call the resulting vector $z\in\mathbb R^{55}$. The edge $\{9,10\}$ already has length one. For each of the other 55 edges $\{u,v\}$, in lexicographic order, impose
\begin{equation}\label{eq:edgeequation}
F_{uv}(z)=(x_u-x_v)^2+(y_u-y_v)^2-1=0.
\end{equation}
Thus $F:\mathbb R^{55}\to\mathbb R^{55}$ is a square polynomial system over $\mathbb Q$. The additional pin $x_{11}$ selects one realization; it is not a consequence of the graph.

Let $z_0$ be the vector of free coordinates obtained from the rational centers in Table~\ref{tab:g30centers}.
Every Jacobian entry is specified by
\begin{equation}\label{eq:jentries}
\frac{\partial F_{uv}}{\partial x_i}
=\begin{cases}
2(x_u-x_v),&i=u,\\
-2(x_u-x_v),&i=v,\\
0,&i\notin\{u,v\},
\end{cases}
\hspace{0.3em}
\frac{\partial F_{uv}}{\partial y_i}
=\begin{cases}
2(y_u-y_v),&i=u,\\
-2(y_u-y_v),&i=v,\\
0,&i\notin\{u,v\}.
\end{cases}
\end{equation}
retaining only columns for free coordinates. This formula and the printed centers define the rational matrix $J_0=DF(z_0)$ exactly.
\begin{table}[H]\centering\footnotesize
\setlength{\tabcolsep}{2pt}\renewcommand{\arraystretch}{1.06}
\begin{tabular*}{\linewidth}{@{\extracolsep{\fill}}rll@{\hspace{1em}}rll@{}}\toprule
$v$&$x$ center&$y$ center&$v$&$x$ center&$y$ center\\\midrule
1&\texttt{0.144153714935}&\texttt{0.345769813928}&16&\texttt{-0.682386892019}&\texttt{-0.217107281943}\\
2&\texttt{0.908994083223}&\texttt{0.416809017016}&17&\texttt{1.047933641961}&\texttt{0.773767294651}\\
3&\texttt{-0.437455822148}&\texttt{0.290996674789}&18&\texttt{0.0638182757}&\texttt{0.951297421359}\\
4&\texttt{0.226604016316}&\texttt{-0.633923222813}&19&\texttt{-0.911655269512}&\texttt{1.171414123571}\\
5&\texttt{1.369632767685}&\texttt{0.929177925402}&20&\texttt{0.073467114724}&\texttt{1.343268387637}\\
6&\texttt{0.736194401153}&\texttt{-0.676770126196}&21&\texttt{1.071652053968}&\texttt{1.403491531584}\\
7&\texttt{0.212333699753}&\texttt{0.616102101485}&22&\texttt{0.523707497201}&\texttt{0.566976879764}\\
8&\texttt{-0.624277179028}&\texttt{0.781202920978}&23&\texttt{1.137902687589}&\texttt{-0.222177267475}\\
9&\texttt{0}$^\ast$&\texttt{0}$^\ast$&24&\texttt{0.759615551999}&\texttt{0.136789765112}\\
10&\texttt{1}$^\ast$&\texttt{0}$^\ast$&25&\texttt{1.660977802622}&\texttt{-0.296276157297}\\
11&\texttt{1.13841313}$^\ast$&\texttt{0.238773479628}&26&\texttt{1.21215778898}&\texttt{0.597346019774}\\
12&\texttt{0.370854938603}&\texttt{0.879752748263}&27&\texttt{2.178959914701}&\texttt{0.341819798615}\\
13&\texttt{0.562399411345}&\texttt{0.308011728591}&28&\texttt{1.72823383377}&\texttt{-0.550842511538}\\
14&\texttt{0.441183811637}&\texttt{1.300637931342}&29&\texttt{0.792365946167}&\texttt{-0.198491412557}\\
15&\texttt{0.304313165325}&\texttt{-0.379658802504}&30&\texttt{-0.205052244132}&\texttt{-0.126679479976}\\
\bottomrule\end{tabular*}
\caption{Exact rational center coordinates for $G_{30}$. Starred coordinates are fixed exactly; the free coordinates lie within $10^{-11}$ of their centers.}\label{tab:g30centers}
\end{table}

Exact rational elimination gives a matrix $B$ satisfying $BJ_0=I_{55}$. It also gives the strict bounds
\begin{equation}\label{eq:g30bounds}
M:=\|B\|_\infty<215,\qquad
\eta:=\|BF(z_0)\|_\infty<5\cdot10^{-13}.
\end{equation}
These are finite rational calculations. The supplementary directory \path{G30_exact_inverse} stores the entries of $B$, the ordered variable and equation lists, and a verifier that reconstructs $F,J_0$ and checks $BJ_0=I$ entry by entry. Consequently invertibility is checked exactly, without relying on a numerical inverse. For orientation, the computed values are approximately $M=214.64328901$ and $\eta=4.98850258\cdot10^{-13}$; only the rational inequalities are used.

\subsection{A contraction on an explicit closed box}
Put
\[
r=10^{-11},\qquad X=\{z:\|z-z_0\|_\infty\le r\},\qquad T(z)=z-BF(z).
\]
The set $X$ is nonempty and closed in $\mathbb R^{55}$, hence complete. An edge polynomial involves at most four free coordinates. A difference of two scalar coordinates varies by at most $2r$ on $X$, so each of its Jacobian entries varies by at most $4r$. There are at most four nonzero entries per row. Therefore
\[
\|DF(z)-J_0\|_\infty\le16r\qquad(z\in X).
\]
Since $BJ_0=I$ exactly,
\[
\|DT(z)\|_\infty=\|I-BDF(z)\|_\infty
\le16Mr=:q<3.5\cdot10^{-8}<1.
\]
Integrating the derivative along a segment in the convex box proves $\|T(z)-T(w)\|_\infty\le q\|z-w\|_\infty$. Moreover,
\[
\begin{aligned}
\|T(z)-z_0\|_\infty
&\le\|T(z)-T(z_0)\|_\infty+\|BF(z_0)\|_\infty\\
&\le qr+\eta<3.5\cdot10^{-19}+5\cdot10^{-13}\\
&<10^{-11}=r.
\end{aligned}
\]
Thus $T$ maps $X$ into itself and is a contraction there. Banach's theorem gives a unique fixed point $z^*$. The square matrix $B$ is invertible because $BJ_0=I$. Hence $T(z^*)=z^*$ implies $F(z^*)=0$. Conversely every zero of $F$ in $X$ is a fixed point, so the zero is unique. Together with the fixed edge $\{9,10\}$, all 56 edges have length exactly one.

\subsection{Distinct vertices and faithfulness}
It remains to exclude coincident vertices and unintended unit distances. Write $c_u$ for the two rational center coordinates at vertex $u$. For a pair $u<v$, let $d_x=c_{u,x}-c_{v,x}$, $d_y=c_{u,y}-c_{v,y}$, and $s=d_x^2+d_y^2$. Each actual coordinate differs from its center by at most $r$, with the fixed coordinates having error zero. A uniform bound is therefore
\[
\left|\|p_u-p_v\|^2-s\right|
\le4r(|d_x|+|d_y|)+8r^2=:e_{uv}.
\]
This follows by expanding $(d_x+\Delta_x)^2+(d_y+\Delta_y)^2$, where $|\Delta_x|,|\Delta_y|\le2r$.

For all $\binom{30}{2}=435$ pairs, direct rational evaluation verifies
\[
s-e_{uv}>(0.241027)^2.
\]
For each of the $435-56=379$ nonedges it verifies one of
\[
s+e_{uv}<(1-0.0052869)^2,
\qquad
s-e_{uv}>(1+0.0052869)^2.
\]
Thus all vertices are distinct, and every nonedge has distance different from one. In particular the exact embedding is faithful, with the bounds in Theorem~\ref{thm:g30}.

The same Jacobian estimate gives $\|I-BDF(z^*)\|_\infty<1$, so $DF(z^*)$ is nonsingular. The isolated nonsingular root of this rational polynomial system has real algebraic coordinates. The equations, the rational center, the fixed scalars, and the radius $r$ consequently give an exact algebraic specification of the embedding. This completes the proof of its existence.

\section{An exhaustive census and four one-covered graphs}\label{sec:g21}
We enumerated all nonisomorphic simple graphs with 21 vertices, 39 edges, minimum degree at least three, and girth five. The enumeration used \texttt{geng} from nauty~\cite{McKayPiperno} in 256 disjoint parts:
\begin{lstlisting}
geng -t -f -d3 -D6 21 39:39 r/256    (r = 0,...,255).
\end{lstlisting}
The flags exclude triangles and quadrilaterals and impose the stated degree and edge bounds. The maximum-degree bound six is automatic. If a vertex has degree $d$, its first two neighborhoods in a girth-five graph with minimum degree three contain at least $1+d+2d$ distinct vertices. Thus $1+3d\le21$ and $d\le6$. No admissible graph is omitted by this bound. Exact-girth testing excluded none of the generated graphs.

\begin{theorem}[Computer-assisted census]\label{thm:census21}
There are exactly $58\,002\,517$ isomorphism classes in this census. Every graph is three-colorable. Exactly four graphs have a one-cover by an independent four-set, and in each of the four the forced four-set is unique.
\end{theorem}
The streaming test enumerated proper three-colorings with color-name normalization and intersected the families of monochromatic four-subsets. A separate checker using fixed vertex order agreed on every generated graph. The final audit confirms completion of all 256 parts and absence of repeated graph6 encodings. The generation commands, source, part counts and audit records accompany the paper. The theorem is confined to this exact edge count and minimum-degree condition; it is not a census of all graphs of order 21.

\subsection{Complete definitions of the four graphs}
Name the four graphs $\G{21a},\G{21b},\G{21c},\G{21d}$. All share the induced core $\G{16}$ on $1,\ldots,16$. Add vertices $17,\ldots,21$, the six edges of the path
\[
13-17-18-19-20-21-14,
\]
and five anchor edges $\{a_j,17+j\}$ for $j=0,\ldots,4$, using Table~\ref{tab:21}. Thus each graph has $28+6+5=39$ edges. Their unique forced independent four-set is always $A=\{1,2,3,4\}$.
\begin{table}[H]\centering
\begin{adjustbox}{max width=\linewidth}\begin{tabular}{ccc}\toprule
Graph&Anchors of $17,18,19,20,21$&Three-colorings\\\midrule
$\G{21a}$&8,7,6,8,7&22\\
$\G{21b}$&8,5,7,6,8&30\\
$\G{21c}$&7,8,5,6,8&20\\
$\G{21d}$&8,5,6,7,8&20\\\bottomrule
\end{tabular}\end{adjustbox}
\caption{Five-vertex extensions of the common core. The last column counts colorings up to color permutation.}\label{tab:21}
\end{table}
These counts and the one-cover property can be checked without rerunning the census: extend the 32 core colorings over the five-vertex path and retain the assignments that satisfy the five anchor edges. The independent verifier supplied with the paper also enumerates all colorings directly and checks that the intersection of their monochromatic four-subsets is exactly $\{A\}$.

The five-vertex extension changes the covering requirement in a useful way. Every three-coloring of the core makes $A$ or $B$ monochromatic, whereas every three-coloring of any of the four 21-vertex extensions makes $A$ monochromatic. One attached seven-cycle therefore suffices for these bases, in place of the two used for $\G{30}$.

\subsection{The four graphs on 28 vertices}
For each $\G{21s}$, $s\in\{a,b,c,d\}$, add the cycle $22-23-\cdots-28-22$ and give its vertices the core anchors in Table~\ref{tab:28}. In every row the set of anchors is $A$, and the pattern has the form $a,b,c,a,b,c,d$ for an ordering of $A$. The explicit orders preserve the common-core labeling and the certified realizations.
\begin{table}[H]\centering
\begin{adjustbox}{max width=\linewidth}\begin{tabular}{ccc}\toprule
Graph&Anchors of $22,23,24,25,26,27,28$&Core roles $(a,b,c,d)$\\\midrule
$\G{28a}$&1,2,4,1,2,4,3&(1,2,4,3)\\
$\G{28b}$&2,3,1,2,3,1,4&(2,3,1,4)\\
$\G{28c}$&3,2,4,3,2,4,1&(3,2,4,1)\\
$\G{28d}$&3,4,2,3,4,2,1&(3,4,2,1)\\\bottomrule
\end{tabular}\end{adjustbox}
\caption{The seven-cycle attachments to the unique forced set $A$.}\label{tab:28}
\end{table}
\begin{theorem}\label{thm:g28}
Each $\G{28s}$ has 28 vertices, 53 edges, girth five and chromatic number four. All four admit faithful unit-distance realizations with the strict separation and nonedge-gap bounds in Table~\ref{tab:28bounds}.
\end{theorem}
\begin{proof}
The one-cover property forces all anchors of the added odd cycle to have one color in every three-coloring, excluding an extension. The displayed attachment orders create no triangle or quadrilateral because the anchors are independent and no repeated anchor occurs at cyclic distance one or two. A five-cycle of the base remains, and a three-coloring of the base extends over the new cycle with four colors. The four algebraic root specifications and verified certificate bounds are recorded in Appendix~\ref{app:coordinates}.
\end{proof}
The unit-distance core coordinates are chosen independently in these four realizations. A common combinatorial core does not mean that the same unit-distance coordinates extend to every graph. This distinction does not affect the fixed-core schematic comparisons.

The attachment adds seven cycle edges and seven edges to the base, giving $21+7=28$ vertices and $39+7+7=53$ edges. Repeated anchors do not identify any of the new vertices: all seven cycle vertices remain distinct. The different orders in Table~\ref{tab:28} specify the attachment used by each certified realization, while the same monochromatic-set obstruction applies to all four.

\par
\noindent\begin{minipage}{\linewidth}
\begin{table}[H]\centering\small
\begin{adjustbox}{max width=\linewidth}
\begin{tabular}{ccc}\toprule
Graph&$\sep(p)$, strict lower bound&$\gap(p)$, strict lower bound\\\midrule
$\G{28a}$&0.20909150&0.00501320\\
$\G{28b}$&0.17668079&0.00117599\\
$\G{28c}$&0.20165612&0.00067573\\
$\G{28d}$&0.18253706&0.00114792\\
\bottomrule\end{tabular}\end{adjustbox}
\caption{Certified bounds for the supplied 28-vertex realizations. The nonedge gap is the minimum distance from unit length, as defined in~\eqref{eq:sepgap}.}\label{tab:28bounds}
\end{table}

\begin{figure}[H]
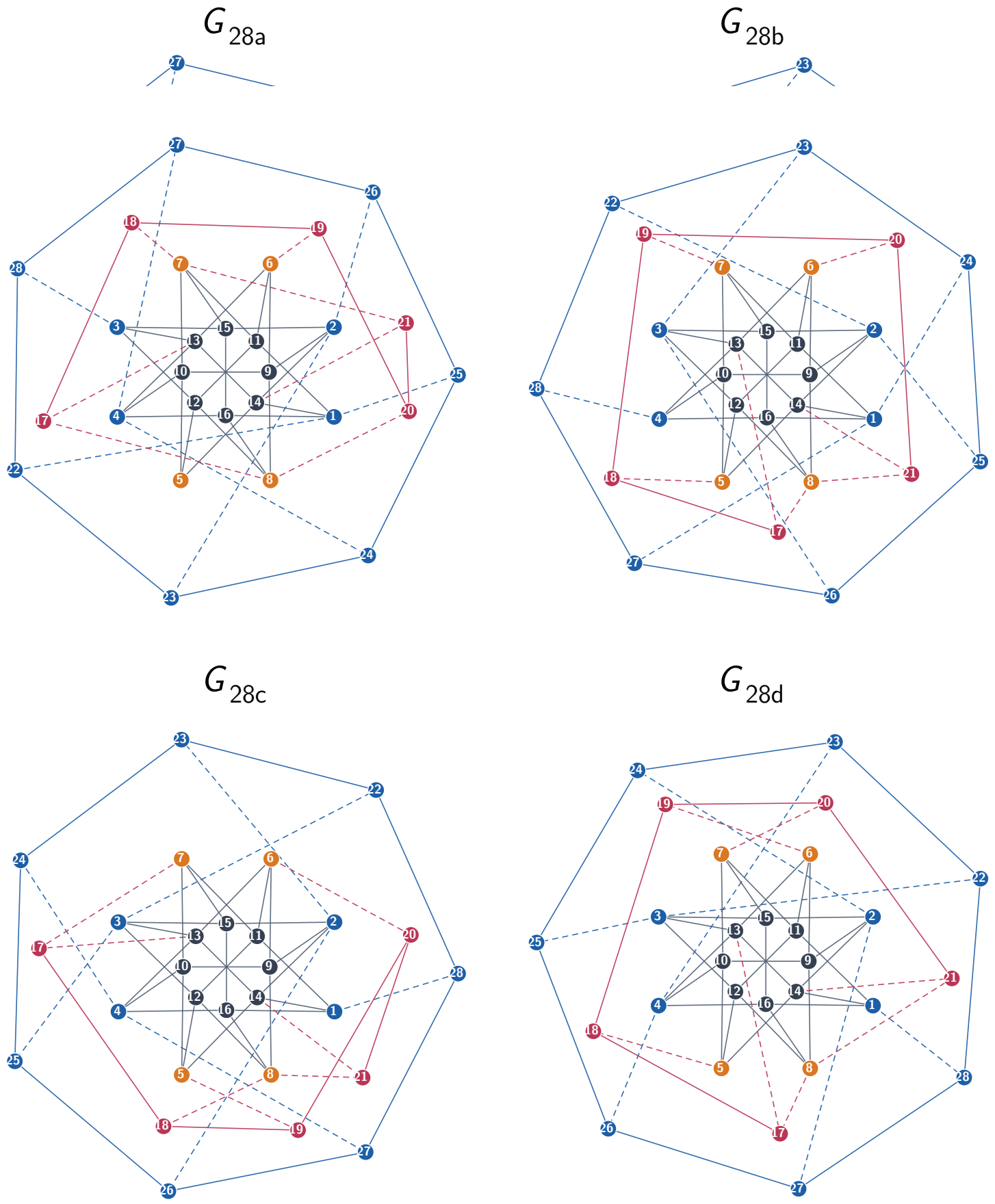
\centering
\captionsetup{skip=12pt}
\adjustbox{width=.82\textwidth,height=.85\textheight,keepaspectratio}{%
%
}
\caption{Schematic drawings of $\G{28a},\ldots,\G{28d}$, from top left to bottom right. Each retains its five-vertex crimson extension and receives a blue seven-cycle attached to $A$. The same octagonal core coordinates are used in all four panels; each added cycle is drawn as a regular heptagon.}\label{fig:28nice}
\end{figure}
\end{minipage}\par
\par

\par
\begin{figure}[H]
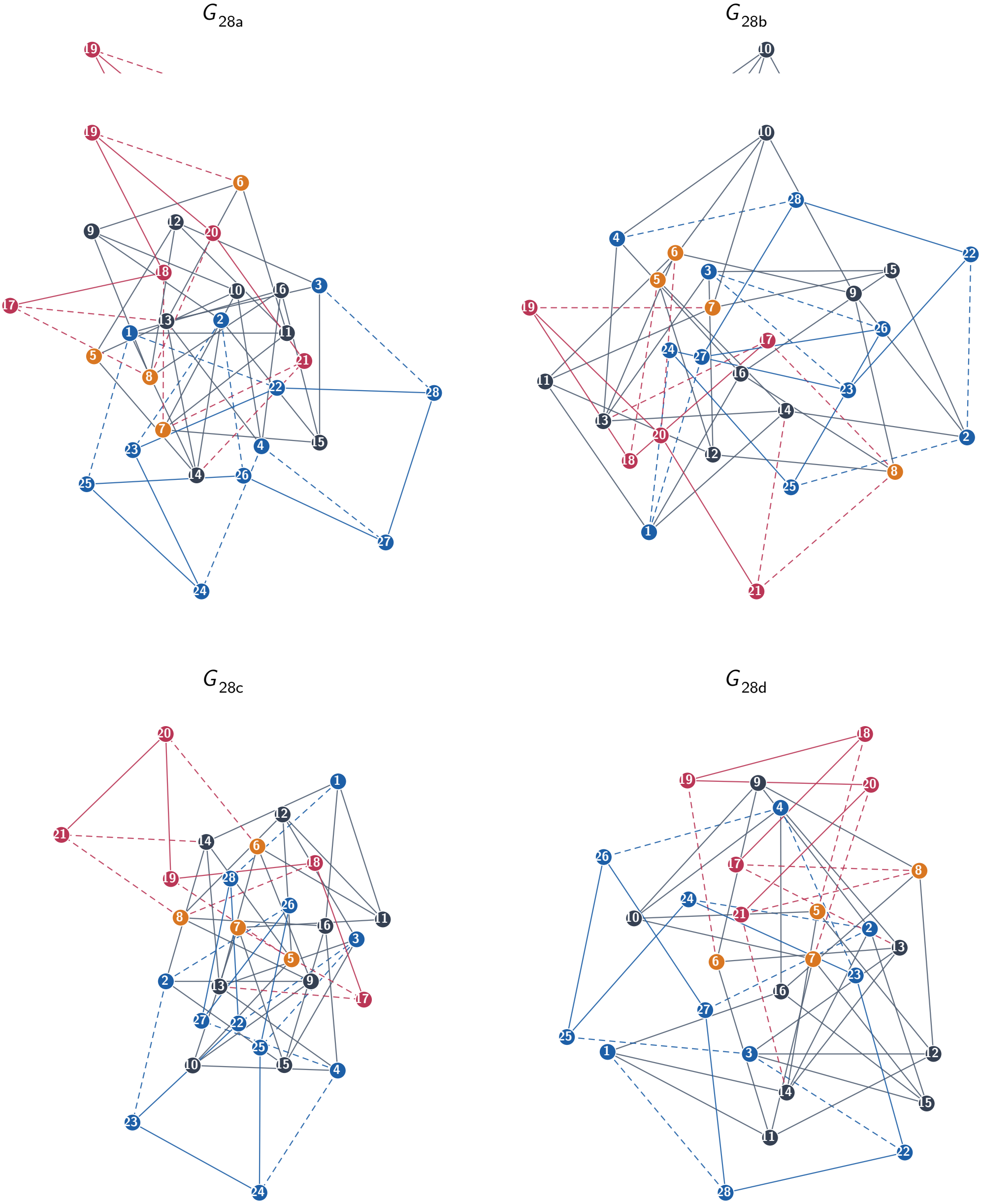
\centering
\captionsetup{skip=12pt}
\makebox[\linewidth][c]{%
\adjustbox{width=1.095\textwidth,height=.97\textheight,keepaspectratio}{%
%
}}
\caption{Faithful unit-distance realizations of the four 28-vertex graphs, in the same order as Figure~\ref{fig:28nice}. The slate core, crimson five-vertex extensions and blue seven-cycle gadgets have the same labels and colors as Figure~\ref{fig:28nice}. Each panel has its own unit-distance realization of the core.}\label{fig:28unit}
\end{figure}
\par

\FloatBarrier
\section{Eight graphs on 27 vertices}\label{sec:g27}
We next searched for all graphs with 27 vertices, 51 edges, minimum degree at least three, girth five and chromatic number four that contain this specified $\G{16}$ as an induced subgraph. The copy of the core is fixed during generation, but final isomorphism rejection does not distinguish that copy.

\begin{theorem}[Computer-assisted census]\label{thm:census27}
There are exactly eight isomorphism classes satisfying these conditions. All eight admit faithful unit-distance realizations in $\R^2$. Each has degree sequence $3^{12}4^{11}5^2 6^2$.
\end{theorem}
For clarity about the search scope, the condition of containing $\G{16}$ as a subgraph already forces it to be induced in a graph of girth at least five. A breadth-first check of Table~\ref{tab:core} gives diameter three. Adding an edge between two nonadjacent core vertices would therefore complete a triangle or quadrilateral. No maximum-degree-five restriction was imposed in this census; the actual outputs have vertices of degree six.

\subsection{Enumeration and completeness}
Let $H$ be the graph induced by the eleven vertices outside the core. The command \texttt{geng -t -f -q 11} produces the 2,963 nonisomorphic possibilities for $H$, including disconnected ones. If $H$ has $r$ edges, its attachment to the 28-edge core requires exactly $23-r$ edges. At an outside vertex, its core neighbors must be mutually at distance at least three in the core. Exhaustive inspection of the $2^{16}$ subsets yields precisely 45 allowed sets: the empty set, 16 singletons, 20 pairs and eight triples; no larger set is possible.

If outside vertices $x,y$ have core-neighbor sets $S_x,S_y$, the additional constraints excluding triangles and quadrilaterals are:
\begin{enumerate}
\item If $\{x,y\}\in E(H)$, then $S_x\cap S_y=\varnothing$ and no core edge joins $S_x$ to $S_y$.
\item If $x,y$ have a common neighbor in $H$, then $S_x\cap S_y=\varnothing$.
\item For every other pair, $|S_x\cap S_y|\le1$.
\end{enumerate}
Together with the within-set distance condition and $g(H)\ge5$, these are necessary and sufficient: they exhaust the distributions of at most four cycle vertices between the core and its complement. The enumerator imposes the exact edge budget and outside minimum degrees, reduces symmetries using the 48 core automorphisms, and tests the extension of every core coloring by exact list-coloring propagation. A separate four-coloring search accepts only graphs with $\chi=4$. Full nauty canonical labeling removes duplicate outputs. All 2,963 cases were completed. The supplied coverage record identifies every completed case, and independent verification checks the eight output graphs, their core copies, girths and colorings. The census claim concerns this induced-core class, not all graphs of order 27.

\subsection[Complete definitions of the eight graphs]{Complete definitions of $\G{27a},\ldots,\G{27h}$}
\begin{landscape}
\begin{figure}[H]
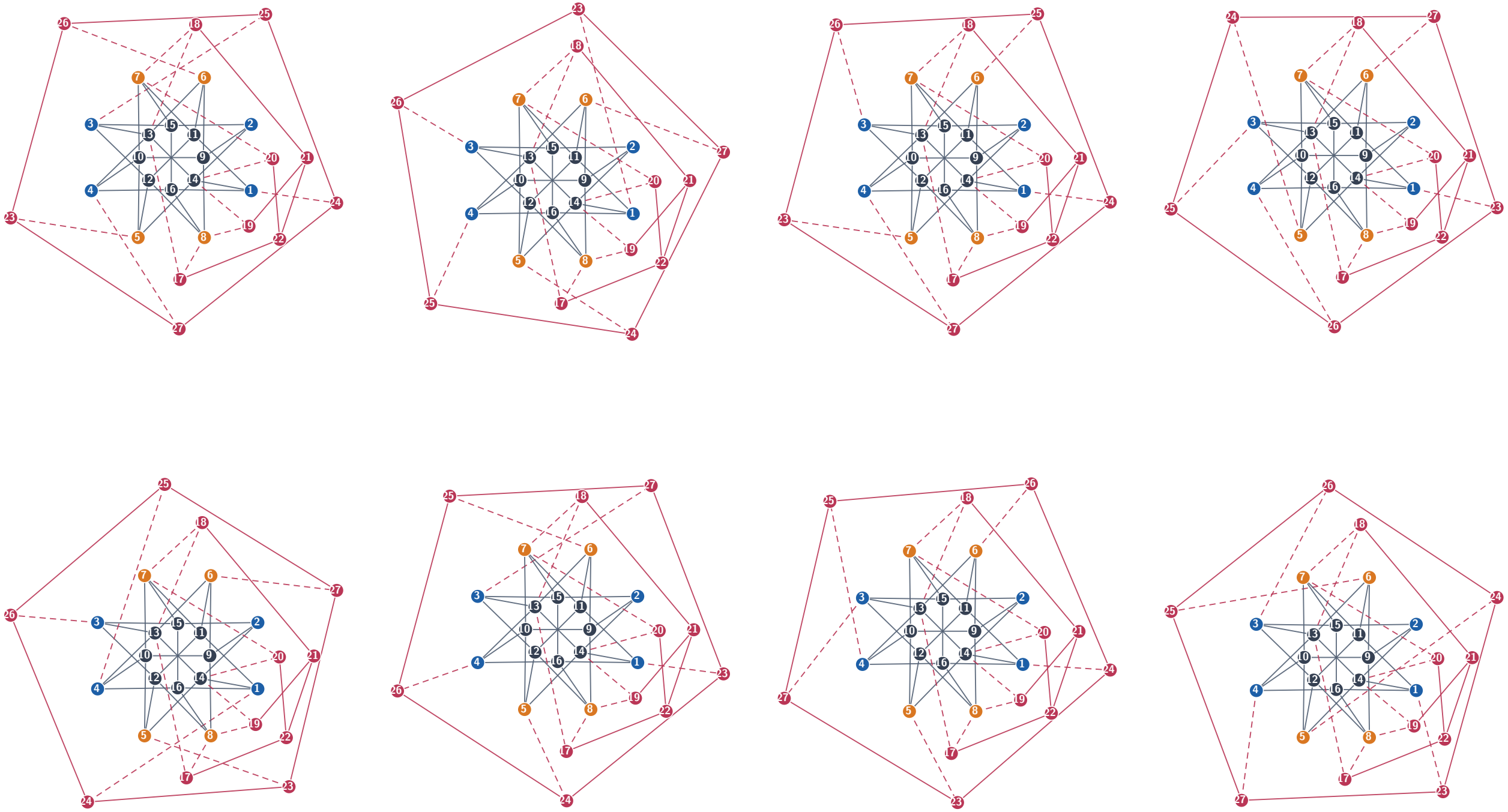
\centering
\adjustbox{width=.97\linewidth,height=.84\textwidth,keepaspectratio}{%
}
\caption{Schematic drawings of $\G{27a},\ldots,\G{27h}$, in reading order. Each uses the same octagonal core coordinates and the same drawing of the common six-vertex tree. Slate edges belong to $\G{16}$; the eleven added vertices and all added edges are crimson. Blue and orange identify $A$ and $B$. These are not unit-distance drawings.}\label{fig:27nice}
\end{figure}
\end{landscape}

Every graph is the union of $\G{16}$, a common six-vertex tree on $17,\ldots,22$, a five-cycle on $23,\ldots,27$, and the attachment edges described below. The tree edges are
\[
\{17,22\},\quad\{18,21\},\quad\{19,21\},\quad\{20,22\},\quad\{21,22\},
\]
and its eight edges to the core are
\[
\begin{gathered}
\{7,18\},\quad\{7,20\},\quad\{8,17\},\quad\{8,19\},\\
\{13,17\},\quad\{13,18\},\quad\{14,19\},\quad\{14,20\}.
\end{gathered}
\]
The five-cycle orders and the single core neighbor of each of its vertices are in Table~\ref{tab:27definition}. These formulas account for $28+5+8+5+5=51$ edges and distinguish all eight graphs without relying on a picture or graph6 numbering.
\begin{table}[H]\centering
\begin{adjustbox}{max width=\linewidth}\begin{tabular}{ccc}\toprule
Graph&Five-cycle order&Core neighbors of $23,24,25,26,27$\\\midrule
$\G{27a}$&23,26,25,24,27&5,1,3,6,4\\
$\G{27b}$&23,26,25,24,27&1,5,4,3,6\\
$\G{27c}$&23,26,25,24,27&5,1,6,3,4\\
$\G{27d}$&23,26,25,24,27&1,5,3,4,6\\
$\G{27e}$&23,24,26,25,27&5,1,4,3,6\\
$\G{27f}$&23,24,26,25,27&1,5,6,4,3\\
$\G{27g}$&23,24,26,25,27&5,1,4,6,3\\
$\G{27h}$&23,24,26,25,27&1,5,6,3,4\\\bottomrule
\end{tabular}\end{adjustbox}
\caption{Complete remaining data for the eight 27-vertex graphs. Each listed cycle closes from its last vertex to its first.}\label{tab:27definition}
\end{table}
The numerical realization search was followed by rational certification. The latter, not a tolerance on edge lengths, establishes all eight unit-distance existence claims. Figures~\ref{fig:27nice} and~\ref{fig:27unit} show the schematic and unit-distance drawings; Table~\ref{tab:27bounds} gives the bounds for each realization.
\par
\par
\begin{landscape}
\setlength{\intextsep}{3pt}
\begin{figure}[H]
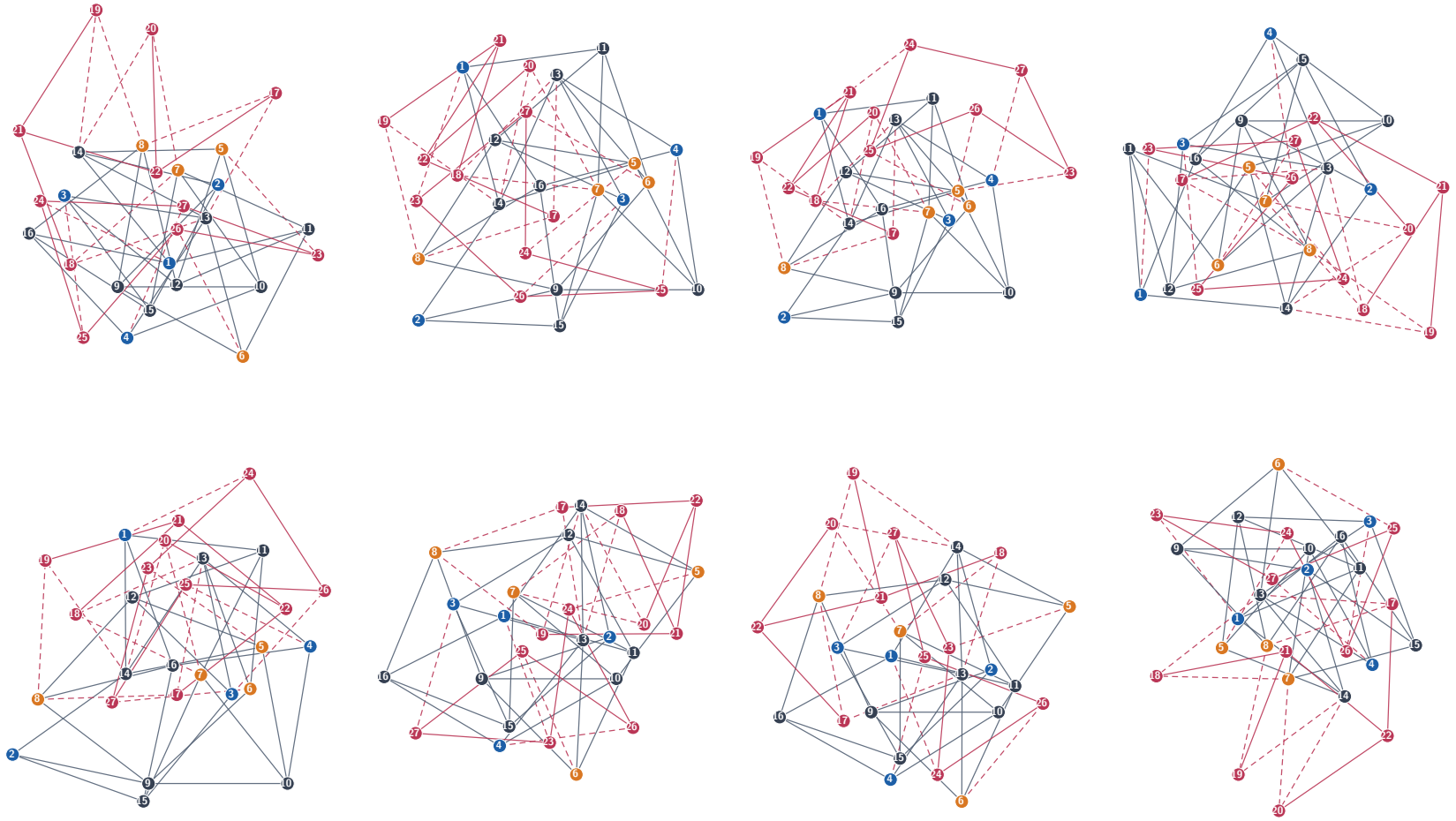
\centering
\adjustbox{width=.94\linewidth,height=.55\textwidth,keepaspectratio}{%
}
\caption{Faithful unit-distance realizations of $\G{27a},\ldots,\G{27h}$, in the same order and colors as Figure~\ref{fig:27nice}. Each panel has its own core geometry. Every edge has length one; all vertices are distinct and every nonedge is nonunit.}\label{fig:27unit}
\end{figure}
\begin{table}[H]\centering\footnotesize
\begin{adjustbox}{max width=\linewidth}\begin{tabular}{ccc@{\qquad}ccc}\toprule
Graph&$\sep(p)>$&$\gap(p)>$&Graph&$\sep(p)>$&$\gap(p)>$\\\midrule
$\G{27a}$&0.15139147&0.00939379&$\G{27e}$&0.13333741&0.00669127\\
$\G{27b}$&0.16713226&0.00540337&$\G{27f}$&0.14131377&0.00545382\\
$\G{27c}$&0.16713226&0.00288364&$\G{27g}$&0.18153090&0.00141091\\
$\G{27d}$&0.13287833&0.00646749&$\G{27h}$&0.15005230&0.00032742\\
\bottomrule\end{tabular}\end{adjustbox}
\caption{Strict certified bounds for all eight realizations. Here $\gap(p)$ is the minimum of $|\|p(u)-p(v)\|-1|$ over nonedges.}\label{tab:27bounds}
\end{table}

\end{landscape}
\par

\par
\part{Girth six}
\section{Blanche Descartes and the classical girth six example}
For girth six, the classical Descartes construction~\cite{Descartes48} uses 19 independent foundation vertices. For every seven-element subset, introduce a disjoint seven-cycle and join it bijectively to that subset. Its order is
\[
19+7\binom{19}{7}=352735.
\]
Any three-coloring of 19 vertices has a monochromatic seven-set, whose attached cycle would have to be two-colored. Giving all foundation vertices one color and each seven-cycle the other three proves that the chromatic number is exactly four.

A cycle contained in an attachment has length seven. Any other cycle must visit at least two attachments, because the foundation has no edges and each attachment vertex has just one foundation neighbor. Each excursion has at least three edges, so no cycle has length less than six. To see that a six-cycle exists, count pairs of foundation anchors that occur consecutively around an attachment. There are $7\binom{19}{7}$ such occurrences but only $\binom{19}{2}$ pairs. Some pair $\{a,b\}$ therefore occurs in two different attachments. The two paths of length three from $a$ to $b$ give a six-cycle. Thus the girth is exactly six.

This 352735-vertex abstract graph dates to Descartes's 1948 solution; the general recursive method appeared again in 1954~\cite{Descartes54}. Wormald suggested adapting his metric method to it~\cite{Wormald}, and O'Donnell's geometric machinery supplies its unit distance realization; see~\cite{OD,Soifer}, especially the discussion at the end of Chapter~14 in the latter. The foundation size and odd cycle length are both larger than in the girth-five specialization. An even-cycle replacement would not give the same coloring obstruction.

Our constructions replace the independent foundation by a cubic base and cover all its three-colorings with suitable independent five-sets. The repeated-anchor nine-cycle pattern below preserves girth six. It leads to graphs on 715 and 672 vertices.
The existence problem in greater generality has a long history. O'Donnell established four-chromatic unit distance graphs of arbitrarily large girth~\cite{OD,OD1,OD2}. Buci\'c and Davies obtained exponential chromatic lower bounds in higher dimensions with arbitrary girth~\cite{BD}. Tomon proved that every chromatic number attained by a finite unit distance graph in $\mathbb R^d$, $d\ge2$, is attained faithfully with any prescribed lower bound on girth~\cite[Theorem~1.3]{Tomon}. Our purpose is to give small concrete examples with complete finite verification data.

\clearpage
\section{The nine-cycle attachment}\label{six:sec:lemma}
We write $\dist_B(u,v)$ for distance in a base graph $B$.
\begin{definition}
A five-element independent set $S\subseteq V(B)$ is \emph{good} if it has an ordering $(a,b,c,d,e)$ satisfying
\begin{equation}\label{six:eq:good}
\dist_B(a,b),\ \dist_B(b,c),\ \dist_B(c,d),\ \dist_B(d,e),\
\dist_B(a,d),\ \dist_B(a,e)\ \geq3.
\end{equation}
Such an ordering is called admissible.
\end{definition}

For an admissible ordering, introduce new vertices $p_0,\ldots,p_8$, add the cycle $p_0p_1\cdots p_8p_0$, and join $p_j$ to the corresponding entry of
\begin{equation}\label{six:eq:pattern}
(q_0,\ldots,q_8)=(a,b,c,d,a,b,c,d,e).
\end{equation}
These nine edges to the base are the \emph{spokes}. Each attachment adds nine vertices and eighteen edges. Distinct attachments have disjoint new vertices, even when their anchor sets intersect.

\begin{figure}[htbp]\centering
\adjustbox{width=.82\linewidth}{%
\begin{tikzpicture}[x=1bp,y=1bp]
\path[use as bounding box] (0,0) rectangle (489.6,266.4);
\begin{scope}[overlay]
\clip (0,0) rectangle (489.6,266.4);
\path[draw={rgb,1:red,0;green,0.4471;blue,0.698},line width=1.7bp,line cap=butt,line join=round] (244.8,188.5175) -- (173.6852,169.4854);
\path[draw={rgb,1:red,0;green,0.4471;blue,0.698},line width=1.7bp,line cap=butt,line join=round] (173.6852,169.4854) -- (135.8459,121.2944);
\path[draw={rgb,1:red,0;green,0.4471;blue,0.698},line width=1.7bp,line cap=butt,line join=round] (135.8459,121.2944) -- (148.9874,66.4937);
\path[draw={rgb,1:red,0;green,0.4471;blue,0.698},line width=1.7bp,line cap=butt,line join=round] (148.9874,66.4937) -- (206.9606,30.725);
\path[draw={rgb,1:red,0;green,0.4471;blue,0.698},line width=1.7bp,line cap=butt,line join=round] (206.9606,30.725) -- (282.6394,30.725);
\path[draw={rgb,1:red,0;green,0.4471;blue,0.698},line width=1.7bp,line cap=butt,line join=round] (282.6394,30.725) -- (340.6126,66.4937);
\path[draw={rgb,1:red,0;green,0.4471;blue,0.698},line width=1.7bp,line cap=butt,line join=round] (340.6126,66.4937) -- (353.7541,121.2944);
\path[draw={rgb,1:red,0;green,0.4471;blue,0.698},line width=1.7bp,line cap=butt,line join=round] (353.7541,121.2944) -- (315.9148,169.4854);
\path[draw={rgb,1:red,0;green,0.4471;blue,0.698},line width=1.7bp,line cap=butt,line join=round] (315.9148,169.4854) -- (244.8,188.5175);
\path[draw={rgb,1:red,0.5333;green,0.5334;blue,0.5333},line width=0.8bp,line cap=butt,line join=round,dash pattern=on 3bp off 2bp] (244.8,188.5175) -- (62.5778,185.2635);
\path[draw={rgb,1:red,0.5333;green,0.5334;blue,0.5333},line width=0.8bp,line cap=butt,line join=round,dash pattern=on 3bp off 2bp] (173.6852,169.4854) -- (62.5778,29.073);
\path[draw={rgb,1:red,0.5333;green,0.5334;blue,0.5333},line width=0.8bp,line cap=butt,line join=round,dash pattern=on 3bp off 2bp] (135.8459,121.2944) -- (427.0222,29.073);
\path[draw={rgb,1:red,0.5333;green,0.5334;blue,0.5333},line width=0.8bp,line cap=butt,line join=round,dash pattern=on 3bp off 2bp] (148.9874,66.4937) -- (427.0222,185.2635);
\path[draw={rgb,1:red,0.5333;green,0.5334;blue,0.5333},line width=0.8bp,line cap=butt,line join=round,dash pattern=on 3bp off 2bp] (206.9606,30.725) -- (62.5778,185.2635);
\path[draw={rgb,1:red,0.5333;green,0.5334;blue,0.5333},line width=0.8bp,line cap=butt,line join=round,dash pattern=on 3bp off 2bp] (282.6394,30.725) -- (62.5778,29.073);
\path[draw={rgb,1:red,0.5333;green,0.5334;blue,0.5333},line width=0.8bp,line cap=butt,line join=round,dash pattern=on 3bp off 2bp] (340.6126,66.4937) -- (427.0222,29.073);
\path[draw={rgb,1:red,0.5333;green,0.5334;blue,0.5333},line width=0.8bp,line cap=butt,line join=round,dash pattern=on 3bp off 2bp] (353.7541,121.2944) -- (427.0222,185.2635);
\path[draw={rgb,1:red,0.5333;green,0.5334;blue,0.5333},line width=0.8bp,line cap=butt,line join=round,dash pattern=on 3bp off 2bp] (315.9148,169.4854) -- (244.8,237.327);
\path[fill={rgb,1:red,1;green,1;blue,1},draw={rgb,1:red,0;green,0.4471;blue,0.698},line width=1bp,line cap=butt,line join=round] (244.8,183.2734) .. controls (246.1907,183.2734) and (247.5247,183.826) .. (248.5081,184.8094) .. controls (249.4915,185.7928) and (250.0441,187.1267) .. (250.0441,188.5175) .. controls (250.0441,189.9082) and (249.4915,191.2422) .. (248.5081,192.2256) .. controls (247.5247,193.209) and (246.1907,193.7615) .. (244.8,193.7615) .. controls (243.4093,193.7615) and (242.0753,193.209) .. (241.0919,192.2256) .. controls (240.1085,191.2422) and (239.556,189.9082) .. (239.556,188.5175) .. controls (239.556,187.1267) and (240.1085,185.7928) .. (241.0919,184.8094) .. controls (242.0753,183.826) and (243.4093,183.2734) .. (244.8,183.2734);
\path[fill={rgb,1:red,1;green,1;blue,1},draw={rgb,1:red,0;green,0.4471;blue,0.698},line width=1bp,line cap=butt,line join=round] (173.6852,164.2413) .. controls (175.076,164.2413) and (176.4099,164.7939) .. (177.3933,165.7773) .. controls (178.3767,166.7607) and (178.9293,168.0946) .. (178.9293,169.4854) .. controls (178.9293,170.8761) and (178.3767,172.2101) .. (177.3933,173.1935) .. controls (176.4099,174.1769) and (175.076,174.7294) .. (173.6852,174.7294) .. controls (172.2945,174.7294) and (170.9605,174.1769) .. (169.9771,173.1935) .. controls (168.9937,172.2101) and (168.4412,170.8761) .. (168.4412,169.4854) .. controls (168.4412,168.0946) and (168.9937,166.7607) .. (169.9771,165.7773) .. controls (170.9605,164.7939) and (172.2945,164.2413) .. (173.6852,164.2413);
\path[fill={rgb,1:red,1;green,1;blue,1},draw={rgb,1:red,0;green,0.4471;blue,0.698},line width=1bp,line cap=butt,line join=round] (135.8459,116.0503) .. controls (137.2366,116.0503) and (138.5706,116.6029) .. (139.554,117.5863) .. controls (140.5374,118.5697) and (141.0899,119.9037) .. (141.0899,121.2944) .. controls (141.0899,122.6851) and (140.5374,124.0191) .. (139.554,125.0025) .. controls (138.5706,125.9859) and (137.2366,126.5384) .. (135.8459,126.5384) .. controls (134.4551,126.5384) and (133.1212,125.9859) .. (132.1378,125.0025) .. controls (131.1544,124.0191) and (130.6018,122.6851) .. (130.6018,121.2944) .. controls (130.6018,119.9037) and (131.1544,118.5697) .. (132.1378,117.5863) .. controls (133.1212,116.6029) and (134.4551,116.0503) .. (135.8459,116.0503);
\path[fill={rgb,1:red,1;green,1;blue,1},draw={rgb,1:red,0;green,0.4471;blue,0.698},line width=1bp,line cap=butt,line join=round] (148.9874,61.2496) .. controls (150.3781,61.2496) and (151.7121,61.8022) .. (152.6954,62.7856) .. controls (153.6788,63.769) and (154.2314,65.1029) .. (154.2314,66.4937) .. controls (154.2314,67.8844) and (153.6788,69.2184) .. (152.6954,70.2018) .. controls (151.7121,71.1852) and (150.3781,71.7377) .. (148.9874,71.7377) .. controls (147.5966,71.7377) and (146.2626,71.1852) .. (145.2793,70.2018) .. controls (144.2959,69.2184) and (143.7433,67.8844) .. (143.7433,66.4937) .. controls (143.7433,65.1029) and (144.2959,63.769) .. (145.2793,62.7856) .. controls (146.2626,61.8022) and (147.5966,61.2496) .. (148.9874,61.2496);
\path[fill={rgb,1:red,1;green,1;blue,1},draw={rgb,1:red,0;green,0.4471;blue,0.698},line width=1bp,line cap=butt,line join=round] (206.9606,25.481) .. controls (208.3514,25.481) and (209.6853,26.0335) .. (210.6687,27.0169) .. controls (211.6521,28.0003) and (212.2047,29.3343) .. (212.2047,30.725) .. controls (212.2047,32.1157) and (211.6521,33.4497) .. (210.6687,34.4331) .. controls (209.6853,35.4165) and (208.3514,35.9691) .. (206.9606,35.9691) .. controls (205.5699,35.9691) and (204.2359,35.4165) .. (203.2525,34.4331) .. controls (202.2691,33.4497) and (201.7166,32.1157) .. (201.7166,30.725) .. controls (201.7166,29.3343) and (202.2691,28.0003) .. (203.2525,27.0169) .. controls (204.2359,26.0335) and (205.5699,25.481) .. (206.9606,25.481);
\path[fill={rgb,1:red,1;green,1;blue,1},draw={rgb,1:red,0;green,0.4471;blue,0.698},line width=1bp,line cap=butt,line join=round] (282.6394,25.481) .. controls (284.0301,25.481) and (285.3641,26.0335) .. (286.3475,27.0169) .. controls (287.3309,28.0003) and (287.8834,29.3343) .. (287.8834,30.725) .. controls (287.8834,32.1157) and (287.3309,33.4497) .. (286.3475,34.4331) .. controls (285.3641,35.4165) and (284.0301,35.9691) .. (282.6394,35.9691) .. controls (281.2486,35.9691) and (279.9147,35.4165) .. (278.9313,34.4331) .. controls (277.9479,33.4497) and (277.3953,32.1157) .. (277.3953,30.725) .. controls (277.3953,29.3343) and (277.9479,28.0003) .. (278.9313,27.0169) .. controls (279.9147,26.0335) and (281.2486,25.481) .. (282.6394,25.481);
\path[fill={rgb,1:red,1;green,1;blue,1},draw={rgb,1:red,0;green,0.4471;blue,0.698},line width=1bp,line cap=butt,line join=round] (340.6127,61.2496) .. controls (342.0034,61.2496) and (343.3374,61.8022) .. (344.3208,62.7856) .. controls (345.3042,63.769) and (345.8567,65.1029) .. (345.8567,66.4937) .. controls (345.8567,67.8844) and (345.3042,69.2184) .. (344.3208,70.2018) .. controls (343.3374,71.1852) and (342.0034,71.7377) .. (340.6127,71.7377) .. controls (339.2219,71.7377) and (337.888,71.1852) .. (336.9046,70.2018) .. controls (335.9212,69.2184) and (335.3686,67.8844) .. (335.3686,66.4937) .. controls (335.3686,65.1029) and (335.9212,63.769) .. (336.9046,62.7856) .. controls (337.888,61.8022) and (339.2219,61.2496) .. (340.6127,61.2496);
\path[fill={rgb,1:red,1;green,1;blue,1},draw={rgb,1:red,0;green,0.4471;blue,0.698},line width=1bp,line cap=butt,line join=round] (353.7542,116.0504) .. controls (355.1449,116.0504) and (356.4789,116.6029) .. (357.4622,117.5863) .. controls (358.4456,118.5697) and (358.9982,119.9037) .. (358.9982,121.2944) .. controls (358.9982,122.6851) and (358.4456,124.0191) .. (357.4622,125.0025) .. controls (356.4789,125.9859) and (355.1449,126.5385) .. (353.7542,126.5385) .. controls (352.3634,126.5385) and (351.0294,125.9859) .. (350.0461,125.0025) .. controls (349.0627,124.0191) and (348.5101,122.6851) .. (348.5101,121.2944) .. controls (348.5101,119.9037) and (349.0627,118.5697) .. (350.0461,117.5863) .. controls (351.0294,116.6029) and (352.3634,116.0504) .. (353.7542,116.0504);
\path[fill={rgb,1:red,1;green,1;blue,1},draw={rgb,1:red,0;green,0.4471;blue,0.698},line width=1bp,line cap=butt,line join=round] (315.9148,164.2413) .. controls (317.3055,164.2413) and (318.6395,164.7939) .. (319.6229,165.7773) .. controls (320.6063,166.7607) and (321.1588,168.0946) .. (321.1588,169.4854) .. controls (321.1588,170.8761) and (320.6063,172.2101) .. (319.6229,173.1935) .. controls (318.6395,174.1769) and (317.3055,174.7294) .. (315.9148,174.7294) .. controls (314.524,174.7294) and (313.1901,174.1769) .. (312.2067,173.1935) .. controls (311.2233,172.2101) and (310.6707,170.8761) .. (310.6707,169.4854) .. controls (310.6707,168.0946) and (311.2233,166.7607) .. (312.2067,165.7773) .. controls (313.1901,164.7939) and (314.524,164.2413) .. (315.9148,164.2413);
\node[anchor=base west,inner sep=0pt,outer sep=0pt,text={rgb,1:red,0;green,0;blue,0}] at (238.8,202.0878) {\sffamily\itshape \fontsize{10bp}{10bp}\selectfont p};
\node[anchor=base west,inner sep=0pt,outer sep=0pt,text={rgb,1:red,0;green,0;blue,0}] at (245.1477,200.4471) {\sffamily\fontsize{7bp}{7bp}\selectfont 0};
\node[anchor=base west,inner sep=0pt,outer sep=0pt,text={rgb,1:red,0;green,0;blue,0}] at (156.4038,177.9415) {\sffamily\itshape \fontsize{10bp}{10bp}\selectfont p};
\node[anchor=base west,inner sep=0pt,outer sep=0pt,text={rgb,1:red,0;green,0;blue,0}] at (162.7515,176.3009) {\sffamily\fontsize{7bp}{7bp}\selectfont 1};
\node[anchor=base west,inner sep=0pt,outer sep=0pt,text={rgb,1:red,0;green,0;blue,0}] at (114.9704,121.7934) {\sffamily\itshape \fontsize{10bp}{10bp}\selectfont p};
\node[anchor=base west,inner sep=0pt,outer sep=0pt,text={rgb,1:red,0;green,0;blue,0}] at (121.318,120.1527) {\sffamily\fontsize{7bp}{7bp}\selectfont 2};
\node[anchor=base west,inner sep=0pt,outer sep=0pt,text={rgb,1:red,0;green,0;blue,0}] at (129.18,59.2024) {\sffamily\itshape \fontsize{10bp}{10bp}\selectfont p};
\node[anchor=base west,inner sep=0pt,outer sep=0pt,text={rgb,1:red,0;green,0;blue,0}] at (135.5277,57.5618) {\sffamily\fontsize{7bp}{7bp}\selectfont 3};
\node[anchor=base west,inner sep=0pt,outer sep=0pt,text={rgb,1:red,0;green,0;blue,0}] at (194.3063,15.8521) {\sffamily\itshape \fontsize{10bp}{10bp}\selectfont p};
\node[anchor=base west,inner sep=0pt,outer sep=0pt,text={rgb,1:red,0;green,0;blue,0}] at (200.6539,14.2115) {\sffamily\fontsize{7bp}{7bp}\selectfont 4};
\node[anchor=base west,inner sep=0pt,outer sep=0pt,text={rgb,1:red,0;green,0;blue,0}] at (283.2937,15.8521) {\sffamily\itshape \fontsize{10bp}{10bp}\selectfont p};
\node[anchor=base west,inner sep=0pt,outer sep=0pt,text={rgb,1:red,0;green,0;blue,0}] at (289.6414,14.2115) {\sffamily\fontsize{7bp}{7bp}\selectfont 5};
\node[anchor=base west,inner sep=0pt,outer sep=0pt,text={rgb,1:red,0;green,0;blue,0}] at (348.42,59.2024) {\sffamily\itshape \fontsize{10bp}{10bp}\selectfont p};
\node[anchor=base west,inner sep=0pt,outer sep=0pt,text={rgb,1:red,0;green,0;blue,0}] at (354.7676,57.5618) {\sffamily\fontsize{7bp}{7bp}\selectfont 6};
\node[anchor=base west,inner sep=0pt,outer sep=0pt,text={rgb,1:red,0;green,0;blue,0}] at (362.6296,121.7934) {\sffamily\itshape \fontsize{10bp}{10bp}\selectfont p};
\node[anchor=base west,inner sep=0pt,outer sep=0pt,text={rgb,1:red,0;green,0;blue,0}] at (368.9773,120.1527) {\sffamily\fontsize{7bp}{7bp}\selectfont 7};
\node[anchor=base west,inner sep=0pt,outer sep=0pt,text={rgb,1:red,0;green,0;blue,0}] at (321.1962,177.9415) {\sffamily\itshape \fontsize{10bp}{10bp}\selectfont p};
\node[anchor=base west,inner sep=0pt,outer sep=0pt,text={rgb,1:red,0;green,0;blue,0}] at (327.5439,176.3009) {\sffamily\fontsize{7bp}{7bp}\selectfont 8};
\path[fill={rgb,1:red,0.2;green,0.2;blue,0.2},draw={rgb,1:red,0.2;green,0.2;blue,0.2},line width=1bp,line cap=butt,line join=round] (62.5778,179.454) .. controls (64.1185,179.454) and (65.5963,180.0661) .. (66.6857,181.1556) .. controls (67.7751,182.245) and (68.3873,183.7228) .. (68.3873,185.2635) .. controls (68.3873,186.8042) and (67.7751,188.282) .. (66.6857,189.3714) .. controls (65.5963,190.4608) and (64.1185,191.073) .. (62.5778,191.073) .. controls (61.0371,191.073) and (59.5593,190.4608) .. (58.4699,189.3714) .. controls (57.3804,188.282) and (56.7683,186.8042) .. (56.7683,185.2635) .. controls (56.7683,183.7228) and (57.3804,182.245) .. (58.4699,181.1556) .. controls (59.5593,180.0661) and (61.0371,179.454) .. (62.5778,179.454);
\path[fill={rgb,1:red,0.2;green,0.2;blue,0.2},draw={rgb,1:red,0.2;green,0.2;blue,0.2},line width=1bp,line cap=butt,line join=round] (62.5778,23.2635) .. controls (64.1185,23.2635) and (65.5963,23.8757) .. (66.6857,24.9651) .. controls (67.7751,26.0545) and (68.3873,27.5323) .. (68.3873,29.073) .. controls (68.3873,30.6137) and (67.7751,32.0915) .. (66.6857,33.1809) .. controls (65.5963,34.2704) and (64.1185,34.8825) .. (62.5778,34.8825) .. controls (61.0371,34.8825) and (59.5593,34.2704) .. (58.4699,33.1809) .. controls (57.3804,32.0915) and (56.7683,30.6137) .. (56.7683,29.073) .. controls (56.7683,27.5323) and (57.3804,26.0545) .. (58.4699,24.9651) .. controls (59.5593,23.8757) and (61.0371,23.2635) .. (62.5778,23.2635);
\path[fill={rgb,1:red,0.2;green,0.2;blue,0.2},draw={rgb,1:red,0.2;green,0.2;blue,0.2},line width=1bp,line cap=butt,line join=round] (427.0222,23.2635) .. controls (428.5629,23.2635) and (430.0407,23.8757) .. (431.1302,24.9651) .. controls (432.2196,26.0545) and (432.8317,27.5323) .. (432.8317,29.073) .. controls (432.8317,30.6137) and (432.2196,32.0915) .. (431.1302,33.1809) .. controls (430.0407,34.2704) and (428.5629,34.8825) .. (427.0222,34.8825) .. controls (425.4816,34.8825) and (424.0038,34.2704) .. (422.9143,33.1809) .. controls (421.8249,32.0915) and (421.2128,30.6137) .. (421.2128,29.073) .. controls (421.2128,27.5323) and (421.8249,26.0545) .. (422.9143,24.9651) .. controls (424.0038,23.8757) and (425.4816,23.2635) .. (427.0222,23.2635);
\path[fill={rgb,1:red,0.2;green,0.2;blue,0.2},draw={rgb,1:red,0.2;green,0.2;blue,0.2},line width=1bp,line cap=butt,line join=round] (427.0222,179.454) .. controls (428.5629,179.454) and (430.0407,180.0661) .. (431.1302,181.1556) .. controls (432.2196,182.245) and (432.8317,183.7228) .. (432.8317,185.2635) .. controls (432.8317,186.8042) and (432.2196,188.282) .. (431.1302,189.3714) .. controls (430.0407,190.4608) and (428.5629,191.073) .. (427.0222,191.073) .. controls (425.4816,191.073) and (424.0038,190.4608) .. (422.9143,189.3714) .. controls (421.8249,188.282) and (421.2128,186.8042) .. (421.2128,185.2635) .. controls (421.2128,183.7228) and (421.8249,182.245) .. (422.9143,181.1556) .. controls (424.0038,180.0661) and (425.4816,179.454) .. (427.0222,179.454);
\path[fill={rgb,1:red,0.2;green,0.2;blue,0.2},draw={rgb,1:red,0.2;green,0.2;blue,0.2},line width=1bp,line cap=butt,line join=round] (244.8,231.5175) .. controls (246.3407,231.5175) and (247.8185,232.1296) .. (248.9079,233.2191) .. controls (249.9974,234.3085) and (250.6095,235.7863) .. (250.6095,237.327) .. controls (250.6095,238.8677) and (249.9974,240.3455) .. (248.9079,241.4349) .. controls (247.8185,242.5243) and (246.3407,243.1365) .. (244.8,243.1365) .. controls (243.2593,243.1365) and (241.7815,242.5243) .. (240.6921,241.4349) .. controls (239.6027,240.3455) and (238.9905,238.8677) .. (238.9905,237.327) .. controls (238.9905,235.7863) and (239.6027,234.3085) .. (240.6921,233.2191) .. controls (241.7815,232.1296) and (243.2593,231.5175) .. (244.8,231.5175);
\node[anchor=base west,inner sep=0pt,outer sep=0pt,text={rgb,1:red,1;green,1;blue,1}] at (59.5934,182.5057) {\sffamily\fontsize{10bp}{10bp}\selectfont a};
\node[anchor=base west,inner sep=0pt,outer sep=0pt,text={rgb,1:red,1;green,1;blue,1}] at (59.3747,26.3152) {\sffamily\fontsize{10bp}{10bp}\selectfont b};
\node[anchor=base west,inner sep=0pt,outer sep=0pt,text={rgb,1:red,1;green,1;blue,1}] at (424.2175,26.3152) {\sffamily\fontsize{10bp}{10bp}\selectfont c};
\node[anchor=base west,inner sep=0pt,outer sep=0pt,text={rgb,1:red,1;green,1;blue,1}] at (423.8191,182.5057) {\sffamily\fontsize{10bp}{10bp}\selectfont d};
\node[anchor=base west,inner sep=0pt,outer sep=0pt,text={rgb,1:red,1;green,1;blue,1}] at (241.8391,234.5692) {\sffamily\fontsize{10bp}{10bp}\selectfont e};
\end{scope}
\end{tikzpicture}}
\caption{The attachment pattern. Dark vertices belong to the base. The blue cycle has nine new vertices. This is a schematic drawing with no metric assertion.}
\end{figure}
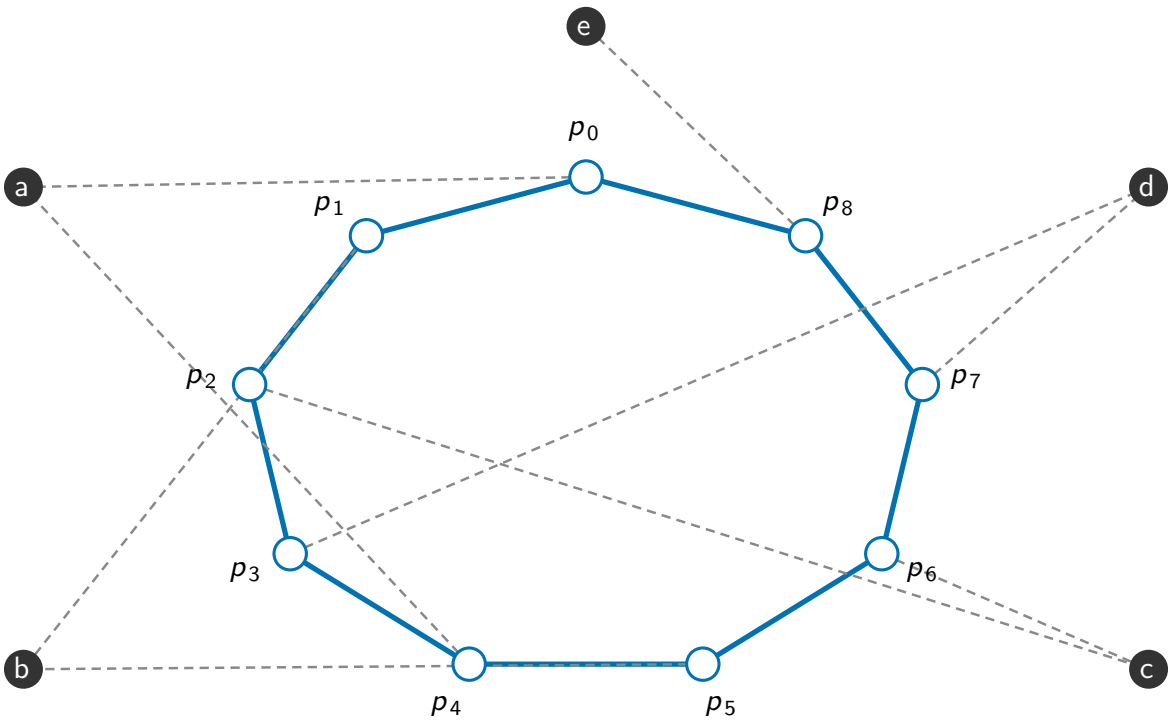

\begin{lemma}[Girth]\label{six:lem:girth}
If $B$ has girth at least six, attaching one or more nine-cycles by the rule above gives a graph of girth exactly six.
\end{lemma}
\begin{proof}
Consider a simple cycle $C$. If $C$ lies in the base, it has length at least six. If it contains no base vertex, it is an attached nine-cycle.

Otherwise divide $C$ into portions in the base and maximal excursions through new vertices. Each excursion has two spokes and at least one cycle edge, so has length at least three. Two or more excursions therefore give at least six edges, even if an intervening base portion has length zero.

Suppose there is only one excursion, using $k\geq1$ edges of one attached cycle. Let $x,y$ be its base endpoints. If $x=y$, the new vertices at its ends are two occurrences of the same anchor. The repeated anchors occur at position pairs $(0,4),(1,5),(2,6),(3,7)$, of cyclic distance four. The fifth anchor occurs only once. Thus $k\geq4$, giving at least six edges including the two spokes.

If $x\ne y$ and $k=1$, the anchor pair is one of
\[
\{a,b\},\{b,c\},\{c,d\},\{a,d\},\{d,e\},\{a,e\}.
\]
The returning base path has length at least three by~\eqref{six:eq:good}. Hence $C$ has at least $2+1+3=6$ edges. If $x\ne y$ and $k\geq2$, independence of $S$ makes the base path at least two edges long, giving at least $2+2+2=6$.

Every attachment contains the simple six-cycle
\[
a,p_0,p_1,p_2,p_3,p_4,a.
\]
The girth is therefore exactly six.
\end{proof}

\begin{definition}
A family $\cS$ of independent five-sets is a \emph{three-coloring cover} of $B$ if every proper coloring $c:V(B)\to\{0,1,2\}$ makes some member of $\cS$ monochromatic.
\end{definition}

\begin{lemma}[Chromatic number]\label{six:lem:color}
Suppose $B$ is four-colorable and $\cS$ is a three-coloring cover by good five-sets. Attaching a nine-cycle to each selected set gives a graph of chromatic number four.
\end{lemma}
\begin{proof}
A hypothetical three-coloring restricts to a proper three-coloring of $B$. A selected five-set is monochromatic, say in color $0$. Every vertex of its nine-cycle has a neighbor in that set, so must use color $1$ or $2$. This would two-color an odd cycle, a contradiction.

For the upper bound, four-color $B$ and then color the new vertices of each attachment in the order $p_0,\ldots,p_8$. A new vertex has at most three already colored neighbors: its anchor and its two cycle neighbors. A color is always available. Distinct attachments have no edges between their new vertices and can be treated independently.
\end{proof}

A cubic base is four-colorable by greedy coloring. Thus the combinatorial task is to find a cover of its three-colorings by good five-sets. Appendix~\ref{app:sixcoords} records the separate geometric data.

\clearpage
\section{The 715-vertex construction}\label{six:sec:715}
\subsection{The generalized Petersen base}
Let $B_{22}=\GP(11,3)$, with vertices $u_0,\ldots,u_{10},v_0,\ldots,v_{10}$ and edges
\begin{equation}\label{six:eq:GPedges}
\{u_i,u_{i+1}\},\qquad\{u_i,v_i\},\qquad\{v_i,v_{i+3}\}\qquad(i\in\mathbb Z/11\mathbb Z).
\end{equation}
It is cubic, with 22 vertices and 33 edges. Its girth is six: the vertices
\[
u_0,u_1,u_2,u_3,v_3,v_0,u_0
\]
give a six-cycle, and breadth-first search verifies the absence of shorter cycles. The shift $\sigma(u_i)=u_{i+1}$, $\sigma(v_i)=v_{i+1}$ has order eleven.

The exact base coordinates, whose edge lengths follow from elementary trigonometric identities, are specified in Appendix~\ref{app:sixcoords}. Rotation through $4\pi/11$ realizes $\sigma$.

\begin{figure}[htbp]
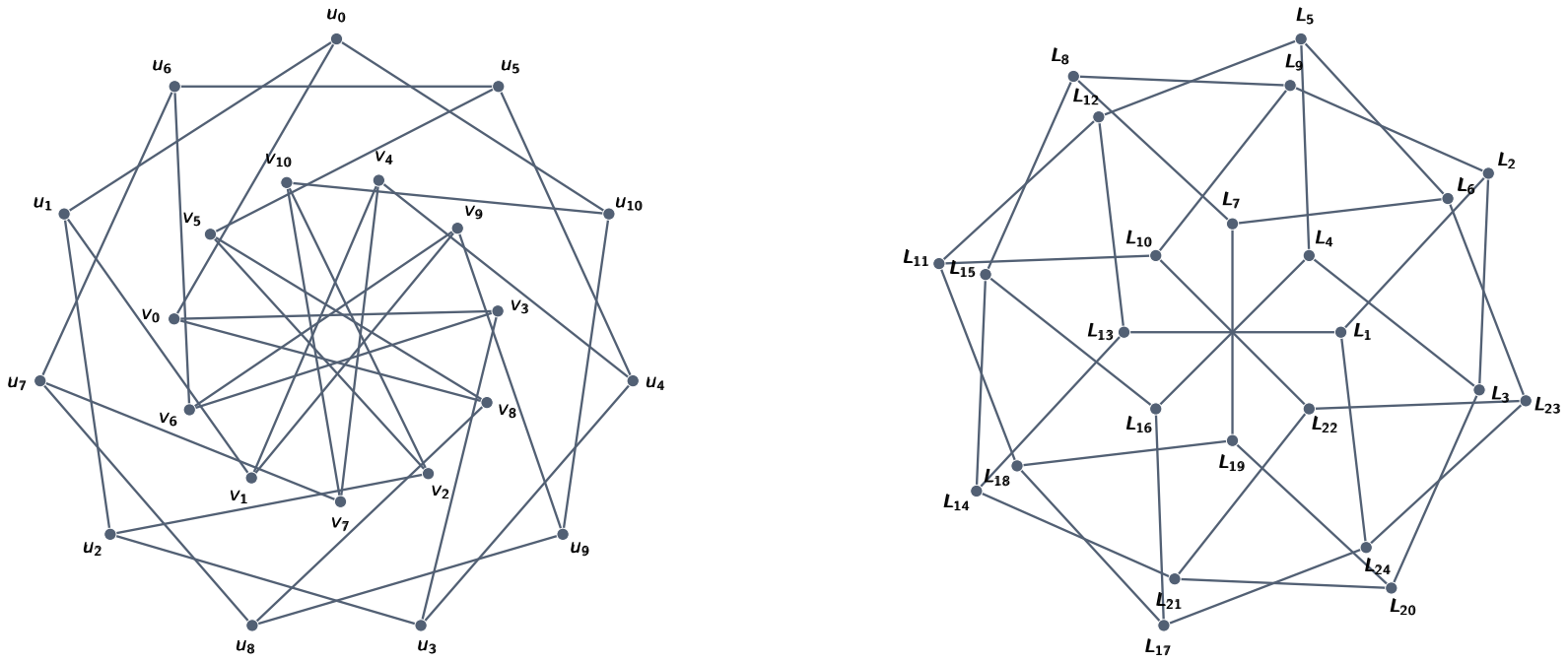
\centering
\adjustbox{width=\linewidth}{%
}
\caption{Exact realizations of the generalized Petersen base (left) and the McGee graph (right). Every displayed edge has length one; the two drawings are scaled independently.}
\end{figure}

\subsection{Seven orbits of good five-sets}
Table~\ref{six:tab:715} gives seven ordered representatives. Define
\begin{equation}\label{six:eq:715family}
\cS_{77}=\{\sigma^t(S_j):1\leq j\leq7,\ 0\leq t<11\}.
\end{equation}
Each row is used as an unordered set for monochromaticity and retains its order for the attachment rule.

\begin{table}[htbp]\centering
\begin{adjustbox}{max width=\linewidth}\begin{tabular}{crrrrrrr}
\toprule
$j$&$a$&$b$&$c$&$d$&$e$&Coverage&Private\\
\midrule
1&$u_0$&$u_6$&$u_2$&$v_9$&$u_4$&3399&19\\
2&$u_0$&$u_6$&$u_2$&$v_7$&$v_5$&2981&10\\
3&$u_2$&$u_7$&$u_0$&$v_4$&$v_8$&3982&9\\
4&$u_2$&$u_7$&$u_0$&$v_6$&$v_8$&2981&2\\
5&$u_0$&$v_6$&$v_8$&$u_3$&$u_7$&4488&23\\
6&$u_3$&$u_0$&$v_7$&$v_8$&$v_1$&2013&6\\
7&$u_0$&$v_2$&$v_1$&$u_5$&$v_7$&2134&8\\
\bottomrule
\end{tabular}\end{adjustbox}
\caption{Ordered representatives for $G_{715}$. Coverage is the number of normalized colorings covered by the full eleven-set orbit. Private counts colorings in which the displayed set is the only monochromatic member of the entire selected family.}
\label{six:tab:715}
\end{table}

\begin{proposition}\label{six:prop:715cover}
The family $\cS_{77}$ consists of 77 distinct good five-sets and covers every proper three-coloring of $B_{22}$.
\end{proposition}
\begin{proof}[Computer-assisted verification]
Compute all graph distances from~\eqref{six:eq:GPedges}. Check independence and the six inequalities~\eqref{six:eq:good} for each displayed ordering. These properties persist under $\sigma$. Comparing the sorted translates gives 77 distinct sets.

Enumerate proper three-colorings recursively in the order $u_0,\ldots,u_{10}$ followed by $v_0,\ldots,v_{10}$, fixing $c(u_0)=0$ and $c(u_1)=1$. Since $\{u_0,u_1\}$ is an edge, precisely one coloring from each class under permutations of color names satisfies this normalization. There are 8624 completions, and each makes a member of~\eqref{six:eq:715family} monochromatic. The supplement's program \path{verify_constructions.py} performs these checks from the edge definition and representatives.
\end{proof}

Exhaustive enumeration also gives 1947 good five-sets in $B_{22}$, forming 177 orbits under $\langle\sigma\rangle$. Only the selected representatives and their coverage are needed for the proof. Each displayed set has a positive private-witness count. By symmetry, every selected translate has one as well, so deleting any one set from this particular family destroys coverage. This proves irredundancy, not minimum cardinality among other families.

\subsection{The completed graph}
Attach a nine-cycle to each ordered translate in~\eqref{six:eq:715family}. Then
\[
|V(G_{715})|=22+77\cdot9=715,\qquad
|E(G_{715})|=33+77\cdot18=1419.
\]
Lemmas~\ref{six:lem:girth} and~\ref{six:lem:color} give girth six and chromatic number four. The 693 new vertices have degree three; each $u_i$ has degree 41 and each $v_i$ has degree 28. Thus the degree sum is $693\cdot3+11(41+28)=2\cdot1419$.

The shift $\sigma$ extends by sending each attachment to the next translate and preserving its cycle positions. Appendix~\ref{app:sixcoords} specifies the realization of the extended action by rotation.

\begin{figure}[H]
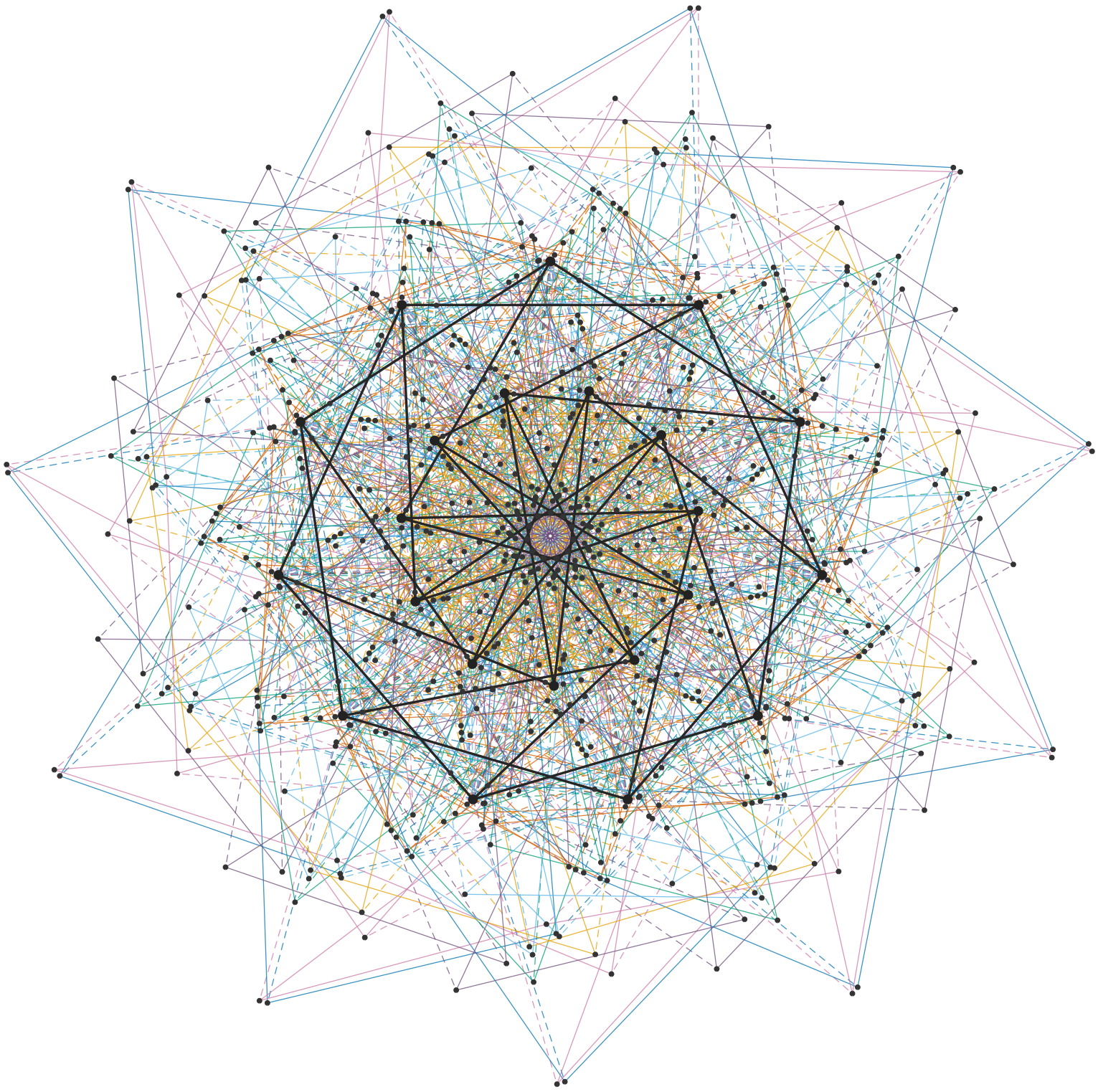
\centering
\adjustbox{width=.96\linewidth,height=.60\textheight,keepaspectratio}{%
}
\caption{The faithful realization of $G_{715}$. The base is dark; the seven attachment orbits are distinguished by color. Each orbit contains eleven nine-cycles.}\label{fig:g715full}
\end{figure}
\section{The 672-vertex construction}\label{six:sec:672}
\subsection{The preferred eightfold McGee model}
Use vertices $L_1,\ldots,L_{24}$, with subscripts reduced modulo 24. Start with the 24-cycle in this vertex order and add the chords
\begin{equation}\label{six:eq:Mcedges}
\begin{aligned}
\{L_i,L_{i+12}\}&\quad(i\equiv1\pmod3),\\
\{L_i,L_{i+7}\}&\quad(i\equiv2\pmod3),\\
\{L_i,L_{i-7}\}&\quad(i\equiv0\pmod3).
\end{aligned}
\end{equation}
Repeated undirected edges are counted once. This is the McGee graph~\cite{McGee}, with 24 vertices, 36 edges and girth seven, in the LCF model $[12,7,-7]^8$. The automorphism $\tau(L_i)=L_{i+3}$ has order eight.

The preferred unit distance embedding is determined explicitly by a root of the cubic
\[
9\xi^3-18\xi^2-15\xi+32=0,\qquad 1.43534<\xi<1.43536.
\]
The formulas are given in Appendix~\ref{app:sixcoords}. Rotation through $\pi/4$ realizes $\tau$, and the minimum vertex separation is greater than $0.2203291$. This is the base used in the complete realization of $G_{672}$ displayed below.

\subsection{Nine covering orbits}
Table~\ref{six:tab:672} gives the ordered representatives used in the current certified realization. Define
\begin{equation}\label{six:eq:672family}
\cS_{72}=\{\tau^t(T_j):1\le j\le9,\ 0\le t<8\}.
\end{equation}
\begin{table}[htbp]\centering
\begin{adjustbox}{max width=\linewidth}\begin{tabular}{crrrrrrr}\toprule
$j$&$a$&$b$&$c$&$d$&$e$&Coverage&Private\\\midrule
1&$L_{22}$&$L_{3}$&$L_{6}$&$L_{1}$&$L_{19}$&3612&13\\
2&$L_{10}$&$L_{3}$&$L_{12}$&$L_{19}$&$L_{1}$&3612&17\\
3&$L_{17}$&$L_{21}$&$L_{1}$&$L_{10}$&$L_{3}$&3152&9\\
4&$L_{3}$&$L_{11}$&$L_{1}$&$L_{22}$&$L_{17}$&3152&11\\
5&$L_{1}$&$L_{20}$&$L_{23}$&$L_{4}$&$L_{7}$&3612&15\\
6&$L_{14}$&$L_{11}$&$L_{1}$&$L_{5}$&$L_{9}$&5020&38\\
7&$L_{7}$&$L_{14}$&$L_{23}$&$L_{16}$&$L_{1}$&3612&12\\
8&$L_{15}$&$L_{1}$&$L_{21}$&$L_{12}$&$L_{23}$&5020&48\\
9&$L_{2}$&$L_{12}$&$L_{24}$&$L_{14}$&$L_{6}$&5128&32\\
\bottomrule\end{tabular}\end{adjustbox}
\caption{Ordered representatives for the preferred-base $G_{672}$. Coverage counts normalized colorings covered by the full eight-set orbit. Private counts colorings for which this representative is the only monochromatic set in the entire selected family.}\label{six:tab:672}
\end{table}

\begin{proposition}\label{six:prop:672cover}
The 72 sets in $\cS_{72}$ are distinct and good, and cover every proper three-coloring of the McGee base.
\end{proposition}
\begin{proof}[Computer-assisted verification]
Construct~\eqref{six:eq:Mcedges}, compute graph distances, and check independence and~\eqref{six:eq:good} for every displayed ordered set and translate. Enumerate proper colorings in the order $L_1,\ldots,L_{24}$, fixing $c(L_1)=0$ and $c(L_2)=1$. There are 15792 completions, each making at least one selected five-set monochromatic. The supplied verifiers reconstruct the edges and check this cover directly.
\end{proof}
There are 4752 good five-sets, forming 594 orbits under this action. Every orbit has size eight: a nontrivial subgroup of $\langle\tau\rangle$ has even order and acts freely on vertices, and therefore cannot preserve a set of odd size. The positive private-witness counts show that this cover is irredundant, without proving that its size is minimum.

\subsection{The completed graph}
Attach a fresh nine-cycle to each ordered translate using the pattern\newline $(a,b,c,d,a,b,c,d,e)$.\par The resulting graph has $24+72\cdot9=672$ vertices and $36+72\cdot18=1{,}332$ edges.
The girth is six and the chromatic number is four by the lemmas of Section~\ref{six:sec:lemma}. The 648 new vertices have degree three. The base vertices $L_{3i+1},L_{3i+2},L_{3i+3}$ have degrees 35, 27 and 28, respectively, for $0\le i<8$. Their degree sum is $648\cdot3+8(35+27+28)=2\cdot1332$.

The action $\tau$ extends by advancing each attachment's translate index and preserving its cycle positions. The current realization has minimum vertex separation greater than $0.0352379$. Both the covering family and its ordered attachment data are part of the definition; all tables, coordinates and pictures here use this same $L_i$ labeling.

\begin{figure}[H]
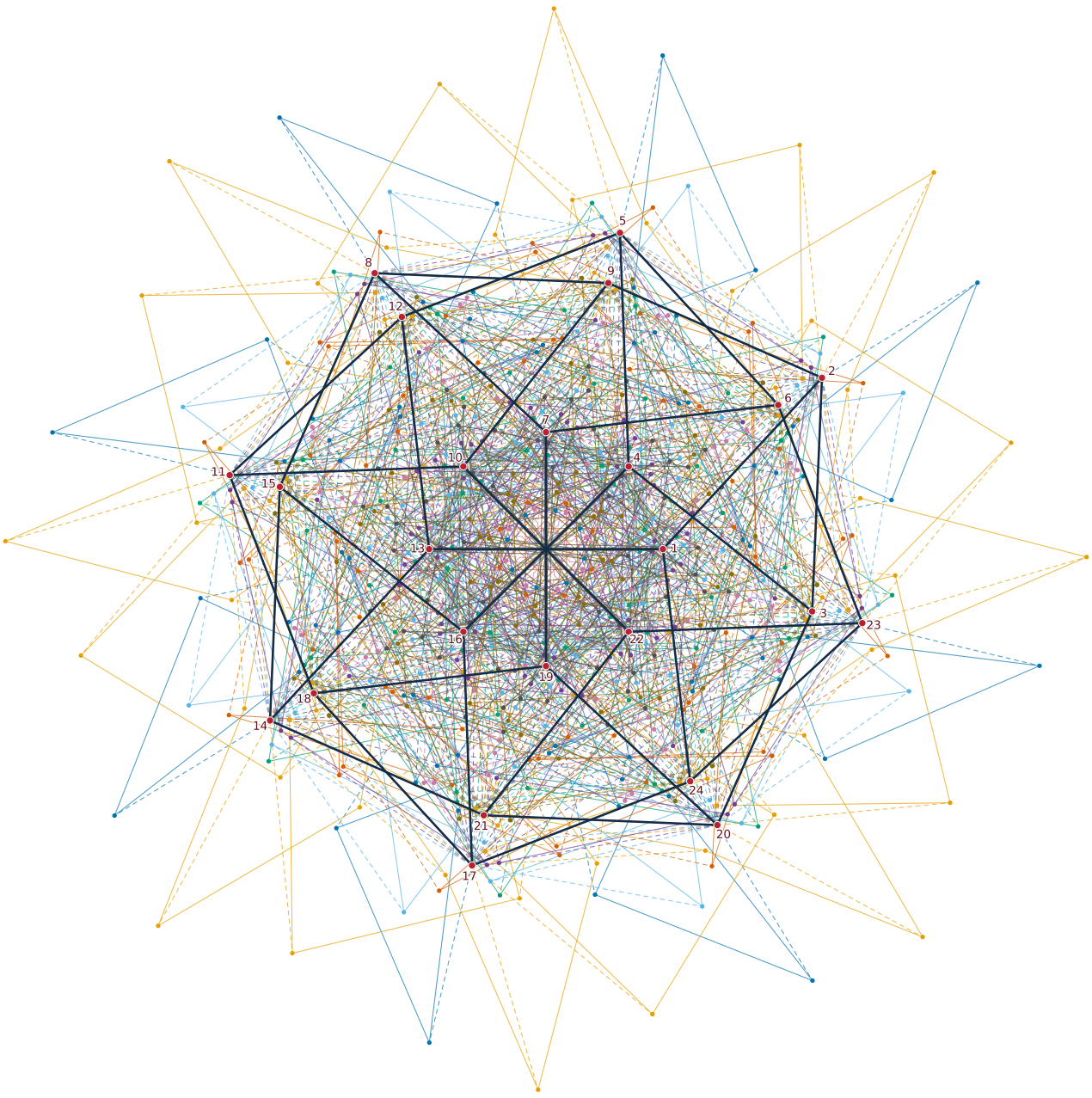
\centering
\adjustbox{width=.96\linewidth,height=.49\textheight,keepaspectratio}{%
}
\caption{The improved faithful unit-distance realization of $G_{672}$ on the McGee base. The graph has 672 vertices, 1,332 unit edges, girth 6, and chromatic number 4. Red vertices form the base. Each of the nine colors marks an orbit of eight attached 9-cycles. The minimum vertex separation is approximately $0.0352379516$ in the full graph and $0.2203291331$ in the base.}\label{fig:g672full}
\end{figure}
\subsection{Geometric realization data}
Both graphs admit faithful unit distance realizations. Their exact base formulas, the eighteen equations for each representative attachment, and the rule generating the remaining coordinates by rotation are in Appendix~\ref{app:sixcoords}. Appendix~\ref{app:tables} gives the rounded representative centers. Seven representative solutions suffice for $G_{715}$ and nine for $G_{672}$. The supplement supplies the preconditioners and interval verifiers. These check exact edge realizability, distinctness, and every nonedge in the complete configurations. We record the resulting bounds in the appendix without repeating the detailed Banach argument given for $G_{30}$.

\par
\par
\par

\section{Explicit constructions for girth seven and higher}
O'Donnell proved that four-chromatic unit distance graphs in the plane exist with arbitrary prescribed girth \cite{OD,OD1,OD2}. His earlier constructions for girths nine and twelve are described by Soifer \cite{Soifer}, Chapters 48–50. For faithful realizations, Tomon's theorem \cite{Tomon} gives a graph of chromatic number four and girth at least $g$ for every $g$, starting from any finite four-chromatic unit distance graph in the plane. To obtain girth exactly $g$, one may place a regular unit-edged $g$-gon far from the graph and take their disjoint union. The polygon has girth $g$ and chromatic number at most three.

The idea behind O'Donnell's general construction is to use a sparse hypergraph to choose the independent sets. For an odd target girth, the foundation is independent, and a fresh odd cycle is matched bijectively to each hyperedge. Every three-coloring of the foundation makes some hyperedge monochromatic, so the corresponding cycle has only two colors available. Four colors suffice by giving the whole foundation one color and using the other three on the cycles. Short cycles passing through the foundation are ruled out by the large girth of the incidence pattern. O'Donnell then realizes the attachments with unit edges using a geometric placement of the foundation.

The attachments used in this paper cannot be carried over unchanged. In the nine-cycle pattern~\eqref{six:eq:pattern}, the vertices $p_0$ and $p_4$ have the same anchor $a$. The four-edge arc between them and the two spokes to $a$ already form a six-cycle, whatever the girth of the base. In fact, any repeated anchor on a nine-cycle gives a cycle of length at most six, since the shorter arc has length at most four. For girth at least seven, even with distinct anchors within each attachment, two gadgets using the same consecutive anchor pair would give two three-edge paths with common endpoints, again forming a six-cycle. Also, consecutive distinct anchors must have base-graph distance at least four whenever they are connected in the base, since the attachment supplies a three-edge path between them. A longer odd cycle alone addresses none of these restrictions.

This leaves a concrete question. Can one give a small faithful four-chromatic unit distance graph of girth seven, with a specified edge list and certified coordinates, and do the same for higher girths? We are unaware of a small example of girth seven with such data. An attachment-based approach would have to cover every three-coloring of the base while avoiding short cycles across the entire family and realizing all gadgets in a single faithful embedding. For instance, consecutive anchors must be far apart in graph distance, yet their Euclidean distance can be at most three because the spokes and the intervening cycle edge all have length one.

\section{Verification and further questions}
The supplement separates \texttt{girth5}, \texttt{girth6} and \path{G30_exact_inverse}. From \texttt{girth5}, run
\begin{lstlisting}
python3 verify_combinatorics.py
python3 certificates/verify.py
\end{lstlisting}
The first checks the stated small-graph coloring and girth properties; the second verifies the rational geometric certificates. The separate command
\begin{lstlisting}
python3 G45_symmetric/verify.py
\end{lstlisting}
checks the new symmetric $G_{45}$ realization using \texttt{mpmath} interval arithmetic: it isolates the scalar closure root and excludes coincidences and unintended unit distances for all 45 vertices. The dedicated \path{G30_exact_inverse/verify.py} checks the exact inverse identity and every inequality used in the detailed proof. The rational and combinatorial checks use only the Python standard library; the separate symmetric $G_{45}$ check additionally requires \texttt{mpmath}. Python assertions must remain enabled.

From \texttt{girth6}, run \path{python3 verify_constructions.py}. Then, from the respective \texttt{G715} and \texttt{G672} subdirectories, run
\begin{lstlisting}
python3 certify_G715_geometry.py --verify-only
python3 certify_geometry.py --verify-only
\end{lstlisting}
Each geometry command is run from its own graph directory. The additional check in \texttt{G672} is
\begin{lstlisting}
python3 verify_cubic_base.py
\end{lstlisting}
It checks the cubic formula against the stored base box. The full geometry checks use \texttt{mpmath} at 110 decimal digits; the cubic check uses 150 digits. They verify stored certificates rather than repeat the nonlinear search. Their conclusions rely on the stated formulas and the interval arithmetic implementation. All machine-readable coordinates and certificate data accompany the source.

The two expensive girth-five censuses are separate from these short checks. Their source and audit records are retained in the supplement. The 21-vertex assertion fixes 39 edges and minimum degree at least three; the 27-vertex assertion also requires the specified core. Neither census asserts completeness among all graphs of the given order.

A useful objective for girth five is $|V(B)|+7|\mathcal S|$; for girth six it is $|V(B)|+9|\mathcal S|$. Complete symmetry orbits simplify geometry but can enlarge a cover. Smaller covers, alternative bases, and admissible anchor orderings may reduce the final order further. Coordinate separation is another distinct optimization problem: none of the displayed numerical separations is claimed to be globally maximal.

\par
\appendix

\section{Realizations and certificates for girth five}\label{app:coordinates}
We give the girth-five realization formulas and certificate bounds. Appendix~\ref{app:tables} collects the coordinate tables.
\subsection{Exact coordinates for the symmetric $G_{45}$}\label{app:g45sym}
Put
\[
\phi=\frac{1+\sqrt5}{2},\qquad R=\sqrt{\frac{5+\sqrt5}{10}},\qquad r=\sqrt{\frac{5-\sqrt5}{10}}.
\]
The Petersen vertices $P_j=p(j)$ are listed in Appendix~\ref{app:tables}.

For $d=Q-P$, write $J(d_x,d_y)=(-d_y,d_x)$ and define the two unit-circle intersections by
\[
I_\pm(P,Q)=\frac{P+Q}{2}\pm\sqrt{\frac1{\|Q-P\|^2}-\frac14}\,J(Q-P),
\]
with the positive square root. For a real parameter $t$, define
\begin{align*}
A(t)&=P_9+\left(\frac{1-t^2}{1+t^2},\frac{2t}{1+t^2}\right),&
B(t)&=I_-(A(t),P_{10}),\\
C(t)&=I_-(B(t),P_1),&D(t)&=I_+(C(t),P_3),\\
E(t)&=I_+(D(t),P_9),&F(t)&=I_-(E(t),P_{10}),\\
G(t)&=I_+(F(t),P_1).
\end{align*}
Take the unique root of
\[
\|G(t)-A(t)\|^2=1,\qquad
0.9335188338401<t<0.93351883384011.
\]
It is approximately $0.93351883384010529937977116136254$. The saved interval calculation proves that every radicand is positive on this interval, the closure function is positive at the left endpoint and negative at the right, and its derivative lies strictly between $-0.212762930$ and $-0.212762929$. This gives existence and uniqueness. The displayed radical equation and rational interval specify $t$ exactly; no expanded minimal polynomial is needed here.

Define
\[
T=\begin{pmatrix}
(\sqrt5-1)/4&-\sqrt{10+2\sqrt5}/4\\
\sqrt{10+2\sqrt5}/4&(\sqrt5-1)/4
\end{pmatrix}.
\]
For $k=0,\ldots,4$, the vertices $11+7k,\ldots,17+7k$ are respectively
\[
T^kA,\ T^kB,\ T^kC,\ T^kD,\ T^kE,\ T^kF,\ T^kG.
\]
Together with $P_1,\ldots,P_{10}$ this specifies all 45 coordinates as algebraic numbers. The construction gives all required unit edges exactly. Outward-rounded interval evaluation over the same isolating interval verifies all 990 pair distances, proving
\[
\sep(p)>0.14025402,\qquad\gap(p)>0.02276480.
\]
The executable verifier and 55-digit coordinate approximations are in \path{girth5/G45_symmetric}. These are the coordinates used in Figure~\ref{fig:45unit}.

\subsection{Root boxes for $G_{30}$, $G_{28}$ and $G_{27}$}
The center coordinates for $G_{30}$ appear in Table~\ref{tab:g30centers} in Section~\ref{sec:certification}; Appendix~\ref{app:tables} lists those for the 28- and 27-vertex graphs. All these values are exact rational \emph{box centers}, not exact unit distance coordinates. An asterisk marks a fixed scalar coordinate. For each graph use its edge equations~\eqref{eq:edgeequation}, substitute the fixed scalars, and remove the equation of the already fixed unit edge. The exact coordinates are the unique solution in the specified closed box. Thus the equations, pins and rational boxes define algebraic numbers exactly.

\begin{table}[H]\centering\small
\begin{adjustbox}{max width=\linewidth}\begin{tabular}{lccc}\toprule
Graph&Fixed vertices&Additional fixed scalar&Box radius\\\midrule
$G_{30}$&$p_9=(0,0),\ p_{10}=(1,0)$&$x_{11}=1.13841313$&$10^{-11}$\\
$G_{28a}$&1,11&none&$10^{-10}$\\
$G_{28b}$&7,19&none&$10^{-10}$\\
$G_{28c}$&2,9&none&$10^{-10}$\\
$G_{28d}$&3,12&none&$10^{-10}$\\
$G_{27a},\ldots,G_{27h}$&9,10&none&$10^{-10}$\\\bottomrule
\end{tabular}\end{adjustbox}
\caption{Fixed coordinates and box radii. Fixed vertex coordinates in the last five rows are the starred entries in Appendix~\ref{app:tables}.}\label{tab:pins}
\end{table}

For completeness we record the certificate data used for the other girth-five examples. With center $c$, radius $r$ and a rational approximate inverse $B$, the certificates bound
\[
b=\|B\|_\infty,\quad \epsilon=\|BF(c)\|_\infty,
\quad a=\|I-BDF(c)\|_\infty,\quad q=a+16rb.
\]
Each row satisfies $a<1$, $q<1$, and $\epsilon+qr<r$. The derivative estimate and the fixed-point interpretation are as in the detailed $G_{30}$ argument, with the additional error $a$ for an approximate inverse. The rational matrices and a verifier for all inequalities are supplied in \path{girth5/certificates}. The bounds on all pair distances are checked with rational interval endpoints. We list the data here rather than repeat a geometric proof for every graph.
\begin{table}[H]\centering\small
\begin{adjustbox}{max width=\linewidth}\begin{tabular}{ccccc}\toprule
Graph&$b$ upper bound&$\epsilon<$&$a<$&$q<$\\\midrule
$\G{30}$&215&$10^{-12}$&$10^{-10}$&$10^{-7}$\\
$\G{28a}$&28&$10^{-16}$&$10^{-12}$&$10^{-7}$\\
$\G{28b}$&25&$10^{-16}$&$10^{-12}$&$10^{-7}$\\
$\G{28c}$&17&$10^{-16}$&$10^{-12}$&$10^{-7}$\\
$\G{28d}$&40&$10^{-16}$&$10^{-12}$&$10^{-7}$\\
$\G{27a}$&26&$10^{-16}$&$10^{-12}$&$10^{-7}$\\
$\G{27b}$&77&$10^{-16}$&$10^{-12}$&$10^{-6}$\\
$\G{27c}$&95&$10^{-16}$&$10^{-12}$&$10^{-6}$\\
$\G{27d}$&16&$10^{-16}$&$10^{-12}$&$10^{-7}$\\
$\G{27e}$&87&$10^{-16}$&$10^{-12}$&$10^{-6}$\\
$\G{27f}$&21&$10^{-16}$&$10^{-12}$&$10^{-7}$\\
$\G{27g}$&25&$10^{-16}$&$10^{-12}$&$10^{-7}$\\
$\G{27h}$&38&$10^{-16}$&$10^{-12}$&$10^{-7}$\\
\bottomrule\end{tabular}\end{adjustbox}
\caption{Conservative rational certificate bounds, rounded outward. Each row also satisfies $\epsilon+qr<r$ in exact rational arithmetic.}\label{tab:contraction}
\end{table}

\par
\section{Realizations and certificates for girth six}\label{app:sixcoords}\label{six:sec:geometry}
The graph labels and anchor orderings are those of Part~II. We give exact formulas for both bases. Appendix~\ref{app:tables} tabulates the representative box centers. These data specify every coordinate: the remaining attachment vertices are exact rotations of the representative roots. The full coordinate lists, as high-precision approximations to the roots, also appear in the electronic supplement.

\subsection{The generalized Petersen base}
Put
\begin{equation}\label{six:eq:GPconstants}
R=\frac1{2\sin(2\pi/11)},\quad r=\frac1{2\sin(6\pi/11)},\quad
c=\frac{R^2+r^2-1}{2Rr},\quad s=\sqrt{1-c^2}>0.
\end{equation}
With $t_i=\pi/2+4\pi i/11$, define
\begin{align}\label{six:eq:GPcoords}
u_i&=R(\cos t_i,\sin t_i),\nonumber\\
v_i&=r(c\cos t_i-s\sin t_i,\ s\cos t_i+c\sin t_i).
\end{align}
The outer edges have length $2R\sin(2\pi/11)=1$, and the inner edges have length $2r\sin(6\pi/11)=1$. The spokes satisfy
\[
\|u_i-v_i\|^2=R^2+r^2-2Rrc=1.
\]
Rotation through $4\pi/11$ realizes $\sigma$. It generates a group of order eleven, because $2$ and $11$ are coprime.

\subsection{The McGee base from a cubic root}
Let $\xi$ be the unique root in $(1.43534,1.43536)$ of
\begin{equation}\label{six:eq:Mcconstants}
9\xi^3-18\xi^2-15\xi+32=0.
\end{equation}
Numerically, $\xi=1.435347473659411601\ldots$. Define
\[
\begin{gathered}
\lambda=\frac{\sqrt2\,\xi+\sqrt{2\xi^2-4}}2,\qquad
h=\frac1{\lambda^2-\sqrt2\lambda+1},\\
x=\lambda^2h-\frac34,\qquad y=\lambda\left(h-\frac34\right).
\end{gathered}
\]
Put
\[
C=(1/2,0),\qquad X=(x,y),\qquad
Y=\left(\frac{x+y}{\sqrt2\lambda},\frac{y-x}{\sqrt2\lambda}\right).
\]
The rounded seed coordinates are listed in Appendix~\ref{app:tables}.
All 24 coordinates are given by
\begin{equation}\label{six:eq:Mccoords}
\begin{gathered}
p(L_{3i+1})=R_{\pi i/4}C,\qquad p(L_{3i+2})=R_{\pi i/4}X,\\
p(L_{3i+3})=R_{\pi i/4}Y\qquad(0\le i<8).
\end{gathered}
\end{equation}
The branch choice gives $\lambda>1$ and $\lambda+\lambda^{-1}=\sqrt2\xi$. Substituting this relation into the cubic yields
\[
9\lambda^6-18\sqrt2\lambda^5-3\lambda^4+28\sqrt2\lambda^3
-3\lambda^2-18\sqrt2\lambda+9=0.
\]
Using the definitions, this identity gives the four unit-distance identities
\[
\|X-C\|=\|Y-R_{\pi/4}C\|=\|X-Y\|=\|X-R_{\pi/2}Y\|=1.
\]
They generate the Hamiltonian edges and the $\{L_{3i+2},L_{3i+9}\}$ chords. The remaining chords join opposite points of the radius-$1/2$ orbit. Thus the formulas give all required unit edges. The base interval certificate checks distinctness and faithfulness, with minimum separation greater than $0.2203291$.

The supplementary cubic verifier checks a rational isolating interval for $\xi$ and interval evaluations of these formulas. They place $(x,y,Y_x,Y_y)$ strictly within the four-coordinate certificate box of radius $2^{-250}$. Consequently these explicit algebraic coordinates are the exact base used by the attachment certificates; the rounded seed values in Appendix~\ref{app:tables} are only for orientation.

\subsection{The representative equations and rotation rule}
For each ordered representative $(a,b,c,d,e)$ in the tables of Part~II, set
\[
(q_0,\ldots,q_8)=(a,b,c,d,a,b,c,d,e).
\]
Treat the base coordinates as exact algebraic constants. The representative vertices $P_j=(x_j,y_j)$ are specified by the eighteen equations
\begin{equation}\label{six:eq:equations}
\|P_j-q_j\|^2=1,\qquad \|P_j-P_{j+1}\|^2=1
\quad(0\le j<9),\qquad P_9=P_0.
\end{equation}
For each representative in Appendix~\ref{app:tables}, there is exactly one solution with every scalar coordinate within $\rho=2^{-132}$ of the exact center in the CSV. Appendix~\ref{app:tables} shows those centers rounded to 18 decimal places.

For $G_{715}$ the vertex in representative $i$, translate $t$, cycle position $j$ is
\[
P_{i,t,j}=R_{4\pi t/11}P_{i,0,j}\qquad(0\le t<11).
\]
For $G_{672}$ use
\[
P_{i,t,j}=R_{\pi t/4}P_{i,0,j}\qquad(0\le t<8),
\quad
R_\theta=\begin{pmatrix}\cos\theta&-\sin\theta\\\sin\theta&\cos\theta\end{pmatrix}.
\]
Thus the 63 representative points determine all 693 attachment vertices of $G_{715}$, and the 81 representative points determine all 648 attachment vertices of $G_{672}$. The exact base formulas determine the other 22 or 24 vertices. No further coordinate choices are implicit.

\subsection{Recorded certificate bounds}
The supplement contains rational decimal preconditioners $Y_i$. For $G_{715}$, each attachment center $c_i$ and box radius $\rho=2^{-132}$ satisfies
\[
\|Y_iF_i(c_i)\|_\infty<10^{-90},\qquad
\sup_{\|z-c_i\|_\infty\le\rho}\|I-Y_iDF_i(z)\|_\infty<10^{-34}.
\]
For the preferred McGee base, the four-coordinate certificate uses radius $2^{-250}$, correction bound $10^{-80}$ and derivative bound $10^{-65}$. For every attachment of $G_{672}$, the corresponding bounds are $10^{-65}$ and $10^{-30}$, with radius $2^{-132}$. The base-coordinate intervals are propagated through every attachment equation. In each case the correction bound plus the derivative bound times the radius is strictly less than the radius. These are the recorded root-box certificates; the detailed Banach proof is given only for $G_{30}$.

Rotating the certified boxes and checking all vertex pairs yields the following strict margins. The last two rows concern \emph{squared} distances.
\begin{table}[H]\centering\small
\begin{adjustbox}{max width=\linewidth}
\begin{tabular}{lrr}\toprule
Quantity&$G_{715}$&$G_{672}$\\\midrule
Unordered vertex pairs&255255&225456\\
Required unit pairs&1419&1332\\
Nonedges checked&253836&224124\\
$\min_{u\ne v}\|p_u-p_v\|^2$ lower bound&$3.77\cdot10^{-6}$&$0.0012417132$\\
$\min_{\{u,v\}\notin E}|\|p_u-p_v\|^2-1|$ lower bound&$1.69\cdot10^{-5}$&$2.13\cdot10^{-6}$\\\bottomrule
\end{tabular}\end{adjustbox}
\caption{Strict positive margins for the complete faithful girth-six realizations.}
\end{table}
\section{Coordinate tables}\label{app:tables}
The exact formulas and certificate bounds are given in Appendices~\ref{app:coordinates} and~\ref{app:sixcoords}.
\subsection*{Exact Petersen seed coordinates for the symmetric realization}

\begin{center}\begin{adjustbox}{max width=\linewidth}\begin{tabular}{cclccl}\toprule
$j$&\multicolumn{2}{c}{$P_j$}&$j$&\multicolumn{2}{c}{$P_j$}\\\midrule
1&\multicolumn{2}{c}{$(0,R)$}&6&\multicolumn{2}{c}{$(-r,0)$}\\
2&\multicolumn{2}{c}{$(-\phi/2,r/2)$}&7&\multicolumn{2}{c}{$(-r/(2\phi),-1/2)$}\\
3&\multicolumn{2}{c}{$(-1/2,-\phi R/2)$}&8&\multicolumn{2}{c}{$(R/2,-1/(2\phi))$}\\
4&\multicolumn{2}{c}{$(1/2,-\phi R/2)$}&9&\multicolumn{2}{c}{$(R/2,1/(2\phi))$}\\
5&\multicolumn{2}{c}{$(\phi/2,r/2)$}&10&\multicolumn{2}{c}{$(-r/(2\phi),1/2)$}\\\bottomrule
\end{tabular}\end{adjustbox}\end{center}
\par\medskip
\noindent\begin{minipage}[t]{.49\textwidth}
\subsection*{Coordinates for $\G{28a}$}
\begingroup\setlength{\tabcolsep}{3pt}\renewcommand{\arraystretch}{1.00}
\centering\scriptsize
\begin{adjustbox}{max width=\linewidth}\begin{tabular}{rll}\toprule
$v$&$x$ center&$y$ center\\\midrule
1&\texttt{0.000000000000000000}$^\ast$&\texttt{0.000000000000000000}$^\ast$\\
2&\texttt{0.581411711898443400}&\texttt{0.082408676809259000}\\
3&\texttt{1.207173864960810000}&\texttt{0.303048639856611700}\\
4&\texttt{0.838352475952963300}&\texttt{-0.719931662976067600}\\
5&\texttt{-0.228028406692924800}&\texttt{-0.147803696060154000}\\
6&\texttt{0.707890389506713500}&\texttt{0.956384846940529700}\\
7&\texttt{0.211363654312183300}&\texttt{-0.614859914338352700}\\
8&\texttt{0.128779999378818500}&\texttt{-0.280280982735067400}\\
9&\texttt{-0.243340044232590000}&\texttt{0.647903628828086800}\\
10&\texttt{0.681562914057494100}&\texttt{0.267700370364602700}\\
11&\texttt{1.000000000000000000}$^\ast$&\texttt{0.000000000000000000}$^\ast$\\
12&\texttt{0.292082440777673000}&\texttt{0.706295072434109000}\\
13&\texttt{0.233241613228665900}&\texttt{0.076209558047600200}\\
14&\texttt{0.424856785018217100}&\texttt{-0.905260576974378400}\\
15&\texttt{1.207988482922036900}&\texttt{-0.696951028342121900}\\
16&\texttt{0.962192438382543800}&\texttt{0.272370540843635800}\\
17&\texttt{-0.761938399053234500}&\texttt{0.174274552589977900}\\
18&\texttt{0.215578594701183600}&\texttt{0.385131202760952900}\\
19&\texttt{-0.239859713676459800}&\texttt{1.275398548709410400}\\
20&\texttt{0.529095803699562100}&\texttt{0.636096263169170500}\\
21&\texttt{1.110618177856155600}&\texttt{-0.177434147052401300}\\
22&\texttt{0.937317218596383000}&\texttt{-0.348477304458612300}\\
23&\texttt{0.019076918594931500}&\texttt{-0.744500979828209900}\\
24&\texttt{0.456057406450390900}&\texttt{-1.643971965037629900}\\
25&\texttt{-0.274843950488722400}&\texttt{-0.961488846986668200}\\
26&\texttt{0.723693127937945200}&\texttt{-0.907417569887500500}\\
27&\texttt{1.628967198366490900}&\texttt{-1.332245602636909000}\\
28&\texttt{1.936794594300492800}&\texttt{-0.380803384573987900}\\
\bottomrule\end{tabular}\end{adjustbox}\par\endgroup
\smallskip\noindent{\scriptsize $\ast$: fixed exactly; other entries have the stated box radius.}
\end{minipage}\hfill\begin{minipage}[t]{.49\textwidth}
\subsection*{Coordinates for $\G{28b}$}
\begingroup\setlength{\tabcolsep}{3pt}\renewcommand{\arraystretch}{1.00}
\centering\scriptsize
\begin{adjustbox}{max width=\linewidth}\begin{tabular}{rll}\toprule
$v$&$x$ center&$y$ center\\\midrule
1&\texttt{0.652712388747524700}&\texttt{-1.226392218590848400}\\
2&\texttt{2.390193919165820200}&\texttt{-0.708528452100788900}\\
3&\texttt{0.979177526815023300}&\texttt{0.197131358475792000}\\
4&\texttt{0.478350521080770800}&\texttt{0.377288474065522000}\\
5&\texttt{0.700531340743043200}&\texttt{0.150959801114002300}\\
6&\texttt{0.796637856974360700}&\texttt{0.299215126354883300}\\
7&\texttt{1.000000000000000000}$^\ast$&\texttt{0.000000000000000000}$^\ast$\\
8&\texttt{1.997224448319399700}&\texttt{-0.896979762711002900}\\
9&\texttt{1.771693903991420100}&\texttt{0.077256334739263600}\\
10&\texttt{1.294026713957567600}&\texttt{0.955797202067109400}\\
11&\texttt{0.084902449581975800}&\texttt{-0.403232529961226800}\\
12&\texttt{1.001686732366052400}&\texttt{-0.802615277260213600}\\
13&\texttt{0.402484468283234100}&\texttt{-0.619829544041121800}\\
14&\texttt{1.400860404718330300}&\texttt{-0.562860345807824400}\\
15&\texttt{1.979159765056001400}&\texttt{0.203091492917542500}\\
16&\texttt{1.153212334922848800}&\texttt{-0.360655651338143300}\\
17&\texttt{1.300425336437141000}&\texttt{-0.179713426068821200}\\
18&\texttt{0.546936482052326500}&\texttt{-0.837174106503674200}\\
19&\texttt{0.000000000000000000}$^\ast$&\texttt{0.000000000000000000}$^\ast$\\
20&\texttt{0.716516638689983500}&\texttt{-0.697570001132795000}\\
21&\texttt{1.239702021345058700}&\texttt{-1.549788902223390700}\\
22&\texttt{2.410646360332878300}&\texttt{0.291262374847682300}\\
23&\texttt{1.740632612474752100}&\texttt{-0.451086315244182300}\\
24&\texttt{0.764772282640027300}&\texttt{-0.232690764339723200}\\
25&\texttt{1.428048590956147900}&\texttt{-0.981065362269489000}\\
26&\texttt{1.929018858153889400}&\texttt{-0.115600867686479800}\\
27&\texttt{0.940822746006666400}&\texttt{-0.268795005750287900}\\
28&\texttt{1.455812172591734600}&\texttt{0.588401523935631100}\\
\bottomrule\end{tabular}\end{adjustbox}\par\endgroup
\smallskip\noindent{\scriptsize $\ast$: fixed exactly; other entries have the stated box radius.}
\end{minipage}
\par\medskip
\noindent\begin{minipage}[t]{.49\textwidth}
\subsection*{Coordinates for $\G{28c}$}
\begingroup\setlength{\tabcolsep}{3pt}\renewcommand{\arraystretch}{1.00}
\centering\scriptsize
\begin{adjustbox}{max width=\linewidth}\begin{tabular}{rll}\toprule
$v$&$x$ center&$y$ center\\\midrule
1&\texttt{1.187487730410836100}&\texttt{1.377895615947187200}\\
2&\texttt{0.000000000000000000}$^\ast$&\texttt{0.000000000000000000}$^\ast$\\
3&\texttt{1.315017133263518400}&\texttt{0.289621166037854800}\\
4&\texttt{1.184617541003143900}&\texttt{-0.614659628604878900}\\
5&\texttt{0.867113407507279300}&\texttt{0.151678431397549400}\\
6&\texttt{0.631271810675516000}&\texttt{0.929537262511561400}\\
7&\texttt{0.497134840954243400}&\texttt{0.370333275354281400}\\
8&\texttt{0.101501207005115800}&\texttt{0.438975989077690000}\\
9&\texttt{1.000000000000000000}$^\ast$&\texttt{0.000000000000000000}$^\ast$\\
10&\texttt{0.185226063016320200}&\texttt{-0.579778778166392200}\\
11&\texttt{1.495554506855558500}&\texttt{0.426530879765023800}\\
12&\texttt{0.804928626958508800}&\texttt{1.149743085149049300}\\
13&\texttt{0.369363883176738800}&\texttt{-0.035555602197993500}\\
14&\texttt{0.278837089879191600}&\texttt{0.960338418115043200}\\
15&\texttt{0.816543608343138500}&\texttt{-0.577283756634436500}\\
16&\texttt{1.099862007208159000}&\texttt{0.381742147533204400}\\
17&\texttt{1.365265103758803100}&\texttt{-0.126003149666980000}\\
18&\texttt{1.027952893808223900}&\texttt{0.815389687047989100}\\
19&\texttt{0.034076144259344200}&\texttt{0.704895312955217100}\\
20&\texttt{-0.001005054545254400}&\texttt{1.704279778258952100}\\
21&\texttt{-0.719966985691642000}&\texttt{1.009230325657011700}\\
22&\texttt{0.500496162782003700}&\texttt{-0.290512946599776000}\\
23&\texttt{-0.230286839731341100}&\texttt{-0.973122793611655000}\\
24&\texttt{0.645064058817632000}&\texttt{-1.456610957282189400}\\
25&\texttt{0.649341563533658400}&\texttt{-0.456620105847335300}\\
26&\texttt{0.852641488195679000}&\texttt{0.522496404396678900}\\
27&\texttt{0.245204745329467100}&\texttt{-0.271871648470559400}\\
28&\texttt{0.445077328286490100}&\texttt{0.707950248907779400}\\
\bottomrule\end{tabular}\end{adjustbox}\par\endgroup
\smallskip\noindent{\scriptsize $\ast$: fixed exactly; other entries have the stated box radius.}
\end{minipage}\hfill\begin{minipage}[t]{.49\textwidth}
\subsection*{Coordinates for $\G{28d}$}
\begingroup\setlength{\tabcolsep}{3pt}\renewcommand{\arraystretch}{1.00}
\centering\scriptsize
\begin{adjustbox}{max width=\linewidth}\begin{tabular}{rll}\toprule
$v$&$x$ center&$y$ center\\\midrule
1&\texttt{-0.774325697454796000}&\texttt{0.010846883782278400}\\
2&\texttt{0.653643534595469200}&\texttt{0.681281059047291400}\\
3&\texttt{0.000000000000000000}$^\ast$&\texttt{0.000000000000000000}$^\ast$\\
4&\texttt{0.167829165239713800}&\texttt{1.339682260516643200}\\
5&\texttt{0.368620982191084700}&\texttt{0.775474394078005300}\\
6&\texttt{-0.181057757861515700}&\texttt{0.500707951424459600}\\
7&\texttt{0.344484967434806000}&\texttt{0.516131160988125000}\\
8&\texttt{0.923608470000571400}&\texttt{0.997077897731338900}\\
9&\texttt{0.045097088688098900}&\texttt{1.474799315405333900}\\
10&\texttt{-0.630664519480039800}&\texttt{0.737679074924846900}\\
11&\texttt{0.110016403339128200}&\texttt{-0.455992541248843900}\\
12&\texttt{1.000000000000000000}$^\ast$&\texttt{0.000000000000000000}$^\ast$\\
13&\texttt{0.815940155897666000}&\texttt{0.578136369720581100}\\
14&\texttt{0.200901137530647800}&\texttt{-0.210360304898998100}\\
15&\texttt{0.962949580093180500}&\texttt{-0.269681490277637400}\\
16&\texttt{0.170060694595912000}&\texttt{0.339684750381376700}\\
17&\texttt{-0.075828572032310200}&\texttt{1.030627845757591300}\\
18&\texttt{0.627650527186444500}&\texttt{1.741343792505917400}\\
19&\texttt{-0.339735818487780600}&\texttt{1.488038328287183000}\\
20&\texttt{0.659999955312800300}&\texttt{1.465051754306843700}\\
21&\texttt{-0.047467063412839500}&\texttt{0.758305394276984600}\\
22&\texttt{0.843866844064982100}&\texttt{-0.536552653043303100}\\
23&\texttt{0.576744710670462700}&\texttt{0.427110029564444500}\\
24&\texttt{-0.333484053859365100}&\texttt{0.841215808590170400}\\
25&\texttt{-0.995762857154876400}&\texttt{0.091958318333673000}\\
26&\texttt{-0.795600541476494300}&\texttt{1.071721068892331300}\\
27&\texttt{-0.242905845447308600}&\texttt{0.238337259965612400}\\
28&\texttt{-0.131874400886817400}&\texttt{-0.755479633792393000}\\
\bottomrule\end{tabular}\end{adjustbox}\par\endgroup
\smallskip\noindent{\scriptsize $\ast$: fixed exactly; other entries have the stated box radius.}
\end{minipage}
\par\medskip
\noindent\begin{minipage}[t]{.49\textwidth}
\subsection*{Coordinates for $\G{27a}$}
\begingroup\setlength{\tabcolsep}{3pt}\renewcommand{\arraystretch}{1.00}
\centering\scriptsize
\begin{adjustbox}{max width=\linewidth}\begin{tabular}{rll}\toprule
$v$&$x$ center&$y$ center\\\midrule
1&\texttt{0.359697540792631000}&\texttt{0.164800298029035400}\\
2&\texttt{0.701220866393752600}&\texttt{0.712944104775398900}\\
3&\texttt{-0.372527254161124800}&\texttt{0.636660532719108700}\\
4&\texttt{0.065715900252534700}&\texttt{-0.356529411071608800}\\
5&\texttt{0.726932252807556500}&\texttt{0.961994805309905900}\\
6&\texttt{0.873456317686731600}&\texttt{-0.486902517033066400}\\
7&\texttt{0.420135265062135400}&\texttt{0.814712764829077700}\\
8&\texttt{0.172247963667880100}&\texttt{0.985053622404521000}\\
9&\texttt{0.000000000000000000}$^\ast$&\texttt{0.000000000000000000}$^\ast$\\
10&\texttt{1.000000000000000000}$^\ast$&\texttt{0.000000000000000000}$^\ast$\\
11&\texttt{1.331101705262905800}&\texttt{0.402232286711705100}\\
12&\texttt{0.409687164864259900}&\texttt{0.013651220855489900}\\
13&\texttt{0.614984682130484300}&\texttt{0.479116330408782700}\\
14&\texttt{-0.272811396783717000}&\texttt{0.939353358758924600}\\
15&\texttt{0.224072302187488800}&\texttt{-0.165878543815260100}\\
16&\texttt{-0.618427496218783700}&\texttt{0.372818114504976900}\\
17&\texttt{1.102370443510351500}&\texttt{1.352303091419373800}\\
18&\texttt{-0.330808399156986600}&\texttt{0.154346492848778400}\\
19&\texttt{-0.149839557306523300}&\texttt{1.931763519275026600}\\
20&\texttt{0.239359266615016400}&\texttt{1.798237059590242800}\\
21&\texttt{-0.687467261001885700}&\texttt{1.088581182992267600}\\
22&\texttt{0.269593630540162800}&\texttt{0.798694222470171300}\\
23&\texttt{1.397696359548316900}&\texttt{0.220324047420483800}\\
24&\texttt{-0.541043354607051000}&\texttt{0.599157109135502400}\\
25&\texttt{-0.240359882247004600}&\texttt{-0.354566881046932500}\\
26&\texttt{0.414230371607889000}&\texttt{0.401416980922478900}\\
27&\texttt{0.458309357049478200}&\texttt{0.563182705669399600}\\
\bottomrule\end{tabular}\end{adjustbox}\par\endgroup
\smallskip\noindent{\scriptsize $\ast$: fixed exactly; other entries have the stated box radius.}
\end{minipage}\hfill\begin{minipage}[t]{.49\textwidth}
\subsection*{Coordinates for $\G{27b}$}
\begingroup\setlength{\tabcolsep}{3pt}\renewcommand{\arraystretch}{1.00}
\centering\scriptsize
\begin{adjustbox}{max width=\linewidth}\begin{tabular}{rll}\toprule
$v$&$x$ center&$y$ center\\\midrule
1&\texttt{-0.663060553024658100}&\texttt{1.572310798622435200}\\
2&\texttt{-0.976443154606698800}&\texttt{-0.215774803491321600}\\
3&\texttt{0.471602562410571800}&\texttt{0.637059398474511500}\\
4&\texttt{0.848151827547475100}&\texttt{0.988403830690082000}\\
5&\texttt{0.551302726596324400}&\texttt{0.893683812564660500}\\
6&\texttt{0.650708736679613600}&\texttt{0.759327426087601000}\\
7&\texttt{0.292247158722509900}&\texttt{0.706460130271793900}\\
8&\texttt{-0.975891462180764900}&\texttt{0.218256395193104700}\\
9&\texttt{0.000000000000000000}$^\ast$&\texttt{0.000000000000000000}$^\ast$\\
10&\texttt{1.000000000000000000}$^\ast$&\texttt{0.000000000000000000}$^\ast$\\
11&\texttt{0.327986850377649500}&\texttt{1.705821263416562300}\\
12&\texttt{-0.434891123671868100}&\texttt{1.059278769290999400}\\
13&\texttt{0.000670351614744800}&\texttt{1.519228799913347800}\\
14&\texttt{-0.406367938908293800}&\texttt{0.605817704049014400}\\
15&\texttt{0.022725832208770300}&\texttt{-0.256534290560577400}\\
16&\texttt{-0.118788712604589300}&\texttt{0.733401885971156200}\\
17&\texttt{-0.022342233419685200}&\texttt{0.519493624514365800}\\
18&\texttt{-0.702557322834209600}&\texttt{0.808264076534532300}\\
19&\texttt{-1.219296497640260900}&\texttt{1.188181128722960400}\\
20&\texttt{-0.190473625526609300}&\texttt{1.582234441640833300}\\
21&\texttt{-0.399859735454537600}&\texttt{1.761350730829159400}\\
22&\texttt{-0.939010881795560200}&\texttt{0.919141706062052500}\\
23&\texttt{-0.991823704818376500}&\texttt{0.627898393990507200}\\
24&\texttt{-0.221115572752978100}&\texttt{0.258569672562777600}\\
25&\texttt{0.743229972095155200}&\texttt{-0.006076638825756500}\\
26&\texttt{-0.255843876037910100}&\texttt{-0.049105071014122800}\\
27&\texttt{-0.215761971444472900}&\texttt{1.258555341936608900}\\
\bottomrule\end{tabular}\end{adjustbox}\par\endgroup
\smallskip\noindent{\scriptsize $\ast$: fixed exactly; other entries have the stated box radius.}
\end{minipage}
\par\medskip
\noindent\begin{minipage}[t]{.49\textwidth}
\subsection*{Coordinates for $\G{27c}$}
\begingroup\setlength{\tabcolsep}{3pt}\renewcommand{\arraystretch}{1.00}
\centering\scriptsize
\begin{adjustbox}{max width=\linewidth}\begin{tabular}{rll}\toprule
$v$&$x$ center&$y$ center\\\midrule
1&\texttt{-0.663060553024658100}&\texttt{1.572310798622435200}\\
2&\texttt{-0.976443154606698800}&\texttt{-0.215774803491321600}\\
3&\texttt{0.471602562410571800}&\texttt{0.637059398474511500}\\
4&\texttt{0.848151827547475100}&\texttt{0.988403830690082000}\\
5&\texttt{0.551302726596324400}&\texttt{0.893683812564660500}\\
6&\texttt{0.650708736679613600}&\texttt{0.759327426087601000}\\
7&\texttt{0.292247158722509900}&\texttt{0.706460130271793900}\\
8&\texttt{-0.975891462180764900}&\texttt{0.218256395193104700}\\
9&\texttt{0.000000000000000000}$^\ast$&\texttt{0.000000000000000000}$^\ast$\\
10&\texttt{1.000000000000000000}$^\ast$&\texttt{0.000000000000000000}$^\ast$\\
11&\texttt{0.327986850377649500}&\texttt{1.705821263416562300}\\
12&\texttt{-0.434891123671868100}&\texttt{1.059278769290999400}\\
13&\texttt{0.000670351614744800}&\texttt{1.519228799913347800}\\
14&\texttt{-0.406367938908293800}&\texttt{0.605817704049014400}\\
15&\texttt{0.022725832208770300}&\texttt{-0.256534290560577400}\\
16&\texttt{-0.118788712604589300}&\texttt{0.733401885971156200}\\
17&\texttt{-0.022342233419685200}&\texttt{0.519493624514365800}\\
18&\texttt{-0.702557322834209600}&\texttt{0.808264076534532300}\\
19&\texttt{-1.219296497640260900}&\texttt{1.188181128722960400}\\
20&\texttt{-0.190473625526609300}&\texttt{1.582234441640833300}\\
21&\texttt{-0.399859735454537600}&\texttt{1.761350730829159400}\\
22&\texttt{-0.939010881795560200}&\texttt{0.919141706062052500}\\
23&\texttt{1.538571264930945300}&\texttt{1.052746168936685800}\\
24&\texttt{0.131857666234265700}&\texttt{2.179027392008689600}\\
25&\texttt{-0.223766151779674000}&\texttt{1.244398214173336400}\\
26&\texttt{0.707456967892794900}&\texttt{1.608847801067703100}\\
27&\texttt{1.106325958121184300}&\texttt{1.954502230596897600}\\
\bottomrule\end{tabular}\end{adjustbox}\par\endgroup
\smallskip\noindent{\scriptsize $\ast$: fixed exactly; other entries have the stated box radius.}
\end{minipage}\hfill\begin{minipage}[t]{.49\textwidth}
\subsection*{Coordinates for $\G{27d}$}
\begingroup\setlength{\tabcolsep}{3pt}\renewcommand{\arraystretch}{1.00}
\centering\scriptsize
\begin{adjustbox}{max width=\linewidth}\begin{tabular}{rll}\toprule
$v$&$x$ center&$y$ center\\\midrule
1&\texttt{-0.690080439105839000}&\texttt{-1.189075876084220700}\\
2&\texttt{0.883735546020218500}&\texttt{-0.467986628762346400}\\
3&\texttt{-0.398940532110740900}&\texttt{-0.158624770382795300}\\
4&\texttt{0.197438249353973700}&\texttt{0.596569054175613000}\\
5&\texttt{0.051438701205011800}&\texttt{-0.316593528721553400}\\
6&\texttt{-0.161840947609565700}&\texttt{-0.986816856198169000}\\
7&\texttt{0.164847926535790100}&\texttt{-0.550019103475898300}\\
8&\texttt{0.467671405239244700}&\texttt{-0.883902402260311900}\\
9&\texttt{0.000000000000000000}$^\ast$&\texttt{0.000000000000000000}$^\ast$\\
10&\texttt{1.000000000000000000}$^\ast$&\texttt{0.000000000000000000}$^\ast$\\
11&\texttt{-0.768939194664451300}&\texttt{-0.192190076871619300}\\
12&\texttt{-0.495165936823556700}&\texttt{-1.153984339326528700}\\
13&\texttt{0.587234443479070500}&\texttt{-0.324332095267469100}\\
14&\texttt{0.305422942693593300}&\texttt{-1.283801885320828200}\\
15&\texttt{0.418596630650658400}&\texttt{0.417251073444710100}\\
16&\texttt{-0.315370698557000800}&\texttt{-0.261933702338563500}\\
17&\texttt{-0.409595101821160000}&\texttt{-0.403898781867676800}\\
18&\texttt{0.833593049257885200}&\texttt{-1.293510839028762400}\\
19&\texttt{1.291354186671528100}&\texttt{-1.450953260272163600}\\
20&\texttt{1.146172603020668800}&\texttt{-0.742377829095112300}\\
21&\texttt{1.378043556495273600}&\texttt{-0.454717869834962800}\\
22&\texttt{0.496946520052760800}&\texttt{0.018217656819803500}\\
23&\texttt{-0.632863210597752500}&\texttt{-0.190714123630805900}\\
24&\texttt{0.695947916752042900}&\texttt{-1.081190070091543200}\\
25&\texttt{-0.301408336975922700}&\texttt{-1.153857140692455000}\\
26&\texttt{0.346619822892998200}&\texttt{-0.392240764806996300}\\
27&\texttt{0.365708848124873700}&\texttt{-0.137292746463459200}\\
\bottomrule\end{tabular}\end{adjustbox}\par\endgroup
\smallskip\noindent{\scriptsize $\ast$: fixed exactly; other entries have the stated box radius.}
\end{minipage}
\par\medskip
\noindent\begin{minipage}[t]{.49\textwidth}
\subsection*{Coordinates for $\G{27e}$}
\begingroup\setlength{\tabcolsep}{3pt}\renewcommand{\arraystretch}{1.00}
\centering\scriptsize
\begin{adjustbox}{max width=\linewidth}\begin{tabular}{rll}\toprule
$v$&$x$ center&$y$ center\\\midrule
1&\texttt{-0.168852339952946600}&\texttt{1.788729640293895700}\\
2&\texttt{-0.977973031037837200}&\texttt{0.208731287934189300}\\
3&\texttt{0.600380817093288600}&\texttt{0.642737732398969900}\\
4&\texttt{1.164579809091573300}&\texttt{0.986363769833108400}\\
5&\texttt{0.817542553286461400}&\texttt{0.983213750991500400}\\
6&\texttt{0.732605927001378300}&\texttt{0.680653036225102900}\\
7&\texttt{0.377035288638502500}&\texttt{0.782249939851890400}\\
8&\texttt{-0.795813443697019400}&\texttt{0.605541875373694400}\\
9&\texttt{0.000000000000000000}$^\ast$&\texttt{0.000000000000000000}$^\ast$\\
10&\texttt{1.000000000000000000}$^\ast$&\texttt{0.000000000000000000}$^\ast$\\
11&\texttt{0.824817803760775900}&\texttt{1.676392444797702100}\\
12&\texttt{-0.116778072904941900}&\texttt{1.339647429918315600}\\
13&\texttt{0.391506270276348400}&\texttt{1.620680176355677400}\\
14&\texttt{-0.163366099060780600}&\texttt{0.788744689826703300}\\
15&\texttt{-0.036463396106907100}&\texttt{-0.128254776068799700}\\
16&\texttt{0.174011426639429700}&\texttt{0.849344502260464500}\\
17&\texttt{0.203643789707598600}&\texttt{0.638484835094807800}\\
18&\texttt{-0.523452129305650200}&\texttt{1.217132004467428300}\\
19&\texttt{-0.742313308630399600}&\texttt{1.604109717609690600}\\
20&\texttt{0.118405039305723700}&\texttt{1.748226334040726000}\\
21&\texttt{0.215772568707227500}&\texttt{1.890590871695241800}\\
22&\texttt{0.989428510397064300}&\texttt{1.256984934311435500}\\
23&\texttt{-0.005744108257516700}&\texttt{1.550839572218628200}\\
24&\texttt{0.728835014401742800}&\texttt{2.229362609818054500}\\
25&\texttt{0.269024620895798600}&\texttt{1.431314222013607600}\\
26&\texttt{1.268050895237431900}&\texttt{1.387195029193751500}\\
27&\texttt{-0.262753946855112600}&\texttt{0.584430785594645900}\\
\bottomrule\end{tabular}\end{adjustbox}\par\endgroup
\smallskip\noindent{\scriptsize $\ast$: fixed exactly; other entries have the stated box radius.}
\end{minipage}\hfill\begin{minipage}[t]{.49\textwidth}
\subsection*{Coordinates for $\G{27f}$}
\begingroup\setlength{\tabcolsep}{3pt}\renewcommand{\arraystretch}{1.00}
\centering\scriptsize
\begin{adjustbox}{max width=\linewidth}\begin{tabular}{rll}\toprule
$v$&$x$ center&$y$ center\\\midrule
1&\texttt{0.165840458618335600}&\texttt{0.466182715912385600}\\
2&\texttt{0.950721730786153100}&\texttt{0.310045465393353900}\\
3&\texttt{-0.211488665612825800}&\texttt{0.554936404541390100}\\
4&\texttt{0.133040139904905600}&\texttt{-0.498377970002581800}\\
5&\texttt{1.607376203704107200}&\texttt{0.794414342250935700}\\
6&\texttt{0.702479053508933300}&\texttt{-0.711704418548313600}\\
7&\texttt{0.235570161413158700}&\texttt{0.644706927121227500}\\
8&\texttt{-0.345415901928673300}&\texttt{0.938449708132940500}\\
9&\texttt{0.000000000000000000}$^\ast$&\texttt{0.000000000000000000}$^\ast$\\
10&\texttt{1.000000000000000000}$^\ast$&\texttt{0.000000000000000000}$^\ast$\\
11&\texttt{1.127886996558686000}&\texttt{0.193297284207089200}\\
12&\texttt{0.645958764865975900}&\texttt{1.069507977760607500}\\
13&\texttt{0.751967476953398100}&\texttt{0.287070278740810400}\\
14&\texttt{0.737089368567399500}&\texttt{1.286959593560633100}\\
15&\texttt{0.203728336305636900}&\texttt{-0.354785993400885100}\\
16&\texttt{-0.725917133972703900}&\texttt{0.013669295054800700}\\
17&\texttt{0.596292941809339400}&\texttt{1.274878680764037400}\\
18&\texttt{1.034309552046364200}&\texttt{1.246384071319754800}\\
19&\texttt{0.447930022465931600}&\texttt{0.329678614661453500}\\
20&\texttt{1.206111760998205500}&\texttt{0.403773319098397700}\\
21&\texttt{1.447910508561592400}&\texttt{0.335925808262250100}\\
22&\texttt{1.595033871612093300}&\texttt{1.325043958962514300}\\
23&\texttt{0.504973933861678200}&\texttt{-0.474555550540815100}\\
24&\texttt{0.647121247419631100}&\texttt{0.515289963288619300}\\
25&\texttt{0.300742438713529800}&\texttt{0.204050839330520300}\\
26&\texttt{1.123931755114522800}&\texttt{-0.363716145763951200}\\
27&\texttt{-0.492586179975869100}&\texttt{-0.404742806142533500}\\
\bottomrule\end{tabular}\end{adjustbox}\par\endgroup
\smallskip\noindent{\scriptsize $\ast$: fixed exactly; other entries have the stated box radius.}
\end{minipage}
\par\medskip
\noindent\begin{minipage}[t]{.49\textwidth}
\subsection*{Coordinates for $\G{27g}$}
\begingroup\setlength{\tabcolsep}{3pt}\renewcommand{\arraystretch}{1.00}
\centering\scriptsize
\begin{adjustbox}{max width=\linewidth}\begin{tabular}{rll}\toprule
$v$&$x$ center&$y$ center\\\midrule
1&\texttt{0.158579199444829000}&\texttt{0.440019675687797400}\\
2&\texttt{0.942853271096569100}&\texttt{0.333208206955500400}\\
3&\texttt{-0.264087777687850000}&\texttt{0.506987060061022600}\\
4&\texttt{0.152023640035945500}&\texttt{-0.530034048851686800}\\
5&\texttt{1.558771156974650800}&\texttt{0.829321888131026100}\\
6&\texttt{0.711519660398746000}&\texttt{-0.702666188788142200}\\
7&\texttt{0.227940223742715900}&\texttt{0.635549920844580400}\\
8&\texttt{-0.410228298535685800}&\texttt{0.911982863369984800}\\
9&\texttt{0.000000000000000000}$^\ast$&\texttt{0.000000000000000000}$^\ast$\\
10&\texttt{1.000000000000000000}$^\ast$&\texttt{0.000000000000000000}$^\ast$\\
11&\texttt{1.130634358180406900}&\texttt{0.205267107276820400}\\
12&\texttt{0.581420690226432600}&\texttt{1.040949072460072100}\\
13&\texttt{0.713687518559715500}&\texttt{0.297331461404593900}\\
14&\texttt{0.674644385501224100}&\texttt{1.296568987601932500}\\
15&\texttt{0.226421470401524000}&\texttt{-0.364448925848898900}\\
16&\texttt{-0.719171721805652900}&\texttt{-0.039097554480279900}\\
17&\texttt{-0.216749057861978500}&\texttt{-0.069121505914102000}\\
18&\texttt{1.016631030182870800}&\texttt{1.250339975933940200}\\
19&\texttt{-0.141037475405654300}&\texttt{1.875069723805000800}\\
20&\texttt{-0.308481349082127500}&\texttt{1.479500094852573100}\\
21&\texttt{0.080075227654904300}&\texttt{0.899821461799242000}\\
22&\texttt{-0.892651941454265300}&\texttt{0.667869194130092300}\\
23&\texttt{0.613288921554492900}&\texttt{0.503648213258614700}\\
24&\texttt{0.520814835484981000}&\texttt{-0.492066878223687000}\\
25&\texttt{0.419476063411231900}&\texttt{0.433537018185242500}\\
26&\texttt{1.349900870610030800}&\texttt{0.067054169815666200}\\
27&\texttt{0.178020302526113900}&\texttt{1.403948845985887600}\\
\bottomrule\end{tabular}\end{adjustbox}\par\endgroup
\smallskip\noindent{\scriptsize $\ast$: fixed exactly; other entries have the stated box radius.}
\end{minipage}\hfill\begin{minipage}[t]{.49\textwidth}
\subsection*{Coordinates for $\G{27h}$}
\begingroup\setlength{\tabcolsep}{3pt}\renewcommand{\arraystretch}{1.00}
\centering\scriptsize
\begin{adjustbox}{max width=\linewidth}\begin{tabular}{rll}\toprule
$v$&$x$ center&$y$ center\\\midrule
1&\texttt{0.459644634215221700}&\texttt{-0.531054154767768600}\\
2&\texttt{0.987327496977381400}&\texttt{-0.158695978879046900}\\
3&\texttt{1.460785309206113100}&\texttt{0.207429096204853600}\\
4&\texttt{1.478654116957156500}&\texttt{-0.878003551427877000}\\
5&\texttt{0.339177402253798800}&\texttt{-0.750542133599415200}\\
6&\texttt{0.767182064188060700}&\texttt{0.641429404056398300}\\
7&\texttt{0.841311351873774300}&\texttt{-0.987328675242378900}\\
8&\texttt{0.679095619984453400}&\texttt{-0.734049820460390000}\\
9&\texttt{0.000000000000000000}$^\ast$&\texttt{0.000000000000000000}$^\ast$\\
10&\texttt{1.000000000000000000}$^\ast$&\texttt{0.000000000000000000}$^\ast$\\
11&\texttt{1.382796316670891200}&\texttt{-0.146618241800123400}\\
12&\texttt{0.461381776272245300}&\texttt{0.241962824056091800}\\
13&\texttt{0.629964954094060300}&\texttt{-0.349111591913708400}\\
14&\texttt{1.269153775091713800}&\texttt{-1.118161428472841800}\\
15&\texttt{1.807754343564358700}&\texttt{-0.730447489064501900}\\
16&\texttt{1.240790100693150400}&\texttt{0.093294914424281400}\\
17&\texttt{1.627631861037790700}&\texttt{-0.417381224909133600}\\
18&\texttt{-0.158423215509645800}&\texttt{-0.964289691352332600}\\
19&\texttt{0.463486334754936000}&\texttt{-1.710529536646454300}\\
20&\texttt{0.770213936197974800}&\texttt{-1.984798051957384900}\\
21&\texttt{0.824031373231664600}&\texttt{-0.777787731413187000}\\
22&\texttt{1.593236610647904600}&\texttt{-1.416789533234923400}\\
23&\texttt{-0.155701970286074800}&\texttt{0.257202501613086100}\\
24&\texttt{0.834579091033665400}&\texttt{0.118121878982006400}\\
25&\texttt{1.641743773827553600}&\texttt{0.156515168306975000}\\
26&\texttt{1.281622562529868300}&\texttt{-0.776390353797749200}\\
27&\texttt{0.718657149620993200}&\texttt{-0.228076932770174500}\\
\bottomrule\end{tabular}\end{adjustbox}\par\endgroup
\smallskip\noindent{\scriptsize $\ast$: fixed exactly; other entries have the stated box radius.}
\end{minipage}

\subsection*{Rounded seed coordinates for the McGee base}
\begin{align*}
C&=(0.5,0),\\
X&=(1.180354534009295,\ 0.732883147611538),\\
Y&=(1.138323814203055,-0.266233171238559).
\end{align*}
\noindent Representative coordinates rounded to 18 decimal places. The exact rational centers are in the accompanying CSV.
\par\smallskip\noindent\begin{minipage}{\linewidth}
\textbf{Representative 1 $G_{715}$}\par
\centering\footnotesize\renewcommand{\arraystretch}{.79}\begin{tabular*}{.94\linewidth}{@{\extracolsep{\fill}}rrr}\toprule $j$&$x$&$y$\\\midrule
0 & \texttt{0.999467351215036766} & \texttt{0.892193882933986050}\\
1 & \texttt{0.299789842252568374} & \texttt{0.177735078346853144}\\
2 & \texttt{0.277370581694441319} & \texttt{-0.822013578444455982}\\
3 & \texttt{1.135206315393132622} & \texttt{-0.308089601586372449}\\
4 & \texttt{0.166144092777342529} & \texttt{-0.061273052913183025}\\
5 & \texttt{0.494441983250492899} & \texttt{0.883301187213488735}\\
6 & \texttt{0.131487962226306372} & \texttt{-0.048505862889897403}\\
7 & \texttt{1.078679108913523000} & \texttt{-0.369175368202385253}\\
8 & \texttt{1.812577448719319168} & \texttt{0.310083954023151921}\\
\bottomrule\end{tabular*}\end{minipage}\par
\par\smallskip\noindent\begin{minipage}{\linewidth}
\textbf{Representative 2 $G_{715}$}\par
\centering\footnotesize\renewcommand{\arraystretch}{.79}\begin{tabular*}{.94\linewidth}{@{\extracolsep{\fill}}rrr}\toprule $j$&$x$&$y$\\\midrule
0 & \texttt{-0.642462114892218701} & \texttt{0.158510985075011323}\\
1 & \texttt{0.352796768040301813} & \texttt{0.255772261767801172}\\
2 & \texttt{-0.637812418654757002} & \texttt{0.392496214443819539}\\
3 & \texttt{-0.986951188097106497} & \texttt{-0.544574817907667635}\\
4 & \texttt{-0.879905257484949018} & \texttt{0.449679258643883229}\\
5 & \texttt{-0.057007409440538977} & \texttt{-0.118510086278985806}\\
6 & \texttt{-0.931231809164924025} & \texttt{0.367012002741213800}\\
7 & \texttt{-0.979660364401032075} & \texttt{-0.631814646401540716}\\
8 & \texttt{0.019507186082485688} & \texttt{-0.591019964630910584}\\
\bottomrule\end{tabular*}\end{minipage}\par
\par\smallskip\noindent\begin{minipage}{\linewidth}
\textbf{Representative 3 $G_{715}$}\par
\centering\footnotesize\renewcommand{\arraystretch}{.79}\begin{tabular*}{.94\linewidth}{@{\extracolsep{\fill}}rrr}\toprule $j$&$x$&$y$\\\midrule
0 & \texttt{0.256716430866944411} & \texttt{-0.311145658112660800}\\
1 & \texttt{-0.451267156127796559} & \texttt{-1.017374544909328191}\\
2 & \texttt{-0.149861341751228534} & \texttt{-0.063878590507843685}\\
3 & \texttt{0.838091488720267591} & \texttt{-0.218633896598973363}\\
4 & \texttt{0.218484702293307986} & \texttt{-1.003546267640261045}\\
5 & \texttt{0.077587318725551933} & \texttt{-0.013522062227201143}\\
6 & \texttt{0.918045748220150528} & \texttt{0.528353964453692762}\\
7 & \texttt{0.477238734264429309} & \texttt{1.425955867552967946}\\
8 & \texttt{-0.112354528526243255} & \texttt{0.618255561454320412}\\
\bottomrule\end{tabular*}\end{minipage}\par
\par\smallskip\noindent\begin{minipage}{\linewidth}
\textbf{Representative 4 $G_{715}$}\par
\centering\footnotesize\renewcommand{\arraystretch}{.79}\begin{tabular*}{.94\linewidth}{@{\extracolsep{\fill}}rrr}\toprule $j$&$x$&$y$\\\midrule
0 & \texttt{-1.489875820596196823} & \texttt{0.006263601833855642}\\
1 & \texttt{-0.979671165509118129} & \texttt{0.866316629226629293}\\
2 & \texttt{-0.541783664888032789} & \texttt{1.765346404484278358}\\
3 & \texttt{-0.606330450788377835} & \texttt{0.767431722545018072}\\
4 & \texttt{0.071343562897984276} & \texttt{0.032069273698045537}\\
5 & \texttt{-0.280325297654205355} & \texttt{-0.904055190525555770}\\
6 & \texttt{0.235126178972964722} & \texttt{-0.047136422355042457}\\
7 & \texttt{0.118925616417490445} & \texttt{-1.040362191886719132}\\
8 & \texttt{-0.532121829917861106} & \texttt{-0.281325155491117720}\\
\bottomrule\end{tabular*}\end{minipage}\par
\par\smallskip\noindent\begin{minipage}{\linewidth}
\textbf{Representative 5 $G_{715}$}\par
\centering\footnotesize\renewcommand{\arraystretch}{.79}\begin{tabular*}{.94\linewidth}{@{\extracolsep{\fill}}rrr}\toprule $j$&$x$&$y$\\\midrule
0 & \texttt{-0.999404143960286350} & \texttt{0.959344473213678071}\\
1 & \texttt{-1.416697714115616704} & \texttt{0.050572732727092306}\\
2 & \texttt{-0.434637287843328880} & \texttt{0.239139217421197826}\\
3 & \texttt{0.550879553255972735} & \texttt{0.069561636622160917}\\
4 & \texttt{-0.448376029644106406} & \texttt{0.030983403860368111}\\
5 & \texttt{0.540440943963832991} & \texttt{-0.118150739463136721}\\
6 & \texttt{-0.223519572403583473} & \texttt{0.527112252991591308}\\
7 & \texttt{-0.609950352337686780} & \texttt{-0.395206158577602415}\\
8 & \texttt{-0.122808540396111707} & \texttt{0.478116722754542177}\\
\bottomrule\end{tabular*}\end{minipage}\par
\par\smallskip\noindent\begin{minipage}{\linewidth}
\textbf{Representative 6 $G_{715}$}\par
\centering\footnotesize\renewcommand{\arraystretch}{.79}\begin{tabular*}{.94\linewidth}{@{\extracolsep{\fill}}rrr}\toprule $j$&$x$&$y$\\\midrule
0 & \texttt{-0.290094083558476336} & \texttt{-0.052629070799157500}\\
1 & \texttt{0.679691387923808990} & \texttt{0.191330227654255739}\\
2 & \texttt{0.978404715663637517} & \texttt{-0.763012660321862512}\\
3 & \texttt{1.404829125389655441} & \texttt{0.141510541586091417}\\
4 & \texttt{0.405607702042542959} & \texttt{0.102057441274827990}\\
5 & \texttt{0.999829420332256419} & \texttt{0.906358721587634912}\\
6 & \texttt{0.922380430268574449} & \texttt{-0.090637594322366679}\\
7 & \texttt{0.470336150916185075} & \texttt{0.801357904267608806}\\
8 & \texttt{0.702847220311729530} & \texttt{-0.171235845768108990}\\
\bottomrule\end{tabular*}\end{minipage}\par
\par\smallskip\noindent\begin{minipage}{\linewidth}
\textbf{Representative 7 $G_{715}$}\par
\centering\footnotesize\renewcommand{\arraystretch}{.79}\begin{tabular*}{.94\linewidth}{@{\extracolsep{\fill}}rrr}\toprule $j$&$x$&$y$\\\midrule
0 & \texttt{-0.115854265144782902} & \texttt{-0.068437789788922580}\\
1 & \texttt{0.719115094303006580} & \texttt{0.481858647400478208}\\
2 & \texttt{-0.277129864080120017} & \texttt{0.568437991912910013}\\
3 & \texttt{-0.126927001319853405} & \texttt{1.557093189653062752}\\
4 & \texttt{-0.991537345483146927} & \texttt{1.054650205060948930}\\
5 & \texttt{-0.182757485403129996} & \texttt{0.466538703788487643}\\
6 & \texttt{-1.111851230271636008} & \texttt{0.096694394320009463}\\
7 & \texttt{-0.117412700596107911} & \texttt{-0.008624220828376461}\\
8 & \texttt{0.882579801631961134} & \texttt{-0.012496621588283151}\\
\bottomrule\end{tabular*}\end{minipage}\par
\par\smallskip\noindent\begin{minipage}{\linewidth}
\textbf{Representative 1 $G_{672}$}\par
\centering\footnotesize\renewcommand{\arraystretch}{.79}\begin{tabular*}{.94\linewidth}{@{\extracolsep{\fill}}rrr}\toprule $j$&$x$&$y$\\\midrule
0 & \texttt{1.193267022877957578} & \texttt{-0.896582870230671361}\\
1 & \texttt{2.110848168633626277} & \texttt{-0.499034331114107288}\\
2 & \texttt{1.118513798570682876} & \texttt{-0.375452382627359029}\\
3 & \texttt{0.325500994351856658} & \texttt{-0.984657350060318820}\\
4 & \texttt{-0.608341504238003391} & \texttt{-0.626972869229171728}\\
5 & \texttt{0.356514757212184115} & \texttt{-0.889751092718804541}\\
6 & \texttt{0.144624089019185592} & \texttt{0.087542284283579837}\\
7 & \texttt{0.557459731065258587} & \texttt{0.998347824811527376}\\
8 & \texttt{0.841888964513474054} & \texttt{0.039650786555926762}\\
\bottomrule\end{tabular*}\end{minipage}\par
\par\smallskip\noindent\begin{minipage}{\linewidth}
\textbf{Representative 2 $G_{672}$}\par
\centering\footnotesize\renewcommand{\arraystretch}{.79}\begin{tabular*}{.94\linewidth}{@{\extracolsep{\fill}}rrr}\toprule $j$&$x$&$y$\\\midrule
0 & \texttt{-0.058503380415606450} & \texttt{1.309035201772407834}\\
1 & \texttt{0.656755034384088172} & \texttt{0.610175129899484199}\\
2 & \texttt{-0.195087717487115778} & \texttt{0.086377529595230745}\\
3 & \texttt{0.804887431010397543} & \texttt{0.093427521607721304}\\
4 & \texttt{0.401977034620917467} & \texttt{1.008666950654171444}\\
5 & \texttt{1.356250515397852871} & \texttt{0.709731967947443232}\\
6 & \texttt{0.358050580347757228} & \texttt{0.769706042896414634}\\
7 & \texttt{0.902418908409615485} & \texttt{-0.069140262098211342}\\
8 & \texttt{0.866973602625607686} & \texttt{0.930231355618580825}\\
\bottomrule\end{tabular*}\end{minipage}\par
\par\smallskip\noindent\begin{minipage}{\linewidth}
\textbf{Representative 3 $G_{672}$}\par
\centering\footnotesize\renewcommand{\arraystretch}{.79}\begin{tabular*}{.94\linewidth}{@{\extracolsep{\fill}}rrr}\toprule $j$&$x$&$y$\\\midrule
0 & \texttt{-0.239526082599199924} & \texttt{-0.355823291709664974}\\
1 & \texttt{0.666772318868979519} & \texttt{-0.778461680283422714}\\
2 & \texttt{1.480390894303993456} & \texttt{-0.197062666088267292}\\
3 & \texttt{0.646445851178118828} & \texttt{0.354784835533134548}\\
4 & \texttt{-0.007471159784856359} & \texttt{-0.401781448921339532}\\
5 & \texttt{-1.005478014393756466} & \texttt{-0.464887060031998493}\\
6 & \texttt{-0.434465317413118710} & \texttt{0.356054168002565724}\\
7 & \texttt{-0.424876688375150022} & \texttt{-0.643899860037309829}\\
8 & \texttt{0.496339495885623733} & \texttt{-1.032950938760939814}\\
\bottomrule\end{tabular*}\end{minipage}\par
\par\smallskip\noindent\begin{minipage}{\linewidth}
\textbf{Representative 4 $G_{672}$}\par
\centering\footnotesize\renewcommand{\arraystretch}{.79}\begin{tabular*}{.94\linewidth}{@{\extracolsep{\fill}}rrr}\toprule $j$&$x$&$y$\\\midrule
0 & \texttt{0.212402978597759478} & \texttt{-0.643950798828259435}\\
1 & \texttt{-0.363074789875344775} & \texttt{0.173866624557435019}\\
2 & \texttt{0.245781844939098748} & \texttt{0.967146901787640308}\\
3 & \texttt{1.046208222624195554} & \texttt{0.367715826595575577}\\
4 & \texttt{0.154795832281970141} & \texttt{-0.085477234190178238}\\
5 & \texttt{-0.437900705500945688} & \texttt{0.719948624657266907}\\
6 & \texttt{0.522155884658951456} & \texttt{0.999754528259301879}\\
7 & \texttt{-0.287993223424481675} & \texttt{0.413530660891537857}\\
8 & \texttt{-0.770927911103662467} & \texttt{-0.462125714312921043}\\
\bottomrule\end{tabular*}\end{minipage}\par
\par\smallskip\noindent\begin{minipage}{\linewidth}
\textbf{Representative 5 $G_{672}$}\par
\centering\footnotesize\renewcommand{\arraystretch}{.79}\begin{tabular*}{.94\linewidth}{@{\extracolsep{\fill}}rrr}\toprule $j$&$x$&$y$\\\midrule
0 & \texttt{1.493623436763321225} & \texttt{-0.112749571682761555}\\
1 & \texttt{1.728309343176485550} & \texttt{-1.084820826957307504}\\
2 & \texttt{0.728389163946942784} & \texttt{-1.097455508178417647}\\
3 & \texttt{1.182130248327913653} & \texttt{-0.206321944482839702}\\
4 & \texttt{0.570554614876790885} & \texttt{-0.997507917923255243}\\
5 & \texttt{1.393928427751388213} & \texttt{-0.430008522088909369}\\
6 & \texttt{2.312118096214927305} & \texttt{-0.033867470534269092}\\
7 & \texttt{1.344286818237577133} & \texttt{0.217732643473513384}\\
8 & \texttt{0.522780773535837977} & \texttt{-0.352467162312584852}\\
\bottomrule\end{tabular*}\end{minipage}\par
\par\smallskip\noindent\begin{minipage}{\linewidth}
\textbf{Representative 6 $G_{672}$}\par
\centering\footnotesize\renewcommand{\arraystretch}{.79}\begin{tabular*}{.94\linewidth}{@{\extracolsep{\fill}}rrr}\toprule $j$&$x$&$y$\\\midrule
0 & \texttt{-0.231730443754046591} & \texttt{-0.416477813605609968}\\
1 & \texttt{-0.385961066864071291} & \texttt{0.571557061737914287}\\
2 & \texttt{-0.403642953265136287} & \texttt{-0.428286601488142185}\\
3 & \texttt{-0.301307570237723992} & \texttt{0.566463351706444708}\\
4 & \texttt{-1.254582170216267489} & \texttt{0.264358176253014451}\\
5 & \texttt{-0.836414053528372596} & \texttt{1.172727829084778267}\\
6 & \texttt{0.133815938501585704} & \texttt{0.930542440248979475}\\
7 & \texttt{-0.668149599547003569} & \texttt{1.527912740634290488}\\
8 & \texttt{-0.532853200086019253} & \texttt{0.537107570940019180}\\
\bottomrule\end{tabular*}\end{minipage}\par
\par\smallskip\noindent\begin{minipage}{\linewidth}
\textbf{Representative 7 $G_{672}$}\par
\centering\footnotesize\renewcommand{\arraystretch}{.79}\begin{tabular*}{.94\linewidth}{@{\extracolsep{\fill}}rrr}\toprule $j$&$x$&$y$\\\midrule
0 & \texttt{0.552560391013023219} & \texttt{-0.333472863555577848}\\
1 & \texttt{-0.211128826603486480} & \texttt{-0.979056923842294726}\\
2 & \texttt{0.776821211027331507} & \texttt{-1.133830058285147313}\\
3 & \texttt{-0.201294023473896915} & \texttt{-1.341893962018127708}\\
4 & \texttt{0.273591010945477443} & \texttt{-0.461846120088775761}\\
5 & \texttt{-0.576743764860309540} & \texttt{0.064396000094816146}\\
6 & \texttt{0.352940836857807398} & \texttt{-0.303960540946911902}\\
7 & \texttt{-0.065792241927738056} & \texttt{0.604148818508642979}\\
8 & \texttt{-0.447351461933748853} & \texttt{-0.320195577065000692}\\
\bottomrule\end{tabular*}\end{minipage}\par
\par\smallskip\noindent\begin{minipage}{\linewidth}
\textbf{Representative 8 $G_{672}$}\par
\centering\footnotesize\renewcommand{\arraystretch}{.79}\begin{tabular*}{.94\linewidth}{@{\extracolsep{\fill}}rrr}\toprule $j$&$x$&$y$\\\midrule
0 & \texttt{-0.140216481144831538} & \texttt{0.204737222628909393}\\
1 & \texttt{-0.106988548932913966} & \texttt{-0.794710577169019128}\\
2 & \texttt{-1.077497031004725574} & \texttt{-0.553643602602472318}\\
3 & \texttt{-0.281113639411494981} & \texttt{0.051148505145688641}\\
4 & \texttt{-0.928036956247528794} & \texttt{-0.711406556560588809}\\
5 & \texttt{0.054877470115103152} & \texttt{-0.895469671953701128}\\
6 & \texttt{-0.696537799557461215} & \texttt{-0.235640078419955955}\\
7 & \texttt{0.129719601881684329} & \texttt{0.327652657701353075}\\
8 & \texttt{0.404578873161066786} & \texttt{-0.633831809667603875}\\
\bottomrule\end{tabular*}\end{minipage}\par
\par\smallskip\noindent\begin{minipage}{\linewidth}
\textbf{Representative 9 $G_{672}$}\par
\centering\footnotesize\renewcommand{\arraystretch}{.79}\begin{tabular*}{.94\linewidth}{@{\extracolsep{\fill}}rrr}\toprule $j$&$x$&$y$\\\midrule
0 & \texttt{0.204726334841348447} & \texttt{0.513452937776360112}\\
1 & \texttt{-0.649599022987490129} & \texttt{-0.006285633979312958}\\
2 & \texttt{0.350135095913164847} & \texttt{-0.029344070741831345}\\
3 & \texttt{-0.640285732925058780} & \texttt{0.108737723146451185}\\
4 & \texttt{0.181861016950815547} & \texttt{0.678013334488212898}\\
5 & \texttt{-0.548979270516619219} & \texttt{-0.004535179695590241}\\
6 & \texttt{0.451017726052472520} & \texttt{-0.006986067860302442}\\
7 & \texttt{-0.181537112312212401} & \texttt{-0.781501643211390740}\\
8 & \texttt{0.718043183967003869} & \texttt{-0.344746230484544874}\\
\bottomrule\end{tabular*}\end{minipage}\par

\par


\clearpage
\begin{thebibliography}{99}
\setlength{\itemsep}{-1pt}\setlength{\parsep}{0pt}
\bibitem{BD}M.~Buci\'c and J.~Davies, Geometric graphs with exponential chromatic number and arbitrary girth, \emph{American Mathematical Monthly} \textbf{132} (2025), no.~9, 883--894. \href{https://doi.org/10.1080/00029890.2025.2541528}{doi:10.1080/00029890.2025.2541528}.
\bibitem{Descartes48}B.~Descartes, A three-colour problem, \emph{Eureka} \textbf{9} (1947), 21; solution in \emph{Eureka} \textbf{10} (1948), 24.
\bibitem{Descartes54}B.~Descartes, $k$-chromatic graphs without triangles, in Solution to advanced problem no.~4526, \emph{American Mathematical Monthly} \textbf{61} (1954), 352--353.
\bibitem{EHT}P.~Erd\H{o}s, F.~Harary and W.~T.~Tutte, On the dimension of a graph, \emph{Mathematika} \textbf{12} (1965), 118--122. \href{https://doi.org/10.1112/S0025579300005222}{doi:10.1112/S0025579300005222}.
\bibitem{GN}D.~K.~Garnick and N.~A.~Nieuwejaar, Non-isomorphic extremal graphs without three-cycles or four-cycles, \emph{Journal of Combinatorial Mathematics and Combinatorial Computing} \textbf{12} (1992), 33--56.
\bibitem{HO}R.~Hochberg and P.~O'Donnell, Some 4-chromatic unit-distance graphs without small cycles, \emph{Geombinatorics} \textbf{5} (1996), no.~4, 137--141.
\bibitem{McGee}W.~F.~McGee, A minimal cubic graph of girth seven, \emph{Canadian Mathematical Bulletin} \textbf{3} (1960), no.~2, 149--152. \href{https://doi.org/10.4153/CMB-1960-018-1}{doi:10.4153/CMB-1960-018-1}.
\bibitem{McKayPiperno}B.~D.~McKay and A.~Piperno, Practical graph isomorphism, II, \emph{Journal of Symbolic Computation} \textbf{60} (2014), 94--112. \href{https://doi.org/10.1016/j.jsc.2013.09.003}{doi:10.1016/j.jsc.2013.09.003}.
\bibitem{OD}P.~O'Donnell, \emph{High Girth Unit-Distance Graphs}, Ph.D. dissertation, Rutgers University, 1999.
\bibitem{OD1}P.~O'Donnell, Arbitrary girth, 4-chromatic unit distance graphs in the plane. I. Graph description, \emph{Geombinatorics} \textbf{9} (2000), no.~3, 145--152.
\bibitem{OD2}P.~O'Donnell, Arbitrary girth, 4-chromatic unit distance graphs in the plane. II. Graph embedding, \emph{Geombinatorics} \textbf{9} (2000), no.~4, 180--193.
\bibitem{Royle}G.~F.~Royle, The smallest 4-chromatic graphs of girth 5, MathOverflow, 15~January~2015. \url{https://mathoverflow.net/a/193973}
\bibitem{Shukla}C.~Shukla, A 43-vertex 4-chromatic unit-distance graph in the plane with girth 5, preprint (2026), \href{https://arxiv.org/abs/2611.10735}{arXiv:2611.10735}.
\bibitem{Soifer}A.~Soifer, \emph{The New Mathematical Coloring Book: Mathematics of Coloring and the Colorful Life of Its Creators}, second edition, Springer, 2024, Chapters~12, 14, 15 and~48.
\bibitem{Tomon}I.~Tomon, Geometric triangle-free graphs of large chromatic number, preprint (2026), \href{https://arxiv.org/abs/2610.03517v2}{arXiv:2610.03517v2}.
\bibitem{Wormald}N.~C.~Wormald, A 4-chromatic graph with a special plane drawing, \emph{Journal of the Australian Mathematical Society, Series A} \textbf{28} (1979), no.~1, 1--8. \href{https://doi.org/10.1017/S1446788700014865}{doi:10.1017/S1446788700014865}.
\end{thebibliography}
\end{document}